\documentclass[11pt,reqno]{amsart}
\usepackage[letterpaper,margin=1in]{geometry}
\usepackage[T1]{fontenc}
\usepackage[utf8]{inputenc}
\usepackage{lmodern,mathtools,amssymb,mathrsfs,bm}
\usepackage[expansion=false]{microtype}
\usepackage{graphicx,adjustbox,booktabs,xurl,tabularx}
\usepackage{tikz}
\usetikzlibrary{arrows.meta}
\definecolor{ink}{RGB}{26,62,77}
\definecolor{ochre}{RGB}{177,72,26}
\definecolor{aqua}{RGB}{0,112,117}
\usepackage[unicode,hidelinks,pdfdisplaydoctitle=true,psdextra]{hyperref}

\newtheorem{theorem}{Theorem}[section]
\newtheorem{proposition}[theorem]{Proposition}
\newtheorem{lemma}[theorem]{Lemma}
\newtheorem{corollary}[theorem]{Corollary}
\newtheorem*{auxlemma}{Lemma}

\theoremstyle{remark}
\newtheorem*{remark}{Remark}
\numberwithin{equation}{section}
\renewcommand{\Re}{\operatorname{Re}}
\renewcommand{\Im}{\operatorname{Im}}
\newcommand{\step}[1]{\par\smallskip\noindent\textit{#1.}\enspace}
\newcommand{\code}[1]{{\small\nolinkurl{#1}}}

\newcommand{\ii}{\mathrm i}
\newcommand{\dd}{\,\mathrm d}
\hypersetup{
pdftitle={A proof of spectral stability of plane Couette and pipe Poiseuille flows at all Reynolds numbers},
 pdfauthor={Matthew J. Colbrook and Christiane Tretter},
 pdfsubject={Spectral stability of the linearised Navier--Stokes equations},
 pdfkeywords={Plane Couette flow, Hagen--Poiseuille flow, spectral stability, Orr--Sommerfeld equation, no slip}}
\newcommand{\R}{\mathbb R}
\newcommand{\C}{\mathbb C}
\newcommand{\HH}{H}
\newcommand{\VV}{V}
\newcommand{\PP}{\mathbb P}
\def\T{\mathcal T}
\def\K{\mathcal K}
\newcommand{\ex}{e_1}
\newcommand{\U}{\boldsymbol u}
\newcommand{\V}{\boldsymbol w}
\newcommand{\q}{\xi}
\newcommand{\ip}[2]{\langle #1,#2\rangle}
\newcommand{\LC}{L_R^{\mathrm C}}
\newcommand{\LP}{L_R^{\mathrm P}}
\newcommand{\absc}{\mathfrak s}

\newcommand{\D}{\mathbb D}
\newcommand{\Cinf}{D_*}
\DeclareMathOperator{\divg}{div}

\makeatletter
\renewcommand{\paragraph}[1]{\par\smallskip\noindent\textit{#1\@addpunct{.}}\enspace}
\renewcommand{\part}{\@startsection{part}{0}{\z@}{2\linespacing}{.75\linespacing}%
  {\normalfont\large\scshape\centering}}
\makeatother
\AddToHook{cmd/@settitle/before}{\topskip=15pt\relax}
\title[Spectral stability of plane Couette and pipe Poiseuille flows]%
{A proof of spectral stability of plane Couette and\\
 pipe Poiseuille flows at all Reynolds numbers}
\author{Matthew J. Colbrook}
\address[Matthew J. Colbrook]{Department of Applied Mathematics and Theoretical Physics,
University of Cambridge, Cambridge CB3 0WA, United Kingdom}
\email{m.colbrook@damtp.cam.ac.uk}
\author{Christiane Tretter}
\address[Christiane Tretter]{Mathematical Institute, University of Bern,
Sidlerstrasse 5, 3012 Bern, Switzerland}
\email{tretter@math.unibe.ch}
\date{30 December 2026}

\begin{document}
\begin{abstract}
We prove spectral stability and determine the exact spectral gaps of the three-dimensional linearized Navier--Stokes operators for plane Couette flow and Hagen--Poiseuille flow at every Reynolds number $R>0$. For Couette flow between plates at $y=\pm1$ the gap is $\pi^2/(4R)$, both in the infinite layer and for arbitrary horizontal periods. In a circular pipe of unit radius at fixed pressure gradient, the gap is $j_{0,1}^2/R$ for every axial period. In the infinite pipe the flux constraint excludes the corresponding mode. The gap multiplied by $R$ then decreases strictly to $12.8056976340\ldots$ at $R=94.24398525\ldots$ and increases strictly thereafter. At the minimum the two rightmost spectral points form a conjugate pair in the continuous spectrum and arise from the first azimuthal mode. We also give an exact representation of the minimum scaled gap as a contour integral over three fixed circles. In both geometries Green's formula converts the no-slip conditions into moment conditions for second-order equations. In the channel we split the interval at the critical level and prove that a matching determinant has positive real part. In the pipe we vary $k^2$ and $R|k|$ independently, where $k$ is the axial wavenumber, and prove strict convexity of the scaled decay rate near its minimum. The channel proof is analytic. The pipe proof includes computer-assisted estimates with bounds on all omitted radial modes.
\end{abstract}
\maketitle
\setlength{\abovedisplayskip}{6pt plus 1.5pt minus 1pt}
\setlength{\belowdisplayskip}{6pt plus 1.5pt minus 1pt}

\section{Introduction and main results}\label{sec:intro}
In 1887 the Cambridge examiners for the 1889 Adams Prize, among
them Rayleigh and Stokes, asked for a mathematical criterion for
the stability of a viscous flow \cite{Adams}. They cited Reynolds's
experiments on the breakdown of steady flow in a pipe \cite{Reynolds}
and suggested a simple test case, uniform shear between parallel
plates in relative motion. Thomson took up the latter problem that
same year \cite{Thomson}. Half a century later Synge \cite{Synge}
asked for a simple proof of stability between the plates and a
criterion for \emph{instability} in a circular pipe
\cite[p.~1]{Herron}.

In Problem~7 of \emph{Eleven great problems of mathematical
hydrodynamics}, Yudovich \cite[pp.~724--726]{Yud} asked for spectral
stability of both flows at every Reynolds number. He sought a common
explanation in the structure of the linearized equations.

We resolve Problem~7 for both flows under general
three-dimensional perturbations, on the unbounded domains and for
arbitrary periods. We also determine the sharp spectral gaps and
identify the least damped disturbances.
Consider a perturbation parallel to the basic flow and independent
of the streamwise coordinate. It satisfies the heat equation on the
cross-section with homogeneous Dirichlet boundary conditions. We
prove that for both periodic flows the first Dirichlet eigenvalue
divided by \(R\) gives the spectral gap.

On the unbounded domains this perturbation has infinite energy.
In the channel, long waves can approximate its decay rate. In the
pipe the first Dirichlet mode changes the flux. Incompressibility
makes this change constant along the pipe, so it must vanish for
a finite-energy perturbation. We prove that the gap in the infinite
pipe is strictly larger than in any periodic pipe and that the
least damped waves have nonzero axial wavenumber.

\subsection{Spectral gaps}
For time dependence \(e^{\lambda t}\), let
\(\absc(L)=\sup\{\Re\lambda:\lambda\in\sigma(L)\}\) denote the
spectral abscissa of \(L\). We call \(-\absc(L)\) the spectral gap
and \(-R\absc(L)\) the \emph{scaled gap}. In both problems \(\PP\)
is the orthogonal projection onto the complex solenoidal space
\(H\subset L^2(\Omega)^3\) and the domain is
\(H\cap H^2(\Omega)^3\cap H^1_0(\Omega)^3\). We include the mean
in periodic directions unless stated otherwise.

\paragraph{Plane Couette flow.}
With the channel half-width and wall speed as units, the basic
velocity is \(y\ex\) in coordinates \((x_1,y,x_3)\), where
\(-1<y<1\). The horizontal domain is \(\R^2\) or a rectangular torus with
arbitrary periods. Here \(H\) is the orthogonal
complement of gradients of \(H^1(\Omega)\) functions. For
\(\U=(u,v,w)\) the operator is
\begin{equation}\label{c:generator}
 \LC\U=\PP\big[R^{-1}\Delta\U-y\partial_1\U-v\ex\big].
\end{equation}
Let \(\q=(\alpha,\xi_3)\) be the horizontal wavevector,
\(\varrho=|\q|\) and \(d=\pi^2/4\). We denote the corresponding
Fourier operator by \(\LC(\q)\).

\begin{theorem}[Plane Couette flow]\label{c:main}
For every \(R>0\) and every horizontal frequency \(\q\) in the plane
or the dual lattice,
\begin{equation}\label{c:edge}
 \absc(\LC)=-\frac{d}{R},\qquad
 \absc(\LC(\q))\le -\frac{d+\varrho^2}{R}.
\end{equation}
Equality in the modal bound holds precisely when \(\alpha=0\).
The only spectral point on \(\Re\lambda=-d/R\) is \(-d/R\).
It is an eigenvalue in the periodic cell and belongs to the
continuous spectrum in the infinite layer.
\end{theorem}

The perturbation \(e^{-dt/R}\cos(\pi y/2)\ex\) attains the gap
in the periodic cell. In the infinite layer, at fixed \(\varrho>0\),
the least damped waves are precisely those independent of the
streamwise coordinate.

\paragraph{Hagen--Poiseuille flow.}
We use the pipe radius and centerline speed as units. Since the
mean speed is \(1/2\), \(R\) is also the Reynolds number based on
diameter and mean speed.
Let \(\D\) be the open unit disk, \(x\in\D\),
\(r=|x|\) and \(\Omega=\D\times Z\), where \(Z\) is \(\R\) or a circle
of length \(\ell>0\). The basic velocity and its driving pressure
gradient are
\[
 U_b(r)e_z=(1-r^2)e_z,\qquad \nabla p=-4R^{-1}e_z .
\]
We prescribe the pressure gradient. Over one period the basic
pressure decreases by \(4\ell/R\), whereas the perturbation pressure
is periodic. The space \(H\) is the \(L^2\) closure of
smooth solenoidal fields supported away from the wall.
These fields are periodic in the axial variable when \(Z\) is a
circle and compactly supported when \(Z=\R\).
For \(\U=(v,w)\), with \(v\) transverse and \(w\) axial,
\begin{equation}\label{generator}
 \LP\U=\PP\big[R^{-1}\Delta\U-U_b\partial_z\U+2(x\cdot v)e_z\big].
\end{equation}
Let $a_0=j_{0,1}^2$ and $a=j_{1,1}^2$, where $j_{m,n}$ denotes the
$n$th positive zero of the Bessel function $J_m$. For the periodic
and infinite pipes, respectively, the scaled spectral gaps are
\[
 D_\ell(R)=-R\sup\Re\sigma(L^{\mathrm P}_{R,\ell}),\qquad
 D(R)=-R\sup\Re\sigma(L^{\mathrm P}_{R,\infty}),\qquad D_*=\inf_{R>0}D(R).
\]
In cylindrical coordinates a normal mode has the form
\(e^{\lambda t+\ii n\theta+\ii kz}\) times a vector function of
\(r\). Here \(n\in\mathbb Z\) is the azimuthal mode number, \(m=|n|\)
the azimuthal order and \(k\) the axial wavenumber. The scaled decay
rate is \(-R\Re\lambda\).

\begin{theorem}[Hagen--Poiseuille flow]\label{thm:main}
For every $R>0$ and every $\ell>0$,
\[
 D_\ell(R)=a_0<D_*\le D(R),\qquad 12.80569763<D_*<12.80569764.
\]
In the periodic pipe, \(-a_0/R\) is a simple eigenvalue with
eigenvector $J_0(j_{0,1}r)e_z$. In the infinite pipe, $D$ attains
its minimum at a unique Reynolds number $R_*$. At $R=R_*$ the
spectral points on \(\Re\lambda=-D_*/R_*\) form a conjugate pair
in the continuous spectrum. They correspond to the modes with
$n=\pm1$ and $k=\pm k_*$, where
\[
 94.2439852<R_*<94.2439853,\qquad
 .54643588<k_*<.54643589 .
\]
For every sequence of modes with $k\ne0$ whose scaled decay rates
converge to $D_*$, we have $(R,|k|)\to\nobreak(R_*,k_*)$.
\end{theorem}

The nonzero axial modes lie at least \((D_*-a_0)/R\) to the left
of \(-a_0/R\). Thus the periodic gap stays strictly below the
infinite-pipe gap even as \(\ell\to\infty\). If we remove the axial
mean, the error in the scaled gap is \(O_R(\ell^{-2})\) and vanishes
whenever \(2\pi\mathbb Z/\ell\) contains a minimizing wavenumber
(Section~\ref{sec:lattice}).

\subsection{Dependence of the gap on the Reynolds number}
Theorem~\ref{thm:main} gives a rigorous determination of the
sharp constant \(D_*\) for the infinite pipe and of the unique pair
\((R_*,k_*)\), \(k_*>0\), at which it is attained.

For fixed \(R>0\) a mode is \emph{minimizing} if
\(-R\Re\lambda=D(R)\). We call the corresponding local eigenvalue
branch \emph{active} at \((R,k)\). Including the limiting problem
at \(k=0\) with zero flux ensures attainment
(Proposition~\ref{prop:transfer}).

\begin{theorem}[Spectral gap in the infinite pipe]\label{thm:profile}
For every \(R>0\), \(D(R)<a\) and every minimizing mode satisfies
\(k\ne0\) and \(m=1\). The function \(D\) extends continuously to
\([0,\infty]\). It is strictly decreasing on \([0,R_*]\) and
strictly increasing on \([R_*,\infty]\), with
\[
 13.98325264<D(0)<13.98325265,\qquad
 12.840588351<D(\infty)<12.840588355 .
\]
The minimizing wavenumber is unique up to sign for \(0<R\le .1\)
and for \(R\ge74\). In the latter range \(D(R)\) and the scaled
wavenumber \(R|k_{\mathrm{opt}}|\) are real analytic functions of
\(R^{-2}\), including at \(R^{-2}=0\). Denoting the limiting scaled wavenumber by \(K_\infty\), we have, as \(R\to\infty\),
\[
 |k_{\mathrm{opt}}|=K_\infty/R+O(R^{-3}),\qquad
 50.01849720<K_\infty<50.01849743 .
\]
The asymptotic expansions of \(D\) at the endpoints are
\[
 D(R)=D(0)+D_2R^2+O(R^4) \; (R\downarrow0),\qquad
 D(R)=D(\infty)-c_\infty R^{-2}+O(R^{-4}) \; (R\to\infty),
\]
where \(-.001478842<D_2<-.001478841\)
and \(606.661<c_\infty<606.662\).
The unique maximum of \(D\) on \([0,\infty]\) is attained at \(R=0\).
There is a finite partition of \([0,\infty]\) on whose open
subintervals \(D\) is real analytic. For each \(n\), every minimizing
mode corresponds to a simple zero of the determinant in
Section~\ref{sec:det}. On every branch active at \((R,k)\), the
derivative of the scaled decay rate with respect to \(R\) at fixed
\(k\) is negative if \(0<R<R_*\) and positive if \(R>R_*\).
\end{theorem}

\begin{figure}[!htb]
\centering
\includegraphics[width=.938\linewidth]{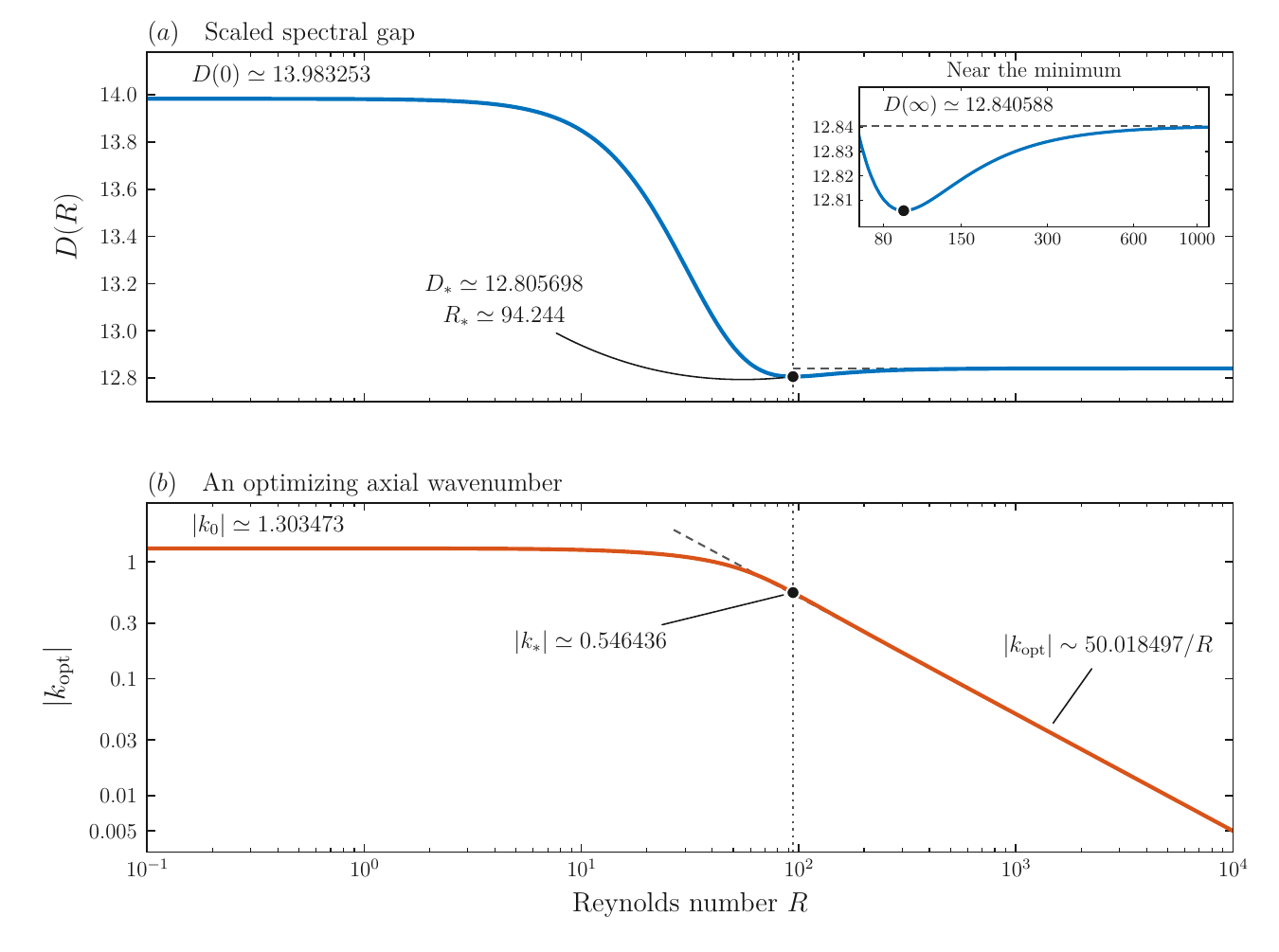}
\small
\caption{Scaled spectral gap \(D(R)\) and a minimizing axial
wavenumber \(|k_{\mathrm{opt}}|\) in the infinite pipe. The black
dots correspond to \(R=R_*\). The inset shows the rise of
\(D(R)\) towards \(D(\infty)\), just \(0.27\%\) above \(D_*\). The curves join
314 numerical samples. Theorems~\ref{thm:main} and~\ref{thm:profile}
give the minimum, the monotonicity and the asymptotic expansions.
Uniqueness of \(|k_{\mathrm{opt}}|\) remains open for \(.1<R<74\).}
\label{fig:gap}
\end{figure}

Gill \cite[\S\S3--5, especially p.~103]{Gill} found the scaled
decay rate \(a\) in the long-wave limit \(R\to\infty\),
\(R|k|\to0\). He suggested that the decay might be slower at
finite nonzero \(R|k|\). Theorem~\ref{thm:profile} confirms this
suggestion and gives the strict inequalities
\(D_*<D(\infty)<a\). For the circular pipe, Kerswell and Davey
\cite[pp.~314--315]{KD} found numerically that the least damped
wave at \(R=6000\) has \(|k|\simeq10^{-2}\). At this Reynolds
number the leading term of our expansion gives
\(K_\infty/R\simeq0.00834\).

The phase difference between the axis and the wall explains the
two long-wave limits. In one viscous time \(R\), fluid on the axis
travels a distance \(R\) while the wall is at rest. The phase
difference \(R|k|\) vanishes as \(k\to0\) at fixed \(R\), giving
the zero-flux problem with scaled gap \(a\). Along the minimizing
waves in Figure~\ref{fig:gap} the wavelength grows like
\(2\pi R/K_\infty\). Hence \(R|k|\to K_\infty>0\) and advection
persists in the limiting equation.

\subsection{Spectral stability and transition}
Spectral stability is compatible with substantial transient growth.
A displacement across the shear transports faster fluid into a slower
layer, or conversely. This effect is particularly simple for periodic
disturbances independent of the streamwise coordinate. In viscous
time \(\tau=t/R\), the streamwise components in
\eqref{c:generator} and \eqref{generator} satisfy
\[
 \partial_\tau u=(\partial_y^2+\partial_{x_3}^2)u-Rv
 \quad\text{in the channel},\qquad
 \partial_\tau w=\Delta_x w+2R\,x\cdot v
 \quad\text{in the pipe}.
\]
Here \(v\) is the wall-normal velocity in the channel and the
transverse velocity in the pipe. It evolves independently by the
Stokes equations. The forcing of the streamwise velocity is
proportional to \(R\), yet the spectrum of this triangular system
is independent of the coupling \cite{MT,TRRD}. In their pipe
computations Schmid and Henningson \cite{SH} found the largest
energy amplification at \(m=1,\ k=0\). The least damped waves in
the infinite pipe also have \(m=1\), but always have \(k\ne0\).
For the relation with pseudospectra see \cite{TTS}.

\paragraph{The channel.}
The normal-mode equation goes back to Orr \cite{Orr} and Sommerfeld
\cite{Sommerfeld}. Squire's reduction \cite{Squire} relates growing
three-dimensional waves to two-dimensional waves at a possibly
smaller Reynolds number. Wasow \cite{Wasow} studied the large-\(R\)
limit at fixed positive wavenumber. Gallagher and Mercer \cite{GM}
found numerical evidence of stability up to \(\alpha R=1000\).
Romanov announced modal stability in 1971 \cite{Rom71} and stated
the bound \(-c/R\) for some \(c>0\) in \cite[(6)]{Rom}. His
formula (1.6) gives \(-d/R\) for the Squire branch.

The main difficulty in \eqref{c:edge} is the strict bound for the
Orr--Sommerfeld eigenvalues. As Kim \cite[slide~11]{Kim} observed,
Romanov's argument relies on a numerical comparison. Agreement
between a series and numerical integration \cite[(1.17), pp.~72--73]{Rom}
gives no uniform error bound for the maximum in (1.17). Our proof
is analytic. In a periodic cell compactness of the resolvent suffices
to pass from modes to the spectrum \cite{HKK}. In the infinite layer
we also need a resolvent estimate uniform in the horizontal wavevector.

For sufficiently smooth profiles on a finite interval, Langer and
Tretter \cite{LT} proved a Bari basis theorem for the
Orr--Sommerfeld problem. \AA s\'en and Kreiss \cite{AKchannel}
reduced a bound on the three-dimensional Couette resolvent at
zero to finitely many numerical tests. Brown et al.~\cite[Table~5]{BLMTW}
obtained verified eigenvalue bounds at selected Reynolds numbers
and wavenumbers.

At high Reynolds numbers a nonzero streamwise wavenumber can lead
to enhanced dissipation in the presence of walls
\cite{BH,CLWZ,CWZchannel}. Long waves in the infinite channel
require separate resolvent estimates \cite{CLM}.
For locally Couette profiles, Almog and Helffer
\cite[Theorem~1.1]{AHwall} obtained the asymptotics of a wall
eigenvalue as \(\alpha R\to\infty\) with \(\alpha\) bounded.
For plane Poiseuille flow between the same plates, Brown et
al.~\cite[Table~1]{BLMTW} enclosed a
growing mode, and Walters and Bassom \cite[Theorem~1]{WB}
enclosed the critical Reynolds number.

\paragraph{The pipe.}
Salwen, Cotton and Grosch \cite{SCG} studied eigenvalue collisions
and their dependence on the azimuthal wavenumber. Meseguer and Trefethen
\cite{MT} computed spectra and transient growth up to \mbox{\(R=10^7\)}.
Herron \cite[Theorem~1]{Herron} treated axisymmetric pipe waves.
For axisymmetric disturbances without swirl at high Reynolds
numbers see Gong and Guo \cite{GG} and the discussion in
\cite[p.~3]{CWZpipe}. For general disturbances \AA s\'en and Kreiss
\cite{AK} obtained resolvent estimates in parts of the unstable
half-plane.

For a pipe of period \(\ell\), Chen, Wei and Zhang
\cite[Theorem~1.1 and the subsequent estimate]{CWZpipe} proved
a spectral bound \(-c\nu\) when \(0<\nu(\ell+1)\le c_0\), with
\(\nu=R^{-1}\). For nonzero axial modes they obtained the stronger
bound \(-c\sqrt{\nu/\ell}\). At fixed viscosity their hypothesis
on the period fails as \(\ell\to\infty\). Our analysis uses their
pressure reduction and approximation near the wall by an Airy
primitive. The latter also occurs in Romanov's channel analysis
\cite[(1.16)--(1.17)]{Rom}. For zeros of the primitive see
\cite{AH}, and for its use in channel estimates see \cite{BH,CLM}.
Appendix~\ref{app:axis} proves a half-plane bound for its logarithmic
derivative and a decay inequality along chords.

Reynolds already observed the sensitivity of pipe flow to
disturbances at the inlet \cite[\S11, p.~943]{Reynolds}. For a
fixed axial period, Chen, Masmoudi, Wei and Zhang
\cite[Theorems~1.1 and~1.3]{CMWZ} proved that the nonlinear
threshold exponent is one. For initial perturbations of size
\(o(R^{-1})\) in \(H^2\), the \(L^2\) deviation tends to zero
uniformly in time as \(R\to\infty\). The minimum at \(R_*\) concerns
the scaled gap \(D(R)\). In the original time variable the spectral
gap is \(D(R)/R\).

\subsection{Outline of the proof}
For each Fourier mode, Green's formula converts the no-slip
conditions into moment conditions. To recover the spectrum of the
velocity operator we need a resolvent estimate uniform in frequency.
Section~\ref{sec:framework} treats both steps for the two flows.

For Couette flow the two moments determine the matching conditions
at the critical level (Section~\ref{c:sec:cut}). In Section~\ref{c:sec:metric}
we estimate the first column of the matching matrix by changing the
inner product, and the second by bounding the growth of a primitive.
Section~\ref{c:sec:velocity} gives the uniform resolvent estimate.

In the pipe we can vary \(b=k^2\) and \(K=R|k|\) independently
when minimizing over \(R\) and \(k\ne0\). Sections~\ref{sec:operator}
and~\ref{sec:det} reduce the problem to finding zeros of entire
functions, one for each azimuthal order. The localization estimates
of Sections~\ref{sec:axis}--\ref{sec:walls} allow us to compute
\(D_*\) from a single analytic branch for \(m=1\)
(Section~\ref{sec:sharp}). At fixed \(R\), several branches could
attain the minimum. Section~\ref{sec:profile} proves monotonicity
on either side of \(R_*\) without assuming uniqueness.
Section~\ref{sec:lattice} treats periodic wavenumbers.

\paragraph{Notation.}
In Part~\ref{part:couette} we use \(f=v''-\varrho^2v\) and in
Part~\ref{part:pipe} we use \(f=-R\lambda,\ \sigma=\Re f\).
Inner products are linear in the first argument. Decimal endpoints
in inequalities are rational. The finite estimates in
Appendices A--I are proved in the corresponding Sections S1--S9
of the \href{https://github.com/MColbrook/pipe-poiseuille-stability/blob/v2/supplement.pdf}{computational supplement}.
Neither figure is used in the proof.

\section{The no-slip condition and the spectrum of the velocity operator}\label{sec:framework}

Incompressibility affects both the boundary conditions for a
single Fourier mode and the limit as its wavenumber tends to zero.

\subsection{Moment conditions at the wall}
At a no-slip wall the tangential derivatives of a smooth velocity
field vanish. Hence, by incompressibility, so does the normal
derivative of its normal component. Green's formula expresses this
last condition as an orthogonality relation.

\paragraph{Two moments in the channel.}
Let \(v\) denote the wall-normal velocity of a horizontal Fourier
mode and let \(f=v''-\varrho^2v\). Since \(v(-1)=v(1)=0\),
\[
 \int_{-1}^1 h f\dd y=h(1)v'(1)-h(-1)v'(-1),
 \qquad h''=\varrho^2h .
\]
Thus \(v'(\pm1)=0\) if and only if \(f\) is orthogonal to
\(e^{\pm\varrho y}\) for \(\varrho>0\), or to \(1,y\) for
\(\varrho=0\). For Couette flow, \(f\) itself satisfies a second-order
equation (Section~\ref{c:sec:cut}).

\paragraph{One moment in the disk.}
For azimuthal order \(m\) and axial wavenumber \(k\), let
\[
 A_m=-\partial_r^2-r^{-1}\partial_r+m^2/r^2+b,\qquad b=k^2.
\]
Suppose \(W\) is regular at zero, \(W(1)=0\) and \(A_mW=w_0\).
Let \(\Phi_m\) be the regular solution of \(A_m\Phi_m=0\)
with \(\Phi_m(1)=1\). Then
\begin{equation}\label{eq:moment-bridge}
             -W'(1)=\int_0^1\Phi_m w_0\,r\dd r .
\end{equation}
The boundary term at the axis vanishes by regularity. When \(b=0\),
\(\Phi_m=r^m\), so the condition \(W'(1)=0\) reduces to the
\(m\)th harmonic moment condition for the overdetermined Poisson
problem on the disk \cite[Lemma~2.5]{CS}.
For axisymmetric meridional flow the radial component of the vector
Laplacian involves \(A_1\), so the moment for the stream function
involves \(\Phi_1\). For \(m\ge1\) we take \(W=ru_r\). In this case
the pressure couples the radial equations and incompressibility
gives \(W'(1)=0\). We use \eqref{eq:moment-bridge} either to project
the source onto \(\Phi_m^\perp\) or to estimate \(W'(1)\) for a
solution satisfying only \(W(1)=0\) at the wall.

\subsection{From Fourier modes to operators}
On an unbounded domain a single Fourier wave has infinite energy,
and invertibility on each Fourier mode need not imply invertibility
of the full operator. For continuous families with a common domain
see Denk, M\"oller and Tretter \cite[Theorems~3.1 and~4.1]{DMT}.
Here the solenoidal space varies with frequency.
\begin{lemma}[Resolvent bound for a direct integral]\label{fibres}
Let \(L\) be a closed operator and \(z_0\in\rho(L)\). Suppose that
\((z_0-L)^{-1}\) is unitarily equivalent to a direct integral or
direct sum of the resolvents \((z_0-L_\xi)^{-1}\).
If \(z\in\rho(L_\xi)\) almost everywhere, \(z-L\) is injective with
dense range. If also \(\|(z-L_\xi)^{-1}\|\le M\) almost everywhere,
then \(z\in\rho(L)\) and \(\|(z-L)^{-1}\|\le M\).
\end{lemma}
\begin{proof}
The bounded operator \(B=(z-L)(z_0-L)^{-1}=I+(z-z_0)(z_0-L)^{-1}\)
has fibers \((z-L_\xi)(z_0-L_\xi)^{-1}\), invertible almost
everywhere. Hence \(B\) and \(B^*\) are injective. Since
\((z_0-L)^{-1}\) maps onto \(\mathcal D(L)\), \(z-L\) is injective
and its range equals the dense range of \(B\).
For \(u=(z_0-L)^{-1}f\) we have
\((z-L_\xi)\widehat u(\xi)=\widehat{Bf}(\xi)\). By Plancherel's theorem,
the uniform bound implies \(\|u\|\le M\|(z-L)u\|\).
Since \(L\) is closed, the range of \(z-L\) is closed and hence
equals the whole space.
\end{proof}

If \(z\in\rho(L_\xi)\) except on a null set, it therefore suffices
to construct approximate eigenvectors to place \(z\) in the continuous
spectrum. Suppose a measurable family of unit vectors in
\(\mathcal D(L_\xi)\) has residuals tending to zero at an exceptional
frequency. Multiplication by \(L^2\)-normalized cutoffs concentrating
there gives the required wave packets. They belong to \(\mathcal D(L)\)
since their images under \(z_0-L_\xi\) are square integrable.

\paragraph{The long-wave limit.}
For \(\q=\varrho e\), \(\varrho>0\), let \(u_\parallel,u_\perp\)
denote the horizontal velocity components parallel and perpendicular
to the unit vector \(e\). In the channel, integration of
\(v'=-\ii\varrho u_\parallel\) gives
\(\int_{-1}^1 u_\parallel\,\dd y=0\). There is no such restriction
on \(u_\perp\), which allows us to approximate the first Dirichlet
decay rate in every direction. In the pipe the corresponding
condition \(\int_\D w\,\dd x=0\) for \(k\ne0\) excludes the first
Dirichlet eigenfunction even in the limit.

\setlength{\abovedisplayskip}{4.6pt plus 1pt minus 1pt}
\setlength{\belowdisplayskip}{4.6pt plus 1pt minus 1pt}
\part{Plane Couette flow}\label{part:couette}
\section{Plane Couette flow and the critical level}\label{c:sec:cut}

Let \(L_R=\LC\), \(\q=(\alpha,\xi_3)\), \(\varrho=|\q|\),
\(d=\pi^2/4\) and \(\Delta_\varrho=\partial_y^2-\varrho^2\).
The rate of energy transfer from the basic flow in \eqref{c:generator}
is \(-\Re\int v\bar u\). For \(v=0\) the Dirichlet inequality gives
\eqref{c:edge}. We prove strict inequality for \(v\ne0\).

Taking the divergence gives \(\Delta_\varrho p=-2\ii\alpha v\).
On applying \(\Delta_\varrho\) to the wall-normal equation, the
pressure term cancels \([\Delta_\varrho,\ii\alpha y]v=2\ii\alpha v'\).
Hence \(f=\Delta_\varrho v\) satisfies the equation below with
\(z=R\lambda+\varrho^2\) and \(T=R\alpha\). It suffices to prove
\(\Re z<-d\). We allow \(T\) and \(\varrho\) to vary independently.

\begin{theorem}[Clamped Orr--Sommerfeld problem]\label{c:clamped}
Let \(\varrho\ge0\) and \(T\in\R\). If \(z\in\C\) and \(\Re z\ge-d\),~the problem
\begin{equation}\label{c:OS}
 f=\Delta_\varrho v,\qquad f''=(z+\ii Ty)f,\qquad v(\pm1)=v'(\pm1)=0
\end{equation}
has only the zero solution.
\end{theorem}

With the walls at \(y=\pm1\), the neutral channel problem in
\cite[p.~726, (33)--(34)]{Yud} corresponds to
\(\varrho=|\alpha|\) and \(z=\varrho^2-\ii Tc\) with \(c\) real.
Section~\ref{c:sec:velocity} justifies this reduction on the domain
of the velocity operator and establishes the full spectral bound.

\subsection{Reduction to the boundary of the half-plane}
By complex conjugation it suffices to consider \(T\ge0\).
For small \(T\) an energy estimate excludes eigenvalues in the
closed half-plane \(\Re z\ge-d\). As \(T\) increases, any eigenvalue
entering this half-plane must meet its boundary. The same energy
identity locates the critical level of a mode at such a crossing.
All integrals in the proof of the next lemma are over \((-1,1)\).

\begin{lemma}[Crossing criterion]\label{c:cross}
It suffices to exclude nonzero solutions of \eqref{c:OS} with
\[
 T>5\pi^3/4,\qquad z=-d-\ii T c,\qquad -1<c<1 .
\]
\end{lemma}

\begin{proof}
Let \(E=|v'|^2+\varrho^2|v|^2\), \(J=|\Im\int v'\bar v|\) and
\(B(w)=\|w'\|_2^2-d\|w\|_2^2\). Integration by parts against \(\bar v\) gives
\begin{align}
 \Im z\int E&=-T\int y E, \label{c:speed}\\
 (\Re z+d)\int E+B(v')+\varrho^2 B(v)&\le TJ . \label{c:energy}
\end{align}
The clamped boundary conditions eliminate the boundary terms. In the
shear term \(\int yf\bar v=-\int yE-\int v'\bar v\), the last integral
is purely imaginary.

The Dirichlet inequality gives \(B(v)\ge0\). We claim that for \(v\ne0\),
\begin{equation}\label{c:fourier}
 B(v')>\tfrac54\pi^3 J .
\end{equation}
Let \(h_n\) be the Fourier coefficients of \(v'\) in the orthonormal
basis \(2^{-1/2}e^{\ii\pi ny}\). The mean vanishes by the boundary
conditions on \(v\). The remaining coefficients satisfy
\[
 \sum_{n\ne0}(-1)^n h_n=0,\qquad
 J=\left|\sum_{n\ne0}\frac{|h_n|^2}{\pi n}\right|.
\]
The first identity follows by evaluating the absolutely convergent
Fourier series for \(v'\) at the wall. The second follows by taking a
periodic primitive. Reversing the indices if necessary, we may assume
that the sum inside the modulus is nonnegative.
The difference in \eqref{c:fourier}, divided by \(\pi^2\), is
\(\sum_{n\ne0}d_n|h_n|^2\), where \(d_n=n^2-1/4-5/(4n)\).
The only negative coefficient is \(d_1=-1/2\). To bound
\(|h_1|^2\) using the boundary condition, we first pair terms of
opposite index and sum the resulting telescoping series to obtain
\[
 \sum_{n\ne0,1}d_n^{-1}
 \le \frac12+\frac{2}{1-1/36}\sum_{n\ge2}\frac1{n^2-1/4}
 =\frac12+\frac{2}{1-1/36}\,\frac23<2 ,
\]
since \(5/[4n(n^2-1/4)]\le1/6\) for \(n\ge2\).
By weighted Cauchy--Schwarz in the trace identity,
\(|h_1|^2<2\sum_{n\ne0,1}d_n|h_n|^2\) whenever \(v\ne0\).
This proves \eqref{c:fourier}.

For fixed \(\varrho\), consider the initial value problem for
\eqref{c:OS} with
\(v(-1)=v'(-1)=0\). The determinant of the map from the two initial
data for \(f\) to \((v(1),v'(1))\) is entire in \(z\) and continuous in \(T\).
For \(0\le T\le T_0\) any zero in \(\Re z\ge-d\) satisfies
\(|\Im z|\le T_0\) and \(\Re z+d\le T_0/\sqrt d\), by
\eqref{c:speed}--\eqref{c:energy} and \(J\le\|v'\|_2\|v\|_2\).
At \(T=0\) there are no such zeros by \eqref{c:energy}
and \eqref{c:fourier}. Suppose that none occurs on
\(\Re z=-d\) for \(0\le T\le T_0\). Choose a rectangle with this line as its left edge and
the other edges beyond the bounds above. By the argument principle the
number of zeros inside, counted with multiplicity, is constant on
\([0,T_0]\), hence zero. At a crossing,
\(TJ\ge B(v')>5\pi^3J/4\), so \(J>0\) and \(T>5\pi^3/4\).
Equation~\eqref{c:speed} gives
\(c=\int yE/\int E\in(-1,1)\).
\end{proof}

\subsection{Dirichlet-to-Neumann maps at the critical level}
For a mode at a crossing with \(T=R\alpha\), the phase speed is
\(c=-\Im\lambda/\alpha\). In a frame moving at this speed, the fluid
moves in opposite directions on either side of \(y=c\). On a length
scale \(h\) near this level, diffusion and advection balance when
\(h^{-2}=Th\). This suggests the coordinate \(T^{1/3}(y-c)\). The walls are now at
\(-Y=-T^{1/3}(1+c)\) and \(X=T^{1/3}(1-c)\). The rescaled parameters satisfy
\begin{equation}\label{c:parameters}
 \eta=d/T^{2/3},\qquad \kappa=\varrho/T^{1/3},\qquad
 \sqrt\eta(X+Y)=\pi,\qquad 100\eta^3<1 .
\end{equation}
The last inequality is equivalent to the lower bound on \(T\) in
Lemma~\ref{c:cross}. On each side let \(x=T^{1/3}|y-c|\) denote
the rescaled distance from the critical level. The right and left
intervals correspond to \((L,\sigma)=(X,1),(Y,-1)\), respectively.
Splitting the interval at the critical level gives the coercivity
needed in Section~\ref{c:orthogonal}. Indeed, on the full rescaled
interval the first Dirichlet eigenvalue of \(-\partial_x^2-\eta\)
is zero, whereas on either subinterval it is positive since
\(\sqrt\eta L<\pi\). We use the bound on \(\eta^3\) to estimate
the growth of a primitive in Lemma~\ref{c:growth}.

On \([0,L]\) consider the family
\begin{equation}\label{c:family}
 f''=(\nu x-\eta)f,\qquad b''-\kappa^2 b=f,\qquad b(L)=b'(L)=0.
\end{equation}
Primes now denote \(x\)-derivatives. Here \(b=T^{2/3}v\) and the
two sides correspond to \(\nu=\sigma\ii\).
Varying \(\nu\) allows us to compare both problems with a real
equation while preserving the two boundary conditions at each wall.

Let \(S(x)=\sinh(\kappa x)/\kappa\) and \(C=S'\), with \(S(x)=x\) at
\(\kappa=0\). Integrals without limits are over the interval under
consideration. Solving for \(b\) from the wall gives
\[
 b(x)=\int_x^L S(t-x)f(t)\dd t,\qquad
 b(0)=\ell(f):=\int Sf,\qquad -b'(0)=\int Cf .
\]
Romanov's moment integrals \cite[(1.14)]{Rom}, restricted to
either subinterval, thus give the value and outward normal
derivative of \(b\) at the critical level. Matching \(b\) across
this level requires that the values agree and that the outward
normal derivatives sum to zero.

Let \(f_0,f_1\) be the solutions of the first equation in
\eqref{c:family} with initial data \((f,f')=(1,0),(0,1)\),
respectively, at the critical level. In Section~\ref{c:sec:metric}
we show that \(q=\ell(f_1)\ne0\) for \(\Re\nu\ge0\). We can thus
define
\[
 P=\ell(f_0)/q,\quad Q=1/q,\quad
 g_\nu=f_0-P f_1,\quad D=\int Cg_\nu,\quad H=\frac{\int C f_1}q .
\]
Since \(\ell(g_\nu)=0\) and \(\ell(Qf_1)=1\), the data \(f(0),b(0)\)
give \(f=f(0)g_\nu+b(0)Qf_1\). At the critical level the
Dirichlet-to-Neumann map therefore has the form
\begin{equation}\label{c:map}
 \binom{-f'(0)}{-b'(0)}
 =\begin{pmatrix}P&-Q\\ D&H\end{pmatrix}
 \binom{f(0)}{b(0)} .
\end{equation}
For a nontrivial solution, \(f(0)\) and \(b(0)\) cannot both vanish,
by the representation of \(f\) on each side. These values agree
across the critical level and the corresponding outward normal
derivatives sum to zero. Hence the sum of the two matrices in
\eqref{c:map} must be singular. Let \(P_\Sigma=P_X(\ii)+P_Y(-\ii)\)
and define the remaining sums similarly. A crossing thus requires
\begin{equation}\label{c:det}
 \Delta:=P_\Sigma H_\Sigma+D_\Sigma Q_\Sigma=0 .
\end{equation}

\subsection{A sign criterion for the determinant}
To show that \(\Re\Delta>0\), we compare the first column at
\(\nu=\pm\ii\) with its value and derivative at a common real
parameter \(a\). For the second column it suffices to control
the argument of \(H\) and the difference \(|Q|-\Re Q\). Both estimates
must hold even as the critical level approaches either wall.

For \(a>0\) let
\(\dot F=(1+a^2)F'(a)\), the derivative with respect to \(\arctan a\).

\begin{proposition}[Bounds for the two columns]\label{c:ingredients}
Let \(X,Y>0\), \(\eta>0\), \(\kappa\ge0\) satisfy
\eqref{c:parameters}. The following assertions hold.
\begin{enumerate}
\item[\textup{(i)}] On each interval \(q(\nu)\ne0\) when \(\Re\nu\ge0\). For \(F=-P\) or \(D\),
\(a>0\), \(\sigma=\pm1\) and \(\zeta\in\C\),
\begin{equation}\label{c:reflect}
 2\Re\big((F(\sigma\ii)-F(a))\zeta\big)
 \le-\dot F\big(|\zeta|+\sigma\Im\zeta\big).
\end{equation}
\item[\textup{(ii)}] At \(a=\sqrt3\) there is a common \(M>0\) such that on both intervals
\begin{equation}\label{c:real}
 P(a)\ge M\ge\dot P,\qquad 4M/3\ge D(a)\ge-\dot D>0 .
\end{equation}
\item[\textup{(iii)}] For \(\nu=\pm\ii\),
\begin{equation}\label{c:phase}
 2\Re(H+Q)>|H|+2|Q| .
\end{equation}
\end{enumerate}
\end{proposition}

We prove (i) and (ii) in Sections~\ref{c:compression} and~\ref{c:sec:real}.
Part (iii) follows in Section~\ref{c:sec:phase} from a growth estimate
for a primitive in Section~\ref{c:primitive}.

\begin{proof}[Proof of Theorem~\ref{c:clamped} given Proposition~\ref{c:ingredients}]
Let \(Z=H_\Sigma\) and \(W=Q_\Sigma\). The triangle inequality gives
\(2\Re(Z+W)>|Z|+2|W|\), in particular \(\Re Z>0\).
Apply \eqref{c:reflect} at \(a=\sqrt3\) with \(\zeta=Z\) for \(-P\)
and with \(\zeta=-W\) for \(D\).
Let \(e_1\ge e_2\) be the two values of \(D(a)\). Summing over the two
subintervals and using \eqref{c:real} gives
\begin{align*}
 \Re(P_\Sigma Z)&\ge M(2\Re Z-|Z|),\\
 \Re(D_\Sigma W)&\ge(e_1+e_2)\Re W-e_1|W|\ge-(e_1+e_2/2)(|W|-\Re W).
\end{align*}
In the first line the two terms \(|Z|\pm\Im Z\) are nonnegative and
sum to \(2|Z|\). The same observation applies to \(W\) in the second line.
The last inequality follows by dropping the nonnegative term
\(e_2(|W|+\Re W)/2\). The factor \(4/3\) in \eqref{c:real} ensures
that \(e_1+e_2/2\le2M\). Consequently
\[
 \Re\Delta\ge M\big(2\Re(Z+W)-|Z|-2|W|\big)>0 ,
\]
contradicting \eqref{c:det}. Lemma~\ref{c:cross} completes the proof.
\end{proof}

\section{The two columns of the Dirichlet-to-Neumann map}\label{c:sec:metric}

For the first column of \eqref{c:map}, \(f(0)=1\) and \(b(0)=0\).
Thus \(f=g_\nu\) satisfies the moment condition \(\ell(g_\nu)=0\)
in place of a boundary condition at \(L\). By choosing an equivalent
inner product we can impose this condition by orthogonal projection
and retain self-adjointness of the compressed Dirichlet inverse.
The spectral theorem then gives representations of \(-P\) and \(D\)
with positive coefficients, from which \eqref{c:reflect} follows.
For the second column, \(f(0)=0\) and \(b(0)=1\). We use the same
projection to estimate the argument of the common denominator of
the two entries.

\subsection{The moment as an orthogonality condition}\label{c:orthogonal}

Fix \(L>0\) with \(0<\eta L^2<\pi^2\), as on either side of the
critical level by \eqref{c:parameters}. On
\(\mathcal X=L^2((0,L),x\dd x)\), let \(\T f\) be the solution of
\[
 -r''-\eta r=xf,\qquad r(0)=r(L)=0 .
\]
The form \(\int(|r'|^2-\eta |r|^2)\) is coercive on \(H^1_0(0,L)\).
The compact embedding into \(\mathcal X\) gives a compact, positive,
injective self-adjoint inverse \(\T\), and
\(\T:\mathcal X\to H^2(0,L)\) is bounded since \(xf\in L^2(0,L)\).
Let \(u,v_0\) solve \(w''+\eta w=0\) with endpoint values \((0,1),(1,0)\),
respectively. Every solution of the first equation of \eqref{c:family} satisfies
\begin{equation}\label{c:lift}
 (I+\nu\T)f=f(0)v_0+f(L)u .
\end{equation}
The no-slip condition determines \(v,v'\) at the wall but leaves
\(f(L)\) free. For \(\varrho>0\) this trace is proportional to
the wall shear associated with the perturbation. Indeed, let
\(u_\parallel\) be the horizontal component along \(\q\). In the original coordinate,
incompressibility gives \(\partial_y v=-\ii\varrho u_\parallel\) and hence
\(f(L)=\partial_y^2v=-\ii\varrho\,\partial_y u_\parallel\) at the wall.

If \(u\) were orthogonal to \(\ker\ell\), projecting
\eqref{c:lift} onto this subspace would eliminate the unknown
trace \(f(L)\). However, the Riesz representative of \(\ell\) in
\(\mathcal X\) is \(S/x\). We therefore seek an equivalent inner
product in which \(u\) represents \(\ell\) and \(\T\) remains
self-adjoint. We construct it by assigning a positive weight to
each eigenvector of \(\T\). The first assertion of the next lemma
ensures the positivity of these weights, and the second determines
the sign of the coefficients in the expansion of \(D\).

\begin{lemma}[Signs of two oscillatory integrals]\label{c:osc}
Let \(t>0\) and \(y''+(\eta+tx)y=0\) with real data.
If \(y(L)=0\), \(y'(L)=-1\), then \(\ell(y)>0\).
If \(y(0)=0\), \(y'(0)=1\), then \(\int e^{-\kappa x}y>0\).
\end{lemma}

\begin{proof}
Let \(V=\eta+tx\) and \(\mathcal E(w)=2ww''-(w')^2+Vw^2\).
For any primitive \(J'=y\), differentiation~gives
\begin{equation}\label{c:twosigns}
 \mathcal E(y)'=-ty^2,\qquad \mathcal E(J)'=tJ^2 .
\end{equation}
For the terminal data, \(B=-\mathcal E(y)=y'^2+Vy^2\) increases to
one. In particular, \(|y'|<1\) on \([0,L)\). Since \(xS'\ge S\),
\(w=S/V\) increases from zero. Integrating by parts yields
\begin{equation}\label{c:back}
 \ell(y)=-\int w y''=\int w'(1+y')>0 .
\end{equation}
For the initial data choose \(J(0)=0\). Then \(\mathcal E(J)\) grows from
zero and would be nonpositive at any further zero of \(J\). Since \(J(x)\sim x^2/2\) at the origin, \(J\) stays
positive on \((0,L]\), and
\(\int e^{-\kappa x}y=e^{-\kappa L}J(L)+\kappa\int e^{-\kappa x}J>0\).
\end{proof}

\begin{lemma}[Change of inner product]\label{c:metric}
There is an equivalent inner product \(\ip{\cdot}{\cdot}_*\) on \(\mathcal X\)
such that \(\ell(f)=\ip{f}{u}_*\) and \(\T\) is positive and self-adjoint.
\end{lemma}

\begin{proof}
Take a real orthonormal eigenbasis \(\varphi_n\) of \(\T\) with eigenvalues
\(1/t_n\). Green's formula gives the coordinates
\(u_n=\int xu\varphi_n=-\varphi_n'(L)/t_n\). The required diagonal weights
are therefore
\[
 w_n=\frac{\ell(\varphi_n)}{u_n}=t_n\ell(y_n)>0,\qquad
 y_n=-\frac{\varphi_n}{\varphi_n'(L)},
\]
by Lemma~\ref{c:osc}. We check that they are bounded above and away from zero.

For \(t=t_n\), \(y=y_n\), consider \(B,w\) from the proof of
Lemma~\ref{c:osc}. Since \(y\) vanishes at both ends and \(B'=ty^2\),
\[
 t\int y^2\le1,\qquad L=\int(xB-yy')'=\int(2\eta+3tx)y^2 .
\]
By \eqref{c:back}, \(w_n\le2tw(L)\le2S(L)/L\). In the other direction
\(2(1+y')\ge1-B\) and \(S(x)\ge x\) imply
\[
 2w_n\ge t\int w'(1-B)=t^2\int wy^2
 \ge\frac{t^2\int xy^2}{\eta+tL}
 \ge\frac{tL-2\eta}{3(\eta+tL)} .
\]
By compactness \(t_n\to\infty\), so the lower bound tends to
\(1/3\). Since each \(w_n\) is positive, the weights are uniformly
bounded away from zero. Hence \(\ip{f}{h}_*=\sum_n w_n f_n\bar h_n\)
defines an equivalent inner product in which \(\T\) is positive
and self-adjoint. Since \(S/x\in\mathcal X\), the identity
\(\ell(f)=\ip{f}{u}_*\) extends to all of \(\mathcal X\) by continuity.
\end{proof}

\subsection{Spectral representation of the first column}\label{c:compression}
Let \(\Pi\) be the orthogonal projection in this inner product onto
\(\mathcal Y=u^\perp=\ker\ell\). The compression \(\K=\Pi\T|_{\mathcal Y}\)
is compact, positive, injective and self-adjoint on \(\mathcal Y\).
Its quadratic form is the restriction of that of \(\T\).
If \(q(\nu)=0\), then \(f_1\in\mathcal Y\), and projection in
\eqref{c:lift} gives \((I+\nu\K)f_1=0\). Thus any zero of \(q\)
must be negative real, proving the first assertion of
Proposition~\ref{c:ingredients}(i). For \(\Re\nu\ge0\) the same
projection applied to \(g_\nu\) gives
\begin{equation}\label{c:compressed}
 g_\nu=(I+\nu\K)^{-1}g_0,\qquad g_0=\Pi v_0 .
\end{equation}
By \eqref{c:map}, \(-P=g_\nu'(0)\) and \(D=\int Cg_\nu\).
The comparison of these quantities at real and imaginary values of
\(\nu\) relies on the positivity of the coefficients in both spectral
expansions.

\begin{lemma}[Positive spectral representation]\label{c:spectral}
For \(F=-P\) or \(F=D\) there is a summable sequence of positive
numbers \(b_j\) such that
\begin{equation}\label{c:sum}
 F(\nu)=F(0)-\sum_j\frac{\nu b_j}{1+\nu\mu_j},\qquad \Re\nu\ge0,
\end{equation}
where \(\mu_j\) are the eigenvalues of \(\K\).
\end{lemma}

\begin{proof}
For a real eigenfunction \(\K\psi=\psi/t\) we have
\(\psi''+(\eta+tx)\psi=0\) and \(\psi(0)=0\), since projection subtracts a
multiple of \(u\). Hence the eigenvalue is simple and we can normalize by
\(\psi'(0)=1\). Both functionals
\(\mathcal Bf=f'(0)\) and \(\mathcal Bf=\int Cf\) satisfy \(\mathcal B\psi>0\).
For the second functional this follows from \(\ell(\psi)=0\), \(C-\kappa S=e^{-\kappa x}\)
and Lemma~\ref{c:osc}.

We also need the sign of the coefficient of \(g_0\) along \(\psi\).
Let \(y\) be the solution with terminal data in Lemma~\ref{c:osc}
at the same \(t\). The Wronskian gives \(y(0)=\psi(L)\).
This value cannot vanish, since then \(\psi\) would be proportional to \(y\),
contrary to \(\ell(\psi)=0<\ell(y)\). By \eqref{c:lift},
\[
 (I-t\T)y=\psi(L)v_0,\qquad (I-t\T)\psi=\psi(L)u .
\]
Self-adjointness in the new inner product gives
\(\ip{(I-t\T)y}{\psi}_*=\ip{y}{(I-t\T)\psi}_*\).
Cancelling the common real factor \(\psi(L)\) yields
\[
 \ip{g_0}{\psi}_*=\ip{v_0}{\psi}_*=\ip{y}{u}_*=\ell(y)>0 .
\]
Since \(F(\nu)=\mathcal B g_\nu\) and
\(g_\nu-g_0=-\nu\K(I+\nu\K)^{-1}g_0\) by \eqref{c:compressed}, the
spectral theorem gives \eqref{c:sum}. For \(\K\psi_j=\mu_j\psi_j\)
with the above normalization,
\[
 b_j=\mu_j\mathcal B\psi_j\,\frac{\ip{g_0}{\psi_j}_*}{\|\psi_j\|_*^2}.
\]
The derivative trace is unbounded on \(\mathcal X\), but
\(\mathcal B\K\) is bounded on \(\mathcal Y\) for either choice of
\(\mathcal B\). Indeed, \(\T\) maps boundedly into \(H^2\) and \(\Pi\)
subtracts a multiple of the smooth function \(u\).
We may thus apply \(\mathcal B\K\) to the expansion of
\((I+\nu\K)^{-1}g_0\) in \(\mathcal Y\). Cauchy--Schwarz applied
to the coordinates of \(g_0\) and of the representing vector of
\(\mathcal B\K\) gives \(\sum b_j<\infty\).
\end{proof}

\begin{proof}[Proof of Proposition~\ref{c:ingredients}(i)]
Lemma~\ref{c:spectral} reduces the comparison to a circle in
the complex plane. For each \(\mu>0\) we have
\[
 \frac{2(a-\sigma\ii)(1+a\mu)}{(1+a^2)(1+\sigma\ii\mu)}
 =\frac{1+\sigma\ii a}{a+\sigma\ii}\,
   \frac{1-\sigma\ii\mu}{1+\sigma\ii\mu}-\sigma\ii ,
\]
whose right side is a unit complex number minus \(\sigma\ii\).
At \(\mu=\mu_j\) multiply by \((1+a^2)b_j/(1+a\mu_j)^2\) and sum. By
\eqref{c:sum} the left side becomes \(2(F(\sigma\ii)-F(a))\), and the
multipliers sum to \(-\dot F\). Taking the real part after multiplication
by \(\zeta\) gives \eqref{c:reflect}.
\end{proof}

\subsection{Estimates for the first column at a real parameter}\label{c:sec:real}
The constant \(M\) in \eqref{c:real} must be valid on both
intervals, even if their lengths differ substantially. We shall
take \(M\) to be the outward normal derivative at zero of the
following comparison function on the longer interval.
For real \(\nu\ge0\) let
\[
 h''=(\nu x-\eta)h,\qquad h(0)=1,\quad h(L)=0,\qquad
 m=-h'(0),\quad A=\int h,\quad N=\int h^2 .
\]
Subscripts on \(h,m,A\) denote partial derivatives, with the other
parameters fixed. On every subinterval the Dirichlet form of
\(-\partial_x^2-\eta+\nu x\) is positive. Testing with the negative
part gives the comparison principle. In particular \(h,f_1\) are
positive in the interior, since a second zero of \(f_1\) would
contradict positivity of the form.

\begin{lemma}\label{c:ratio}
For fixed \(\eta,L,\kappa\), \(P-m\) is positive and nonincreasing in \(\nu\),
and \(D/A\) is positive, nondecreasing and at most one.
\end{lemma}

\begin{proof}
For \(y=h,f_1\) let \(y_\nu=\partial_\nu y\). The identity
\begin{equation}\label{c:wronskian}
 (y_\nu'y-y'y_\nu)'=xy^2
\end{equation}
integrated from the endpoint where \(y\) vanishes shows that
\(\partial_\nu\log f_1\) increases in \(x\) and \(\partial_\nu\log h\) decreases.
Both tend to zero as \(x\downarrow0\), since \(h(0)=1\) and
\(f_1(x)=x+O(x^3)\) with the same leading term for every \(\nu\). Thus
\(P-m=\ell(h)/\ell(f_1)\) is positive and nonincreasing. The identity \((g_\nu/f_1)'=-1/f_1^2\)
also shows that \(g_\nu/f_1\) decreases strictly. Since \(\ell(g_\nu)=0\),
\(g_\nu\) changes sign exactly once, from positive to negative.
The strict decrease of \(C/S\) then gives \(D>0\).

Let \(E=C-\kappa S=e^{-\kappa x}\). Since
\(g_\nu=h-f_1\ell(h)/\ell(f_1)\) and \(\ell(g_\nu)=0\),
\[
 \frac DA=\frac{\int Eh}{\int h}
 \left(1-\frac{\int Ef_1}{\int Sf_1}\frac{\int Sh}{\int Eh}\right).
\]
Differentiating a weighted mean of a fixed function with respect to
\(\nu\) gives its covariance with the logarithmic derivative of
the weight. Since \(E\) and \(\partial_\nu\log h\) are nonincreasing
in \(x\), the mean of \(E\) with weight \(h\) is nondecreasing in
\(\nu\). The means of \(E/S\) with weight \(Sf_1\) and of \(S/E\)
with weight \(Eh\) are nonincreasing by the same argument, since
in each pair the integrand and the logarithmic derivative of the
weight are monotone in opposite directions.
Thus both factors on the right are positive, nondecreasing and at
most one.
\end{proof}

\begin{proof}[Proof of Proposition~\ref{c:ingredients}(ii)]
We first allow any \(\nu=a\ge3/2\). Differentiation and integration
from \(x\) to the wall give
\begin{equation}\label{c:tail}
 h'(x)^2-(ax-\eta)h(x)^2=h'(L)^2+a\int_x^L h(t)^2\dd t.
\end{equation}
It follows that \(h\) is log-concave and \(aN\le m^2+\eta\).
To see that \(m>1/2\), increase \(\eta\) from zero at fixed \(a,L\).
Initially \(m>0\) by convexity. If \(0\le m\le1/2\), then \(N<1/3\) by
\eqref{c:tail} and \(\eta<1/4\). This contradicts
\[
 \tfrac14=\left(\int hh'\right)^2\le N\int h'^2\le N(m+\eta N).
\]
Continuity gives the assertion.

Log-concavity and \(h(0)=1\) imply \(h(x+t)\le h(x)h(t)\) for \(x+t\le L\)
and \(-h'\ge mh\). Integrate \(h(2x)\le h(x)^2\) up to \(L/2\) and
\(-(h^2)'\ge2mh^2\) up to \(L\). Together with \eqref{c:tail} this yields
\begin{equation}\label{c:envelope}
 \frac{A}{m}\le\frac{2N}{m}\le
 \min\left\{\frac2a\left(m+\frac1{4m}\right),\,\frac1{m^2}\right\}.
\end{equation}
For \eqref{c:real} we need a bound of \(4/3\) in \eqref{c:envelope}.
The second bound suffices for \(m\ge m_*=\sqrt3/2\). The first
increases for \(m>1/2\), so it suffices throughout \(1/2<m<m_*\)
precisely when
\[
 a\ge \frac32\left(m_*+\frac1{4m_*}\right)=\sqrt3 .
\]
Since \(a+a^{-1}\) in the dilation estimate below increases with
\(a\) in this range, we take the least admissible value. With this
choice \(a,\ii,-\ii\) are the vertices of an equilateral triangle
and \(\dot F=4F'(a)\).

To bound both derivatives, differentiate in \(\eta\) at fixed \(L\).
The counterpart of \eqref{c:wronskian} has right side \(-h^2\). Consequently
\[
 \partial_x\partial_\eta\log h(x)=
 \int_0^{L-x}\frac{h(x+t)^2}{h(x)^2}\dd t\le N=-m_\eta .
\]
Hence \(A_\eta\le N\int xh\le NA/m\), the last inequality following by
integrating \(-xh'\ge mxh\). The dilation \(h(tx)\) corresponds to
\((t^3\nu,t^2\eta,L/t)\) and replaces \(m,A\) by \(tm\) and \(A/t\),
respectively. Differentiation at \(t=1\) gives
\[
 3am_\nu=m-2\eta m_\eta+Lm_L,\qquad
 -3aA_\nu=A+2\eta A_\eta-LA_L .
\]
Here \(h_L(x)=-h'(L)f_1(x)/f_1(L)>0\) in the interior by differentiation
of the endpoint data. Thus \(m_L\le0\le A_L\).
At \(a=\sqrt3\) we obtain
\[
 \max\left\{\frac{\dot m}m,-\frac{\dot A}A\right\}
 \le\frac{a+a^{-1}}3\left(1+\frac{2\eta N}m\right)
 \le\frac4{3\sqrt3}\left(1+\frac{4\eta}3\right)<1
\]
since \(\eta<2/9\) by \eqref{c:parameters}.

Take \(M=m\) on the longer interval. By \eqref{c:wronskian},
\(m_\nu=\int xh^2\). Since \(h\) increases with the interval length,
\(m_\nu\) and \(N\) are largest where \(m\) is smallest.
Lemma~\ref{c:ratio} gives on either interval
\[
 \dot P\le4m_\nu\le M\le P,\qquad D\le2N\le4M/3,\qquad
 -\dot D/D\le-\dot A/A<1 .
\]
Finally \(-\dot D>0\) by \eqref{c:sum}.
\end{proof}

\subsection{The second column and growth of a primitive}\label{c:sec:growth}\label{c:primitive}

The denominator \(\ell(f_1)\) is common to the entries \(-Q,H\)
of \eqref{c:map}. The moments in the numerator and denominator of
\(H\) both have the form
\[
 \int_0^L h f_1=h(L)G(L)-\int_0^L h'G,\qquad
 G(x)=\int_0^x f_1,\qquad h\in\{S,C\} .
\]
Comparing the phases of these moments requires an estimate of the
integral on the right relative to the endpoint term. We therefore
study the growth of \(G\) on every initial interval. By conjugation
it suffices to take \(\nu=\ii\).

\begin{lemma}[Growth of the primitive]\label{c:growth}
Let \(f_1''=(\ii x-\eta)f_1\), \(f_1(0)=0\), \(f_1'(0)=1\) and
\(G(x)=\int_0^x f_1(s)\dd s\). If \(0<\eta L^2<\pi^2\) and \(100\eta^3<1\), then
for \(0<x\le L\),
\begin{equation}\label{c:growthbounds}
 x\frac{\dd}{\dd x}\log|G(x)|>\frac32,\qquad
 |G(x)|\ge \frac25 x^2 .
\end{equation}
\end{lemma}

\begin{proof}
On an initial interval of length \(L_0\le L\), let
\(t=x/L_0\), \(g(t)=G(L_0t)/L_0^2\), \(u=\eta L_0^2\) and \(\tau=L_0^3\).~Then
\[
 g'''+(u-\ii\tau t)g'=0,\quad
 g(0)=g'(0)=0,\quad g''(0)=1,\qquad
 u<\pi^2,\quad \tau>10u^{3/2}.
\]
Both \(x(\log|G|)'\) and \(|G|/x^2\) are invariant under this
rescaling. In proving either inequality by contradiction, we may
therefore choose \(L_0\) so that equality first holds at \(t=1\).

\step{Amplitude and phase}
Up to the first positive zero, if any, let \(g=a e^{\ii\phi}\),
where \(a=|g|\). Since \(g(t)=t^2/2+O(t^4)\), the phase extends
smoothly to the origin with \(\phi(0)=0\). Define
\[
 J=a\phi',\qquad E=2aa''-(a')^2+ua^2,\qquad
 m(t)=\Re\left(\frac{\int_0^t g(s)^2\dd s}{g(t)^2}\right).
\]
The calculation leading to \eqref{c:twosigns}, in bilinear and
Hermitian form, gives
\[
 2gg''-(g')^2+(u-\ii\tau t)g^2=-\ii\tau\int_0^t g(s)^2\dd s,\qquad
 \big(2\Re(g''\bar g)-|g'|^2+u|g|^2\big)'=-2\tau t aJ .
\]
Taking imaginary parts in the first identity after division by \(g^2\)
gives the equation for \(J\). The quantity differentiated in the second
identity is \(E-3J^2\). Hence
\begin{equation}\label{c:phaseenergy}
 J'=\tfrac{\tau}2(t-m)a,\qquad E'=\tau(t-3m)aJ .
\end{equation}

\step{Logarithmic growth}
The logarithmic derivative \(\gamma=ta'/a\) with respect to
\(\log t\) tends to \(2\) as \(t\downarrow0\) since \(g(t)\sim t^2/2\).
Suppose it first reaches \(3/2\) at \(t=1\). Since \(a\) is increasing up to
this point, it cannot vanish on \((0,1]\). For \(s\le t\) we have
\(a(s)/a(t)\le(s/t)^{3/2}\), whence
\(|m|\le\int_0^t(s/t)^3\dd s=t/4\).
By \eqref{c:phaseenergy},
\[
 J'\ge\tfrac38\tau t a,\qquad
 (E-J^2/3)'=\tfrac23\tau(t-4m)aJ\ge0,
\]
since \(J(0)=0\). The exponent \(3/2\) was chosen to ensure \(t-4m\ge0\).
As \(E(0)=0\), the function \(r=\sqrt a\) satisfies
\begin{equation}\label{c:radial}
 4r^3(r''+ur/4)=E\ge J^2/3 .
\end{equation}
Since \(E\ge0\) and \(r\) is increasing, \(r''\ge-ur(1)/4\).
Integrating backwards with \(r'(1)=3r(1)/4\) yields
\[
 \frac{r(1-s)}{r(1)}\ge 1-\frac{3s}4-\frac{us^2}8 .
\]
At \(s=1\) this forces \(u\ge2\). Let \(b=\sqrt{u/2}\ge1\).
On \([0,1/b]\) both \(1-s\) and \(r(1-s)/r(1)\) are at least \(1-bs\),
since \(3/4+us/8\le3/4+b/4\le b\).
Integration of the lower bound on \(J'\) therefore gives
\[
 \frac{J(1)}{a(1)}\ge
 \frac{3\tau}{8}\int_0^{1/b}(1-bs)^3\dd s
 =\frac{3\tau}{32b}>\frac54 u .
\]
Hence \(E(1)/a(1)^2>25u^2/48>u\) by \eqref{c:radial} and \(u\ge2\). This contradicts
\(\gamma'(1)\le0\), since
\[
 2t\gamma'=2\gamma-\gamma^2+t^2(E/a^2-u).
\]
Thus the logarithmic derivative stays above \(3/2\). In particular
\(|m(t)|\le t/4\) and \eqref{c:radial} hold throughout the interval.

\step{Quadratic growth}
Suppose \(r(t)/t\), initially \(1/\sqrt2\), first reaches \(c=\sqrt{2/5}\) at
\(t=1\). Then \(ct\le r(t)\le ct^{3/4}\), by the choice of the first
point of equality and the logarithmic derivative estimate, respectively.
Hence
\[
 J(t)\ge\frac{3\tau c^2}{32}t^4,\qquad
 r''+ur/4\ge\frac{J^2}{12r^3}
 \ge \frac{3\tau^2c}{4096}t^{23/4}
 \ge \frac{3\tau^2c}{4096}t^6 .
\]
For \(\omega=\sqrt u/2<\pi/2\) the sine kernel is positive, and
\(\sin y\ge y-y^3/6\) gives
\[
 \int_0^1 t^6\frac{\sin(\omega(1-t))}{\omega}\dd t
 \ge\frac1{56}-\frac u{20160}>\frac1{60}.
\]
Integrating from \(r(0)=0\), \(r'(0)=1/\sqrt2\) and dividing by \(c\) gives
\[
 1=\frac{r(1)}c\ge\frac{\sin\omega}{\sqrt2 c\omega}
       +\frac{3\tau^2}{4096\cdot60}
 >\frac{10}{9}\left(1-\frac u{24}\right)+\frac{5u^3}{4096}
 \ge\frac{730}{729}.
\]
The last cubic takes its minimum at \(u=32/9\). This contradiction proves
the second assertion.
\end{proof}

\subsection{The phase of the wall moment}\label{c:sec:phase}

\begin{proof}[Proof of Proposition~\ref{c:ingredients}(iii)]
Take \(L_0=L\) in the proof of Lemma~\ref{c:growth}, so
\(g(t)=G(Lt)/L^2,\ u=\eta L^2\) and \(\tau=L^3\).
For \(K=\kappa L\) let
\(S_K(t)=\sinh(Kt)/K\), \(C_K=S_K'\), \(S_*=S_K(1)\ge1\) and \(C_*=C_K(1)\),
with the limiting values at \(K=0\). After rescaling,
\[
 U=\int_0^1 S_K g',\quad V=\int_0^1 C_K g',\qquad
 LH=V/U,\quad L^3 Q=1/U .
\]
With \(\delta=2/5\), the two bounds \eqref{c:growthbounds} give
\(|g(t)|\le t^{3/2}|g(1)|\) and \(|g(1)|\ge\delta\).

\step{Relative phase of the two moments}
Integration by parts and the subtraction formula for hyperbolic
functions give
\[
 |V|\ge |g(1)|\left(C_*-\int_0^1 t C_K'(t)\dd t\right)
 =S_* |g(1)|,\qquad
 S_*V-C_*U=\int_0^1 C_K(1-t)g(t)\dd t .
\]
The integral in the second identity has modulus at most
\(\delta S_*|g(1)|\), since \(C_K(1-t)\) and \(t^{3/2}\) are oppositely
monotone and \(\int_0^1t^{3/2}\dd t=\delta\).
Pairing the second identity with \(V\) and \(U\), respectively,~yields
\[
 C_*\Re(U\bar V)\ge S_*|V|(|V|-\delta|g(1)|)>0,\qquad
 |\Im(V\bar U)|\le\delta |g(1)|\,|U|.
\]
Consequently \(\Re H>0\) and \(|\Im H|\le\delta|H|\).
We claim that \(|Q|-\Re Q<\delta|H|\). This proves \eqref{c:phase}, since
\[
 \big(\tfrac12|H|+|Q|-\Re Q\big)^2+(\Im H)^2
 \le\big((\tfrac12+\delta)^2+\delta^2\big)|H|^2<|H|^2 .
\]
In terms of an argument \(\theta\) of \(U\) the claim reduces to
\begin{equation}\label{c:cost}
 1-\cos\theta<\delta L^2|V|.
\end{equation}

\step{Phase of the denominator}
To estimate the argument of \(U\), we apply the compression
of Section~\ref{c:compression} on intervals of varying length.
Normalizing the solution to have unit moment gives a bound on
the logarithmic derivative of the moment with respect to the
endpoint. Let \(F(t;z)\) solve \(F''=(zt-u)F\) with \(F(0)=0\) and \(F'(0)=1\). Set
\(U_t(z)=\int_0^t S_K(s)F(s;z)\dd s\). Thus \(U=U_1(\ii\tau)\).
On every \([0,t]\), \(0<t\le1\), we have \(ut^2<\pi^2\). The compression
argument preceding \eqref{c:compressed}, with \(u,K\) in place of
\(\eta,\kappa\), gives \(U_t(z)\ne0\) for \(\Re z\ge0\).
Since \(U_t(\ii\tau)\sim t^3/3\) as \(t\downarrow0\), we choose its
continuous argument to tend to zero there. If \(\theta\) denotes
its value at \(t=1\), we claim that
\begin{equation}\label{c:argument}
 0\le\theta\le\tau\, U_1'(0)/U_1(0),
\end{equation}
where the prime on \(U_t\) denotes differentiation with respect to \(z\).

For fixed \(t\), let \(Y_z=F(\cdot;z)/U_t(z)\), \(B(z)=Y_z(t)\),
and let \(u_R\) solve the equation at \(z=0\) with endpoint values
\((0,1)\) on \([0,t]\). In the inner product of Lemma~\ref{c:metric}
on this interval,
\[
 \ip{Y_z}{u_R}_*=1,\qquad (I+z\T)Y_z=B(z)u_R .
\]
Let \(Y=Y_{\ii\tau}\) and \(d_0=Y-Y_0\). Since \(d_0\perp u_R\)
and \(Y_0=B(0)u_R\),
testing with \(d_0\) gives
\(\|d_0\|_*^2+\ii\tau\ip{\T Y}{d_0}_*=0\).
Thus \(\Re\ip{\T Y}{d_0}_*=0\). Since \(\ip{Y_z}{u_R}_*=1\),
the \(z\)-derivative of \(Y_z\) at zero is orthogonal to \(Y_0\).
Differentiating the second identity at zero and testing with \(Y_0\)
therefore gives \(B'(0)=\ip{\T Y_0}{Y_0}_*\). Testing the
original equation at \(\ii\tau\) with \(Y\) then gives
\[
 0\le \frac{\Im B(\ii\tau)}{\tau}
 =\ip{\T Y}{Y}_*= B'(0)-\ip{\T d_0}{d_0}_*\le B'(0).
\]
Multiply by \(S_K(t)\) and integrate in \(t\), using
\(S_K(t)B(z)=\partial_t\log U_t(z)\). The terms at the lower endpoint
vanish because \(3U_t(z)/t^3\to1\) locally uniformly in \(z\),
with convergence of the \(z\)-derivative by holomorphy.
This proves \eqref{c:argument}.

\step{Estimate of the derivative at zero}
Let \(F_0(t)=\sin(t\sqrt u)/\sqrt u\) and \(A(t)=\int_0^t s F_0(s)\dd s\).
Since \(uA=F_0-t F_0'\), substitution gives \(\partial_z F(t;0)=t A(t)/4\).
Using \(t\le S_K(t)\le S_*t\) and integrating~by parts yields
\[
 \frac{U_1'(0)}{U_1(0)}
 \le\frac{S_*}{4}\frac{\int_0^1t^2 A(t)\dd t}{A(1)}
 =\frac{S_*}{12}\left(1-\frac{\int_0^1 t^4F_0(t)\dd t}
 {\int_0^1 tF_0(t)\dd t}\right).
\]
By the Wronskian, \(F_0(t)/\sin(\pi t)\) increases on \((0,1)\).
The mean of \(t^3\) under \(tF_0(t)\dd t\) is therefore bounded below by
\[
 \frac{\int_0^1 t^4\sin(\pi t)\dd t}{\int_0^1t\sin(\pi t)\dd t}
 =1-\frac{12}{\pi^2}+\frac{48}{\pi^4}
 =\frac14+\frac34\left(1-\frac8{\pi^2}\right)^2 .
\]
Thus \(\theta\le\tau S_*/16\). As \(|V|\ge\delta S_*\) and \(\tau=L^3\),
\[
 1-\cos\theta\le\theta^{2/3}
 \le L^2(S_*/16)^{2/3}<\delta^2 L^2 S_*\le\delta L^2|V| .
\]
For the first inequality, let \(s=\theta/2\). It suffices to show that
\(|\sin s|^3\le s/\sqrt2\). For \(0<s\le\sqrt2\), Taylor's inequality gives
\(\sin s/s\le1-3s^2/20\) and the maximum of \(s^2(1-3s^2/20)^3\) is
\(45/64<1/\sqrt2\). The case \(s\ge\sqrt2\) is immediate. This proves
\eqref{c:cost} and completes the proof of Proposition~\ref{c:ingredients}.
\end{proof}
\section{The Couette spectrum on the layer and on periodic cells}\label{c:sec:velocity}

It remains to characterize equality in \eqref{c:edge} and to
bound the resolvent uniformly in the horizontal wavevector.

\subsection{Solenoidal spaces and regularity}
For \(I=(-1,1)\) and \(\nabla_{\q}p=(\ii\alpha p,p',\ii\xi_3 p)\),
let \(\HH_{\q}\) denote the orthogonal complement of
\(\nabla_{\q}H^1(I)\) in \(L^2(I)^3\) and \(\PP_{\q}\) the
orthogonal projection onto \(\HH_{\q}\). The form domain is \(\VV_{\q}=\HH_{\q}\cap H^1_0(I)^3\).
For \(\varrho>0\) let \(u_\parallel,u_\perp\) be the components of
\((u,w)\) in the frame \(\q/\varrho,(-\xi_3,\alpha)/\varrho\). Integration by parts gives
\begin{equation}\label{c:div}
 \U\in\HH_{\q}\quad\Longleftrightarrow\quad
 v\in H^1_0(I),\qquad u_\parallel=\ii v'/\varrho,\qquad
 u_\perp\in L^2(I).
\end{equation}
At \(\varrho=0\) the two horizontal components are arbitrary and
\(v=0\). In either case \(\VV_{\q}\) is dense in \(\HH_{\q}\).
Indeed, for \(\varrho>0\) it suffices to approximate \(v\) in
\(H^1_0\) and \(u_\perp\) in \(L^2\) by smooth functions of compact
support.

The horizontal Fourier transform identifies \(\HH\) with the
space of square-integrable fields taking values in \(\HH_{\q}\)
almost everywhere. Under this identification \(\PP\) acts
fiberwise as \(\PP_{\q}\). To check orthogonality to gradients it
suffices to test against \(\nabla_{\q}p\) for a countable dense set of
\(p\in H^1(I)\), multiplied by arbitrary horizontal Fourier cutoffs of bounded support.
The projections onto gradients are measurable, being strong limits of
projections onto the finite spans of these fields. The corresponding
form space \(\VV=\HH\cap H^1_0(\Omega)^3\) consists of the fields in
\(\VV_{\q}\) with finite integrated \(H^1\) norm, including the horizontal
derivatives. For density in \(\HH\), first restrict the Fourier variables
to \(\delta<\varrho<\delta^{-1}\). On this set, by \eqref{c:div},
the velocity norm is uniformly equivalent to the \(H^1_0\times L^2\)
norm of \((v,u_\perp)\). We can therefore approximate by finite sums
of products of frequency cutoffs and smooth compactly supported
functions of \(y\), and then let \(\delta\downarrow0\). In a periodic
cell we approximate the horizontal mean separately.

We next derive an estimate for the Stokes problem that is uniform
in the horizontal frequency. Given \(\boldsymbol F\in\HH_{\q}\),
let \(\U\in\VV_{\q}\) satisfy
\begin{equation}\label{c:stokes}
 \ip{\U'}{\V'}+(1+\varrho^2)\ip{\U}{\V}=\ip{\boldsymbol F}{\V}
 \qquad(\V\in\VV_{\q}).
\end{equation}
Then with an absolute constant \(C\),
\begin{equation}\label{c:h2}
 (1+\varrho^2)\|\U\|_2+\sqrt{1+\varrho^2}\|\U'\|_2+\|\U''\|_2
 \le C\|\boldsymbol F\|_2 .
\end{equation}
Testing with \(\U\) bounds the first two terms. At \(\varrho=0\)
the third follows directly from the equation. For \(\varrho>0\)
we define the pressure \(p\) in the sense of distributions by the
parallel component of
\[
 (1-\Delta_\varrho)\U+\nabla_{\q}p=\boldsymbol F .
\]
The perpendicular component follows from \eqref{c:stokes}. Testing with
an arbitrary compactly supported smooth normal component and the parallel
component in \eqref{c:div} gives the normal equation. Taking divergence
yields \(p''=\varrho^2p\). As \(v''=-\ii \varrho u_\parallel'\), the normal equation bounds
\(\|p'\|_2\) by \(C\|\boldsymbol F\|_2\). The pressure has the form
\(p=A\cosh(\varrho y)+B\sinh(\varrho y)\). Testing the parallel
equation against a fixed nonnegative even test function of integral one
bounds \(\varrho|A|\) by \(C\|\boldsymbol F\|_2\). Indeed, the odd
part integrates to zero, the weighted average of \(\cosh(\varrho y)\)
is at least one, and integration by parts transfers both derivatives
of \(u_\parallel\) to the test function. Moreover,
\[
 \varrho^2\|p\|_2^2-\|p'\|_2^2=2\varrho^2(|A|^2-|B|^2).
\]
Hence the full pressure gradient is bounded uniformly in frequency,
and the last estimate in \eqref{c:h2} follows from the equation.

To integrate \eqref{c:h2} over the Fourier variables we localize the
variational identity to bounded frequency bands away from zero. The
test functions are scalar cutoffs times a countable dense family
of smooth normal and transverse tests, with the parallel component
given by \eqref{c:div}. The normal tests are dense in \(H^2_0(I)\), as
required by the two zero traces. This gives \eqref{c:stokes} almost
everywhere, with a separate equation for the periodic mean.

We can now identify the domain of the operator in
\eqref{c:generator}. For sufficiently large real \(\lambda\), the
form of \(\lambda-L_R\) on \(\VV\) is coercive, since transport is
skew-symmetric and \(|\ip{v\ex}{\U}|\le\|\U\|_2^2/2\).
For the variational solution given by the Lax--Milgram lemma, we move
the lower-order terms to the right, project onto \(\HH\) and apply
\eqref{c:h2} to the resulting Stokes equation. Squaring and integrating
gives the full \(H^2\) estimate, including the mixed derivatives
from \(\varrho\|\U'\|_2\). Conversely, integration by parts shows that every field in
\(H^2\cap\VV\) satisfies the form identity with the projected
differential expression. This proves the asserted domain equality
and the bounded invertibility of \(\lambda-L_R\). In particular,
\(L_R\) is closed. The same argument on \(\VV_{\q}\) gives the
closed operator
\[
 L_R(\q)\U=\PP_{\q}(R^{-1}\Delta_\varrho\U-\ii\alpha y\U-v\ex),
 \qquad \mathcal D(L_R(\q))=\VV_{\q}\cap H^2(I)^3 .
\]
Each fiber has compact resolvent by the compact embedding on \(I\).

\subsection{The modal bound and the case of equality}
Let \(\lambda\) be an eigenvalue at frequency \(\q\). For \(\varrho>0\),
\(\|\nabla_\q p\|_2^2=\|p'\|_2^2+\varrho^2\|p\|_2^2\) gives closed
range of the gradient. Thus for some \(p\in H^1(I)\),
\[
 (\lambda+\ii\alpha y-R^{-1}\Delta_\varrho)\U+v\ex=-\nabla_\q p .
\]
If \(v=0\), the energy identity and the Dirichlet inequality give
\(\Re\lambda\le-(d+\varrho^2)/R\). Equality requires a constant horizontal
vector times \(\cos(\pi y/2)\). For \(\varrho>0\) the vector must
be perpendicular to \(\q\) by \eqref{c:div}, so the perpendicular
equation gives \(\lambda+\ii\alpha y+(d+\varrho^2)/R=0\)
throughout \(I\). Thus \(\alpha=0\).
Conversely, for \(\alpha=0\) the field \(\cos(\pi y/2)\ex\) gives equality,
also at \(\varrho=0\), where the operator acts as \(R^{-1}\partial_y^2\) on the horizontal components.

If \(v\ne0\), then \(\varrho>0\) and \eqref{c:div} gives \(v'(\pm1)=0\).
As in Section~\ref{c:sec:cut}, taking the divergence and using the
wall-normal equation yields \eqref{c:OS} with
\(z=R\lambda+\varrho^2\) and \(T=R\alpha\). The calculation holds
in the sense of distributions, and the resulting ordinary
differential equations imply smoothness up to the walls. By Theorem~\ref{c:clamped} the inequality
is strict. Since \(|\Im\lambda|\le|\alpha|+1/2\) by the velocity equation,
compactness of the resolvent precludes accumulation at the boundary
of the half-plane. This proves the modal assertion of Theorem~\ref{c:main}.

\begin{remark}
For an Orr--Sommerfeld mode with \(\varrho=\alpha>0\), set \(c_{\mathrm{ph}}=\ii\lambda/\alpha\).
With \(E=|v'|^2+\varrho^2|v|^2\), equation~\eqref{c:speed} gives
\(\Re c_{\mathrm{ph}}=\int yE/\int E\in(-1,1)\)
(compare the closed interval in \cite[Proposition~3.6]{BLMTW}).
The spectral bound fails for the numerical range. For comparison
with \cite{LT}, let \(\Lambda=\ii\alpha R-R\lambda\). Take
\(\alpha=1\) and \(v(y)=(1-y^2)^2e^{\ii y}\). In the energy
inner product the real part of the Rayleigh quotient is
\[
 \frac{\|\Delta_1 v\|_2^2-R\Im\int_{-1}^1 v'\bar v}
      {\|v'\|_2^2+\|v\|_2^2}=\frac{119}{10}-\frac R5 .
\]
At \(R=60\) this equals \(-1/10\), whereas every eigenvalue
satisfies \(\Re\Lambda>1+\pi^2/4\). Hence the operator is non-normal
in this inner product.
\end{remark}

\subsection{The spectral abscissa of the velocity operator}
\begin{proof}[Completion of the proof of Theorem~\ref{c:main}]
Fix \(R,\delta>0\). We claim that the fiber resolvents are uniformly bounded for
\(\Re\lambda\ge-d/R,\ |\lambda+d/R|\ge\delta\).
Otherwise there would be points \(\lambda_j\) in this region and
unit vectors \(\U_j\in\mathcal D(L_R(\q_j))\) with
\((\lambda_j-L_R(\q_j))\U_j\to0\). By \eqref{c:div},
\(\sqrt d\,\|v_j\|_2\le\varrho_j\) uniformly in direction. The energy identity gives
\[
 R^{-1}\|\U_j'\|_2^2+\Re\lambda_j+\varrho_j^2/R
 \le o(1)+\min(1/2,\varrho_j/\sqrt d),\qquad
 |\Im\lambda_j|\le o(1)+\varrho_j(1+1/\sqrt d).
\]
Thus \(\varrho_j\) and \(\lambda_j\) are bounded. Along any
subsequence with \(\varrho_j\to0\), the Dirichlet inequality
and the two estimates above imply \(\lambda_j\to-d/R\),
contrary to \(|\lambda_j+d/R|\ge\delta\). Passing to a subsequence,
we may therefore assume that \(\q_j\to\q\ne0\),
\(\lambda_j\to\lambda\) and \(\U_j\) converges weakly in \(H^1\)
and strongly in \(L^2\) to a unit vector in \(\VV_\q\).
For each test field in \(\VV_\q\), rotation of the horizontal frame
and multiplication of the parallel component by \(\varrho/\varrho_j\)
give a test field in \(\VV_{\q_j}\). These fields converge strongly
in \(H^1\). The limit of the \(\U_j\) therefore solves the homogeneous
variational problem. By \eqref{c:h2} this contradicts injectivity
of \(\lambda-L_R(\q)\).
For a sufficiently large positive spectral parameter, the Fourier
transform of the global \(H^2\) solution agrees almost everywhere
with the unique solution of the corresponding Fourier problem.
Lemma~\ref{fibres} therefore gives the same uniform resolvent
bound for the full operator. Since \(\delta>0\) was arbitrary, only
\(\lambda=-d/R\) remains.

At \(\lambda=-d/R\) only the zero fiber is exceptional. It gives
an eigenvector on the torus and Lemma~\ref{fibres} gives injectivity
and dense range in the infinite layer. For smooth \(\phi\) supported
in \(0<\varrho<\epsilon\) with \(\|\phi\|_2=1\), set
\[
 \widehat{\U}(\q,y)=\phi(\q)\cos(\pi y/2)(-\xi_3,0,\alpha)/\varrho .
\]
By \eqref{c:div} this is a unit field in the global domain.
The wall-normal diffusion cancels \(d/R\), the shear term vanishes and
\(\PP_\q\) is contractive. Hence
\(\|(L_R+d/R)\U\|_2\le\epsilon+\epsilon^2/R\), proving the continuous
spectrum assertion.
\end{proof}

\subsection{Removal of the horizontal mean}
\begin{corollary}[Couette flow without the horizontal mean]\label{c:sampling}
Let both horizontal periods equal \(\ell>0\), and let
\(D^{\mathrm C,\ne0}_\ell(R)\) denote \(-R\) times the spectral
abscissa on the subspace of velocities of zero horizontal mean
for almost every \(y\). For all \(R>0\),
\[
 D^{\mathrm C,\ne0}_\ell(R)
   =\frac{\pi^2}{4}+\left(\frac{2\pi}{\ell}\right)^2 .
\]
\end{corollary}
\begin{proof}
The restriction has compact resolvent and every remaining mode has
\(\varrho\ge2\pi/\ell\). Equality in \eqref{c:edge} holds for
\(\cos(\pi y/2)\exp(2\pi\ii x_3/\ell)\ex\).
\end{proof}

\setlength{\abovedisplayskip}{5pt plus 1pt minus 1pt}
\setlength{\belowdisplayskip}{5pt plus 1pt minus 1pt}

\part{Pipe Poiseuille flow}\label{part:pipe}
\section{Fourier decomposition of the pipe operator}\label{sec:operator}

We identify the limit of the Fourier operators as \(k\to0\)
through nonzero axial wavenumbers.

Let \(L_R=\LP\) and denote the velocity space of
\eqref{generator} by \(\mathcal H\). Define the positive Stokes
operator by the form \(\|\nabla u\|^2\) on
\(\mathcal V=\mathcal H\cap H^1_0\), with zero trace on the wall.
The scaled operator \(G_R=RL_R\) is a perturbation of the negative
Stokes operator with relative bound zero. Indeed,
\(\|\partial_z u\|\le\|\nabla u\|\), and the coupling
\(v\mapsto2R x\cdot v\) has norm at most \(2R\).

\subsection{Flux and the disk projection}

For smooth solenoidal fields supported away from the wall,
integration over the disk gives \(\partial_z\int_\D w\,\dd x=0\).
By density this holds in distributions on \(\mathcal H\). The
constant flux belongs to \(L^2(Z)\), so it vanishes when \(Z=\R\).
In a periodic pipe it is unrestricted.
For an axial Fourier mode \(e^{\ii kz}\) with \(k\ne0\), the
velocity and form spaces are
\[
 H_k=(\nabla_k H^1(\D))^\perp,\quad \nabla_k=(\nabla_x,\ii k),
 \qquad V_k=H_k\cap H^1_0(\D)^3 .
\]
Here \(\divg_k(v,w)=\divg_x v+\ii k w\).
Indeed, pairing an element \((h,g)\in\mathcal H^\perp\) with
\((\partial_z c,-\divg_x c)\) for arbitrary smooth compactly
supported transverse tests \(c\) gives
\(\partial_z h=\nabla_x g\) in distributions. Fourier transformation
and a countable dense family of transverse tests give
\(\ii k\widehat h=\nabla_x\widehat g\) on almost every fiber.
For \(k\ne0\) the pair \((\widehat h,\widehat g)\) is a gradient with potential
\(\widehat g/(\ii k)\in H^1(\D)\). Conversely, such a field of
gradients is orthogonal to every Fourier component with \(k\ne0\)
of the smooth fields defining \(\mathcal H\), by integration by parts.
The same tests at
fixed \(k\ne0\), with \(\partial_z\) replaced by \(\ii k\),
give density of \(V_k\) in \(H_k\). Plancherel's theorem then gives
the corresponding decompositions of the velocity space and the
Dirichlet form. In a periodic pipe the nonzero wavenumbers are
\(2\pi j/\ell\), \(j\in\mathbb Z\setminus\{0\}\).

At \(k=0\) the transverse space is
\((\nabla_x H^1(\D))^\perp\). Its fields have divergence-free
zero extensions, so contraction into the disk followed by
mollification gives density of compactly supported smooth solenoidal
fields. For the periodic mean the axial component is unrestricted.
We denote the resulting space by \(H_{\rm per}\). Its subspace
\(H_*\) defined by \(\int_\D w\,\dd x=0\) is the limiting space
as \(k\to0\). To preserve this constraint in the approximation of
\(w\), we subtract a multiple of a fixed smooth function of
compact support and unit integral.

\subsection{The solenoidal projection and the Stokes inverse}

To compare resolvents on the varying spaces \(H_k\), we construct
the projections and the Stokes inverses on the same \(L^2\) space.
At \(k=0\) the two choices of space differ by one dimension.

Let \(n\in\mathbb Z\) denote the azimuthal mode number and \(m=|n|\).
We suppress the factor \(e^{\ii n\theta}\) in cylindrical components.
For \(b=k^2\), let \(J=(-\Delta_x+b)_D^{-1}\) denote the Dirichlet
inverse, acting componentwise in Cartesian coordinates for vector
fields. Define
\[
 \mathfrak j_m(t)=m!\sum_{l\ge0}\frac{(-t/4)^l}{l!(m+l)!},
 \qquad
 \Phi_m(r)=r^m\mathfrak j_m(-br^2)/\mathfrak j_m(-b).
\]
Then \(\Phi_m\) is the regular radial solution of the homogeneous
equation for \(-\Delta_x+b\) of azimuthal order \(m\), normalized
by \(\Phi_m(1)=1\). For \(m\ne0\) let \(h=\nabla_k\Phi_m\).
Since \(\Phi_0=1+O(k^2)\), its gradient vanishes in the limit
\(k\to0\). For \(m=0\) we therefore choose the normalization
\(h=\nabla_k\Phi_0/(\ii k)\), which extends analytically to \(k=0\)
with value \(e_z\).

The orthogonal projection onto the complement of the gradients
of Dirichlet potentials is \(Q_k=I-\nabla_k J\nabla_k^*\), where
\(\nabla_k^*=-\divg_k\) maps into \(H^{-1}(\D)\) and \(J\)
denotes the weak Dirichlet inverse. In the given azimuthal mode
every potential is the sum of a Dirichlet potential and a multiple
of \(\Phi_m\). The corresponding gradients are orthogonal.
Hence only the direction \(h\) remains to be accounted for.
For \(g_0=Q_kg\) the solenoidal projection and the inverse of the
positive Stokes operator applied to the projected data are
\begin{equation}\label{eq:disk-poisson}
 P_k g=g_0-h\,\frac{(g_0,h)}{(h,h)},\qquad
 \mathcal I_n(k)g=Jg_0-Jh\,\frac{(Jg_0,h)}{(Jh,h)} .
\end{equation}
At \(m=k=0\) the terms in \(h\) and \(Jh\) impose zero flux.
For the periodic mean we omit both terms in the axisymmetric
mode only. For \(m\ge1\), \eqref{eq:disk-poisson} applies unchanged
at \(k=0\).

To verify the second formula, note that \(\nabla_k^*g_0=0\)
against Dirichlet test functions and \(\divg_k h=0\). Since
divergence commutes with \(-\Delta_x+b\), the divergence of the
proposed velocity is a multiple of \(\Phi_m\). Its inner product
with \(\Phi_m\) vanishes by the zero trace of the velocity and
its orthogonality to \(h\).
At \(m=k=0\) use instead that the divergence is constant with
zero integral. Every correction to the forcing is orthogonal
to the test space, proving the form identity.
For each fixed \(n\), both operators in \eqref{eq:disk-poisson}
depend real analytically on \(k\) with the constrained value at zero.
Indeed, \(J\) and \(h\) are analytic and the denominators are nonzero.
Compactness of \(J\) implies that of \(\mathcal I_n(k)\).
The projection \(P_k\) is also analytic on the direct sum over
all \(n\). Its complement projects onto
the constant axial fields and the gradients of mean-zero
potentials, whose Gram operator in the gradient norm is
bounded below by \(I\) and depends polynomially on \(k\).
The two spaces are orthogonal, so bounded inversion gives the claim.

For estimates uniform in \(n,k\), let \(P=1+m^2+b,\ T=r\partial_r\).
We use the radial trace identity
\[
 |v(1)|^2=2\|v\|^2+2\Re(Tv,v)
 \qquad\text{in }L^2(r\,\dd r).
\]
The Cartesian combinations \(h_1\pm\ii h_2\) and \(h_3\) have
azimuthal mode numbers \(n\pm1\) and \(n\), respectively. Each
radial part is proportional to \(\Phi_j\) with \(j\le m+1\).
For \(0<r\le1\), the positivity of the series coefficients and
Cauchy--Schwarz give \(0\le T\Phi_j/\Phi_j\le\sqrt{j^2+b}\), since
\(T^2\Phi_j/\Phi_j=j^2+br^2\).
With \(\chi=1-r^2\), integration of the same identity with
weight \(\chi\) gives
\[
 \|h\|^2=2(\chi h,h)+\Re(\chi Th,h)
       \le(2+\sqrt{(m+1)^2+b})(\chi h,h).
\]
The \(-\Delta_x+b\) energy of \(\chi h\) equals
\(\int|\nabla\chi|^2|h|^2\), by testing \((-\Delta_x+b)h=0\)
against \(\chi^2h\). Cauchy--Schwarz for the Dirichlet form gives
\[
 |(\chi h,h)|^2\le (Jh,h)\int_\D|\nabla\chi|^2|h|^2\,\dd x
 \le 4(Jh,h)\|h\|^2 .
\]
Thus \((Jh,h)\gtrsim P^{-1}\|h\|^2\).
The azimuthal derivative bound and the Poincar\'e inequality on the
disk give \(\|J\|\lesssim P^{-1}\) on all three components.
Using \(|(Jg_0,h)|\le\|g\|\|Jh\|\) in
\eqref{eq:disk-poisson} yields
\[
 \|(-\Delta_x+b)\mathcal I_n(k)g\|+P\|\mathcal I_n(k)g\|\lesssim\|g\|.
\]
The same estimate holds for the periodic mean. For \(U=\mathcal I_n(k)g\),
integration by parts gives
\[
 \|(-\Delta_x+b)U\|^2=\|\Delta_xU\|^2+2b\|\nabla_xU\|^2+b^2\|U\|^2 .
\]
For zero trace on the unit disk the difference
\(\|\Delta_xU\|^2-\|\nabla_x^2 U\|^2\) equals
\(\int_{\partial\D}|\partial_rU|^2\) by two integrations by parts,
first for smooth Dirichlet data and then by density. Thus Plancherel
bounds all second derivatives, including mixed derivatives.
The inverse Fourier transform therefore belongs to \(H^2\cap\mathcal V\)
and solves the Stokes problem by integration of the form identity. The reverse
inclusion follows by integration by parts against \(\mathcal V\).
Relative boundedness with bound zero now gives
\(\mathcal D(L_R)=H^2\cap\mathcal V\).

Let \(G_R(k)\) be the sum of the negative Stokes operator on \(H_k\)
and \(P_k B(k)\), where
\(B(k)u=R[-\ii k(1-r^2)u+2(x\cdot v)e_z]\).
For unit vectors
\begin{equation}\label{energy}
 \|(s-G_R(k))u\|\ge
 \max\{\Re s+4+k^2-R,\ |\Im s|-R(1+|k|)\},
\end{equation}
since \(a_0>4\) and \(2|(x\cdot v,w)|\le1\).
The same estimate holds for the periodic mean.

\subsection{The two operators at zero axial wavenumber}\label{sec:means}

At \(k=0\) axial advection vanishes. The transverse velocity
forces the axial velocity through \(2R x\cdot v\) and evolves
independently of it. Both operators are therefore lower triangular,
with the negative Stokes operator on the disk and the axial
diffusion operator on the diagonal. Testing the transverse divergence
against \(r^2\) shows that the forcing has zero mean.
On \(H_*\) the negative of the axial block is the compression
of the positive Dirichlet Laplacian to mean-zero data. Its inverse
on radial mean-zero data \(h\) is
\[
        Jh-J1\,\frac{\int_\D Jh}{\int_\D J1},\qquad
        J=(-\Delta_x)_D^{-1},\quad J1=(1-r^2)/4 .
\]
Thus at positive rate $d$ a radial eigenfunction in this block
is a multiple of $J_0(\sqrt d\,r)-J_0(\sqrt d)$.
Its integral vanishes precisely when \(J_2(\sqrt d)=0\), since
\(2J_1(t)/t-J_0(t)=J_2(t)\). Among the non-axisymmetric modes of
the axial block the lowest rate is \(a\). For the transverse
Stokes operator the clamped stream function of azimuthal order $l$ has radial factors
$r^l,J_l(\sqrt d\,r)$, by applying curl to the eigenvalue
equation. The wall determinant is \(-\sqrt d J_{l+1}(\sqrt d)\).
Conversely a clamped stream function at a zero gives a Stokes
mode, since a curl-free residual is a gradient on the disk.
The first Dirichlet eigenvalue increases with azimuthal order by
the radial Rayleigh quotient. Hence the spectral abscissa on
\(H_*\) is \(-a\). On \(H_{\rm per}\) it is \(-a_0\), a simple
eigenvalue of the axial block. Since \(a_0<a\), the triangular
resolvent formula also gives algebraic simplicity for the full operator.

We use the elementary bounds \(5<a_0<5.8,\ 14.5<a<14.8\).
Their proofs and the estimates for higher azimuthal orders are in
Appendix~\ref{calc:scalar21}.

The first two rows below summarize the calculation at \(k=0\).
The third concerns long waves for which \(K=R|k|\) remains
positive as \(b=k^2\to0\).
\begin{center}
\small
\renewcommand{\arraystretch}{1.18}
\begin{tabular}{@{}lll@{}}
\toprule
Regime & Constraint & Slowest scaled rate\\
\midrule
Periodic mean & \(k=0\), flux unrestricted & \(a_0=j_{0,1}^2\)\\
Limit at fixed \(R\) & \((b,K)=(0,0)\), zero flux & \(a=j_{1,1}^2\)\\
Optimal long waves as \(R\to\infty\) & \(b=0\), minimize over \(K\ge0\) & \(D(\infty)\)\\
\bottomrule
\end{tabular}
\end{center}
For the last row we need to continue the determinant in \(b\)
and \(K\) independently. We justify the limit in Section~\ref{sec:profile}.
\section{The regular wall determinant}\label{sec:det}

Marletta and Tretter studied the singular radial systems for
non-axisymmetric pipe disturbances, treating the essential spectrum
in \cite{MaTr07} and eigenvalue enclosures and basis properties in
\cite{MaTr13}. Here we need equations that remain regular as
\(k\to0\) even if \(R\to\infty\).

For \(k>0\) let \(b=k^2,\ K=Rk,\ f=-R\lambda\). We include
\(R=0\) for the scaled operator \(G_R(k)\) with spectral parameter
\(-f\). The term \(2R x\cdot v\) in the axial equation grows with
\(R\). Multiplication by \(\ii k\) replaces \(R\) by \(K\) and
\(w\) by \(\zeta=\ii k w=-\divg_x v\). The resulting equations
extend to \(b=0\) at fixed \(K\). Let
\[
 A_m=-\partial_r^2-r^{-1}\partial_r+m^2/r^2+b,\qquad
 Q=-f+\ii K(1-r^2),\qquad T=r\partial_r .
\]
Reflection \(\theta\mapsto-\theta\), with a sign change in
\(u_\theta\), interchanges the modes \(n\) and \(-n\) at fixed
\(k\). We may thus take \(n=m=|n|\). Complex conjugation reverses
both signs and conjugates \(f\). To continue analytically across
\(k=0\) we allow either sign of \(K=Rk\). In the minimization
problems we use \(K=R|k|\ge0\).

For \(k\ne0\) the gradient characterization supplies a scaled
pressure \(P\in H^1(\D)\), since \(\|\nabla_k P\|\) controls the
\(H^1\) norm at fixed \(k\). A mode satisfies
\[
 (-\Delta_x+b+Q)v=-\nabla_xP,\qquad
 (-\Delta_x+b+Q)w=2R x\cdot v-\ii kP,\qquad
 \divg_x v=-\ii k w .
\]
Taking the divergence gives
\((-\Delta_x+b)P=-4\ii K x\cdot v\). Advection and the coupling
term contribute equally to the pressure equation. Iterating
interior elliptic regularity gives smoothness. For each \(n\) the
radial equations are nonsingular at the wall.

\subsection{Regular solutions and the limit at fixed Reynolds number}
\paragraph{Non-axisymmetric modes.}
For \(m\ge1\), let \(A=A_m\) and \(W=x\cdot v=r u_r\).
We follow Chen, Wei and Zhang \cite[(2.3)--(2.5)]{CWZpipe} in the
choice of \(W\) and the pressure identity, retaining \(P\) as an unknown.
Since \(\Delta_x W=x\cdot\Delta_x v+2\divg_x v\), the transverse
equation tested against \(x\) and the axial equation multiplied
by \(\ii k\) give, together with the pressure equation,
\[
 (A+Q)W=2\zeta-TP,\qquad
 (A+Q)\zeta=2\ii KW+bP,\qquad AP=-4\ii KW .
\]
Incompressibility gives \(\ii m u_\theta=-W'-r\zeta\).
The no-slip conditions are therefore \(W(1)=W'(1)=\zeta(1)=0\),
with no condition on the trace of \(P\).

Consider the expansion \((W,\zeta,P)^t=r^m\sum_{j\ge0}v_j r^{2j}\),
\(v_{-1}=0,\ q=b-f+\ii K\). Then
\begin{equation}\label{rec}
 4(j+1)(m+j+1)v_{j+1}=
 \begin{pmatrix}q&-2&m+2j\\-2\ii K&q&-b\\4\ii K&0&b\end{pmatrix}v_j
 -\ii K\operatorname{diag}(1,1,0)v_{j-1}.
\end{equation}
Let \(F_m(f,b,K)\) be the determinant of the matrix whose columns
are \((W(1),W'(1),\zeta(1))^t\) for the three standard basis
vectors \(v_0\). After division by \(4(j+1)(m+j+1)\), the two
coefficient matrices in \eqref{rec} are locally \(O(1/j)\) and
\(O(1/j^2)\), respectively. For any fixed radius the terms of the
series therefore decay geometrically for all sufficiently large
\(j\), locally uniformly in the parameters. The same holds for
all derivatives at the wall.

Expanding in \(x_1\pm\ii x_2\) shows that only degrees \(m+2j\)
occur in the Cartesian Taylor expansion of a mode of order \(m\).
Thus the recurrence
reproduces the entire Taylor expansion of a smooth solution.
The difference between the solution and the sum of the series,
together with its \(T\)-derivative, satisfies a first-order system
in \(\log r\) with bounded coefficients near the axis. By Gronwall's
inequality the norm at fixed \(r>r_0\) is bounded by \((r/r_0)^C\)
times the norm at \(r_0\). Since the difference vanishes to all
orders at zero, letting \(r_0\downarrow0\) proves equality.

Conversely, cancellation of the leading terms gives
\(u_r+\ii u_\theta=O(r^{m+1})\) and \(u_r-\ii u_\theta=O(r^{m-1})\).
For the transverse residual \(E_v=(-\Delta_x+b+Q)v+\nabla_xP\),
the first scalar equation gives \(x\cdot E_v=0\), and the other two give
\[
 \divg_x E_v=-(A+Q)\zeta-2\ii KW+bP-AP=0 .
\]
Hence \(\ii m(E_v)_\theta/r=0\). For \(b>0\) every zero of
\(F_m\) thus gives a normal mode. The Cartesian components are
smooth at the axis, no slip holds and zero velocity would imply
zero pressure. Although recovering \(w\) requires \(k\ne0\), the
construction still gives a nonzero pair \((v,\zeta)\) at \(b=0\).
Indeed, \(v=\zeta=0\) would imply \(TP=0\), hence \(P=0\) by
regularity at the axis and \(m\ge1\).

\paragraph{Axisymmetric modes.}
At \(m=0\) incompressibility no longer determines \(u_\theta\).
The swirl decouples from the meridional motion, and a single
scalar equation governs the swirl velocity and the meridional
vorticity. Let \(\Omega=r+O(r^3)\) denote the regular solution of
\((A_1+Q)\Omega=0\). The recurrence has divisors \(4j(j+1)\)
for \(j\ge1\). By reduction of order the second solution behaves
like \(r^{-1}\) near the axis.
Set
\[
 F_0(f,b,K)=\Omega(1)
     \int_0^1 r\mathfrak j_1(-br^2)\Omega(r)\,r\dd r .
\]
The first factor vanishes precisely for a swirl mode. For meridional motion let
\[
 u_r=\ii k\psi,\quad w=-\psi'-\psi/r,\quad
 \omega=\ii k u_r-w'=-A_1\psi .
\]
Then the flux vanishes and no slip means
\(\psi(1)=\psi'(1)=0\). Subtracting the radial derivative of the
axial momentum equation from \(\ii k\) times the radial momentum
equation eliminates the pressure. Since \(-Q'w+2R(ru_r)'=0\),
we obtain \((A_1+Q)\omega=0\).
As \(\omega=0\) forces \(\psi=0\), we may normalize \(\omega=\Omega\).
Dirichlet inversion and Green's formula give
\begin{equation}\label{eq:axis-moment}
 0=\psi'(1)=\int_0^1\Phi_1\omega\,r\dd r .
\end{equation}
The integral agrees with the second factor of \(F_0\) up to a
nonzero constant. Conversely, for \(k\ne0\) the regular Dirichlet
solution gives smooth Cartesian components. With
\(\ii kP=2Rr u_r-(A_0+Q)w\), the same cancellation gives the
radial momentum equation.

\paragraph{The limit at fixed \(R\).}
The determinants are entire in \(f,b,K\), although recovering
\(w\) from \(\zeta\) requires division by \(\ii k\).
The boundary \(b=0,\ K>0\) therefore describes a limiting problem.
For fixed \(R\), however, \(k\to0\) implies \((b,K)\to(0,0)\).
Suppressing the argument \(f\) of the functions \(\mathfrak j_j\),
we obtain
\[
 F_0(f,0,0)=\tfrac14\mathfrak j_1\mathfrak j_2,\qquad
 F_m(f,0,0)=-\frac{m}{2(m+1)}\mathfrak j_m\mathfrak j_{m+1}
 \quad(m\ge1).
\]
The first identity follows by termwise integration. For the
second, the last row is \((0,\mathfrak j_m,0)\).
In the first and third columns \(W\) equals, respectively,
\(Y=r^m\mathfrak j_m(fr^2)\) and \(m(r^m-Y)/f\),
with a removable quotient at zero. Expansion gives
\(2m\mathfrak j_m\mathfrak j_m'\), and termwise differentiation gives
\(\mathfrak j_m'=-\mathfrak j_{m+1}/[4(m+1)]\).
The zeros are precisely the decay rates on \(H_*\) found in
Section~\ref{sec:means}. They are bounded below by \(a\) and, for
\(m\ge1\), by \((m-1)^2\). Each zero is simple for fixed \(n\),
since the radial Dirichlet eigenvalues are simple and adjacent
Bessel functions have no common positive zero.

\subsection{Continuation on the closed quadrant}

To count zeros in a half-plane \(\Re f<s\) by continuation, we
must exclude both crossings of the line \(\Re f=s\) and escape
to infinity. At fixed \(R\), \eqref{energy} gives the necessary
bound. However, even for bounded \(K\) the ratio \(R=K/\sqrt b\)
may be arbitrarily large. In the variables \(v,\zeta\) we can
eliminate the pressure without dividing by \(b\), by correcting
the divergence of the transverse test field.

For a scalar field \(h\) in azimuthal mode \(n\) with zero mean
and zero wall trace, define
\[
 Ch=\begin{cases}
 x^\perp h/(\ii n)&n\ne0,\quad x^\perp=(-x_2,x_1),\\
 \displaystyle e_r\,r^{-1}\int_0^r t h(t)\dd t&n=0 .
 \end{cases}
\]
Then \(\divg_x Ch=h\), and \(Ch\) preserves smoothness and zero
wall values. The map \(C\) is a contraction in both the \(L^2\)
and Dirichlet norms. For \(n\ne0\) this follows from
\(\|\nabla(x^\perp h)\|^2=\|r\nabla h\|^2\) by integration by
parts. For \(n=0\), the mean-zero condition gives \(Ch=0\) at the
wall. Since \(Ch\) is curl-free, \(\|\nabla Ch\|=\|h\|\),
and the claim follows from the Poincar\'e inequality on the disk.

\begin{lemma}[Compactness and continuation of zeros]\label{lem:count}
For \(K\) in a compact subinterval of \([0,\infty)\) and \(s\in\R\),
the zeros of \(F_m\) with \(m\ge0,\ b\ge0,\ \Re f\le s\)
form a compact set in \((m,b,K,f)\). For fixed \(m\) the number
of zeros in \(\Re f<s\), counted with multiplicity, is constant
along any compact path in \((b,K)\) avoiding zeros on \(\Re f=s\).
The same holds for either factor of \(F_0\).
\end{lemma}
\begin{proof}
Each zero supplies a nontrivial no-slip pair \(v,\zeta\) with
\(\divg v=-\zeta\) and
\[
 (-\Delta_x+b+Q)v=-\nabla_x P,\qquad
 (-\Delta_x+b+Q)\zeta=2\ii Kx\cdot v+bP+\mathrm{constant}.
\]
For \(m\ge1\) this is the preceding transverse reconstruction
with no division by \(k\).
For swirl take \(v=\Omega e_\theta,\ \zeta=P=0\).
For the meridional factor take \(v=\psi e_r,\ \zeta=-\psi'-\psi/r\)
and \(P'=-(A_1+Q)\psi\). Since \(\zeta'=(A_1-b)\psi\),
the derivative of the axial residual is
\[
 (A_1+Q)(A_1-b)\psi+Q'\zeta-2\ii K(r\psi)'-bP'
 =(A_1+Q)A_1\psi=0 .
\]
Here \((r\psi)'=-r\zeta\). The constant drops out since
\(\int_\D\zeta=0\).

With \(d=(1+9b)^{-1}\), test the equations against
\((v+dC\zeta,9d\zeta)\). The pressure terms sum to
\((d-1+9bd)(P,\zeta)=0\). Let \(M,E\) denote the squared \(L^2\)
and shifted Dirichlet norms of \((v,3\sqrt d\,\zeta)\), respectively,
where the latter includes \(bM\). By Cauchy--Schwarz and
\(2(3\sqrt d)\|v\|\|\zeta\|\le M\), the correction contributes
at most \(|f|M/6\) to the spectral term. The analogous estimate
in the Dirichlet norm gives \(E/6\) for diffusion. Advection and
the coupling contribute at most \((1+1/6)KM\) and
\(18dK\|v\|\|\zeta\|\le 3KM\), respectively. Thus
\(|fM-E|\le(|f|M+E)/6+25KM/6\), whence
\[
 \left|f-\frac EM\right|\le\frac25\frac EM+5K,\qquad
 E/M\ge b+(m-1)^2 .
\]
The first inequality follows by substituting
\(|f|\le |f-E/M|+E/M\). The second follows from the azimuthal
orders \(m+1,m-1,m\) of the components for \(m\ge1\), and from
the Poincar\'e inequality for \(m=0\).
In particular \(\Re f\ge 3E/(5M)-5K\), which bounds \(m,b,f\)
on the stated set. Continuity gives closedness. The estimate also
excludes identically vanishing determinants, so the argument
principle on a fixed rectangle proves constancy of the count.
\end{proof}

\subsection{Spectrum of the pipe operator}
We now fix \(R\) and impose \(K=R|k|\). A single axial Fourier
mode has infinite energy on the line. We therefore need uniform
resolvent bounds outside the union of the fiber spectra and
approximate eigenvectors at the exceptional wavenumbers.

\begin{proposition}[Spectrum of the Fourier decomposition]\label{prop:transfer}
Let \(G_R(0)\) denote the operator on \(H_*\) and
\(G_R^{\rm per}(0)\) the operator on the periodic mean. Then
\[
 \sigma(G_{R,\infty})=\bigcup_{k\in\mathbb R}\sigma(G_R(k)),\qquad
 \sigma(G_{R,\ell})=\sigma(G_R^{\rm per}(0))\cup
 \bigcup_{j\ne0}\sigma(G_R(2\pi j/\ell)).
\]
The spectrum in the first identity is purely continuous. The periodic spectrum consists of
eigenvalues, and both spectral abscissae are attained.
\end{proposition}
\begin{proof}
On the disk or the whole pipe let \(S\) denote the positive
Stokes operator, \(P\) the solenoidal projection and \(A=S^{-1}P\)
the projected inverse given on each mode by \eqref{eq:disk-poisson}.
On the ambient space define \(T=(B-s)A\), where \(B\) has Fourier
symbol \(B(k)\) from Section~\ref{sec:operator}. The Stokes estimate
gives boundedness of \(T\). In the orthogonal decomposition induced by \(P\),
\[
 I-T=\begin{pmatrix}(s-G_R)S^{-1}&0\\ *&I\end{pmatrix}.
\]
Right multiplication by the unit lower triangular matrix with
lower left entry opposite to that of \(I-T\) eliminates the off-diagonal block.
Thus invertibility, injectivity and density of range are equivalent
to those of \(s-G_R\), with
\((s-G_R)^{-1}=A(I-T)^{-1}\) on solenoidal data.

On the infinite pipe the blocks \(T_n(k)\) are compact and real
analytic in \(k\), with norm \(O((1+|k|)/(1+n^2+k^2))\) at fixed
\(R,s\). The same norm estimate holds for the periodic mean.
Thus at each \(k\) the direct sums over \(n\) of the projected
Stokes inverses and of \(T_n(k)\) are norm limits of compact operators.
By the Fredholm alternative, if \(I-T_n(k)\) is singular, it has
a nontrivial kernel. Hence \eqref{energy} gives resolvent points
for large positive \(s\), and the formula above gives compactness
of the disk resolvents. For fixed \(s\), singularity is possible
only for finitely many \(n\) and bounded \(k\). For each such
\(n\), the condition is
\(F_m(-s,k^2,Rk)=0,\quad m=|n|\),
including \(k=0\) by Section~\ref{sec:means}. The left-hand side
is entire in \(k\) and nonzero for large real \(|k|\). Thus only
finitely many real wavenumbers are exceptional. We treat the
periodic mean separately.

Outside the stated unions the inverses of \(I-T_n(k)\) are
uniformly bounded. Indeed, \(\|T_n(k)\|\le1/2\) for \(n^2+k^2\)
large, and inversion is continuous on the remaining compact set.
For each admissible periodic wavenumber, multiplying a
cross-sectional eigenfunction by its axial Fourier factor gives
an eigenfunction in the periodic pipe. For large positive
\(s\) the resolvent acts fiberwise by the formula above.
On the line the exceptional set has measure zero. Thus
Lemma~\ref{fibres} gives injectivity and dense range for \(s-G_R\).
If \(I-T_n(k_0)\) is singular, choose \(0\ne g\in\ker(I-T_n(k_0))\).
Then \(u(k)=\mathcal I_n(k)g\) satisfies
\(u(k_0)\ne0\) and
\[
 (s-G_R(k))u(k)=P_k(I-T_n(k))g=O(|k-k_0|).
\]
Multiplying by the normalized indicator of an interval shrinking
to \(k_0\) gives wave packets in the global domain by the inverse
formula. Their norms tend to \(\|u(k_0)\|>0\) and their residuals
to zero, also for \(k_0=0\). In either pipe the spectrum is
nonempty by the calculation at \(k=0\). Now \eqref{energy}
bounds maximizing sequences, so closedness gives attainment.
\end{proof}

\paragraph{A uniform resolvent bound.}
For each fixed \(R\), in either pipe, the resolvent is bounded on
every closed half-plane strictly to the right of the spectral edge.
Indeed, in scaled variables \eqref{energy} bounds the inverse uniformly
for large \(\Re s\) or large \(|k|\) on such a half-plane, and then
for large \(|\Im s|\) at bounded \(|k|\). Apply Lemma~\ref{fibres}
and use continuity of the full resolvent on the remaining compact
rectangle. For the channel this follows directly from the uniform
estimate away from \(-d/R\) in Section~\ref{c:sec:velocity},
where \(d=\pi^2/4\).
The bound may depend on \(R\) and the distance to the edge.

\paragraph{The minimization problem.}
The spectral parameter of \(G_R\) is \(s=R\lambda=-f\).
By Proposition~\ref{prop:transfer} and symmetry under \(k\mapsto-k\),
\begin{equation}\label{eq:disk-minimum}
 D(R)=\min\big\{\Re f:\ m\in\mathbb N_0,\ b\ge0,\
                         F_m(f,b,R\sqrt b)=0\big\}.
\end{equation}
At \(b=0\) the least rate is \(a\). As \(R\) varies, the pairs
\((b,K)\) with \(b>0\) fill the open quadrant. In the periodic pipe
the mean gives \(a_0\) and the nonzero wavenumbers form a subset
of those in \eqref{eq:disk-minimum}. Hence
\begin{equation}\label{rankreturn}
          \min\{a_0,D(R)\}\le D_\ell(R)\le a_0 .
\end{equation}
It remains to prove \(D_*>a_0\) to obtain equality for every period.
\section{Localization and the geometry of the minimum}\label{sec:local}\label{sec:sharp}
\begin{figure}[!htbp]
\centering
\includegraphics[width=.938\linewidth]{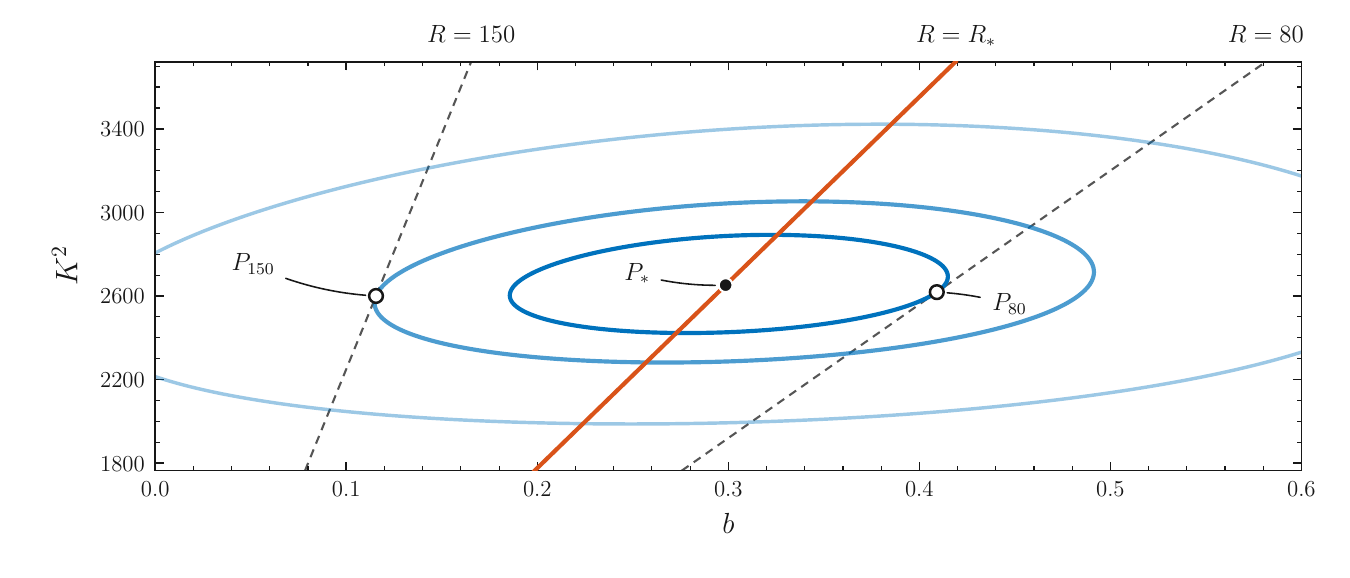}
\caption{Level curves of the scaled decay rate for \(m=1\) and the
constraint \(K^2=R^2b\). For \(R=80,150\), the open circles mark the
points of tangency. The orange ray passes through the global minimum
\(P_*\). The lightest curve is the level set at \(12.85\), and the
limiting ray as \(R\to\infty\) is \(b=0\). The level curves were
computed using the polynomial in Appendix~\ref{app:local}.}
\label{fig:geo}
\end{figure}

In the \((b,K^2)\)-plane, fixing \(R\) in \eqref{eq:disk-minimum}
restricts us to the ray \(K^2=R^2b\). Figure~\ref{fig:geo}
illustrates the difference between tangency to a level curve
and stationarity in both variables.

A scaled decay rate of at most \(13\) forces \(m=1\) and bounds
both \(b\) and \(K\). Two finer estimates distinguish the global
minimum from the limit at large Reynolds number. We shall prove
that
\[
 D_*<12.818<D(\infty)<12.85 .
\]
The upper level allows us to restrict \(K\) even as \(b\to0\).
Below the lower level, all modes lie in a single rectangle on
which we prove strict convexity of the decay rate.
Thus part~(1) of the following proposition suffices for \(D_*\).
Near the Stokes limit \(D(R)>13\), so we use parts~(2) and~(3)
for rates up to \(14\). The proof is in
Sections~\ref{sec:axis}--\ref{sec:walls}.

\begin{proposition}[Spectral localization]\label{prop:where}
Let \(m=|n|\), \(b,K\ge0\),
\(F_m(f,b,K)=0\) and \(\sigma=\Re f\).
\begin{enumerate}
\item On the whole quadrant,
\begin{equation}\label{eq:higher13}
 \sigma\le13\quad\Longrightarrow\quad m=1,\ b<16,\ K<128 .
\end{equation}
If \(\sigma\le12.85\), then \(42<K<61\) and \(b<1\).
If \(\sigma\le12.818\), then also \(b<.6\).
At each \((b,K)\) in \(\mathcal R=[0,.6]\times[42,61]\), the
function \(F_1(\,\cdot\,,b,K)\) has at most one root with
\(\sigma\le13\). Such a root is simple.
\item If \(K=R\sqrt b\) with \(0\le R\le55\), then
\(\sigma\le14\) implies \(m=1\).
\item If \(m=1,\ K\le1024\) and \(\sigma\le14\), then
\(b<16,\ K<128\) and \(\sigma>12\).
\end{enumerate}
\end{proposition}

\subsection{An analytic branch and two convexity estimates}
Proposition~\ref{prop:where} leaves open the existence of a zero
with \(\Re f\le13\) in \(\mathcal R\). We construct the branch on the larger
rectangle \(I^+=[0,.6]\times[41.5,61.5]\) in \((b,K)\) to obtain
derivative bounds up to \(K=42,61\).
For the minimum at fixed \(R\) we need convexity in \((b,K^2)\)
as well as in \((b,K)\). The change of variable introduces a
first derivative of the decay rate into the Hessian.

\begin{proposition}[The branch for azimuthal order one]\label{prop:local}
For \(m=1\) the following assertions hold.

\begin{enumerate}
\item On a neighborhood of \(I^+\) there is an analytic branch
\(f(b,K)\) of simple zeros of \(F_1\). Define
\[
 y=(b-.3)/.33,\qquad z=(K-51.5)/11,\qquad
 d(y,z)=\widehat d(b,K)=\Re f(b,K).
\]
On \(I^+\), in the coordinates \((y,z)\),
\[
 d<12.985,\quad D^2d>.039 I_2,\quad
 .047<d_{yy}<.149,\quad |d_{yz}|<.091,\quad .190<d_{zz}<.275 .
\]
The Hessian lower bound \(.039 I_2\) also holds in the coordinates
\[
 y=(b-.3)/.33,\qquad Z=(K^2-51.5^2)/1133 .
\]
In the latter coordinates every constraint \(b=t K^2\) is linear.
The decay rate has a unique stationary point \((b_*,K_*)\) in \(I^+\).
Let \(p_*=(y_*,z_*)\) be its normalized coordinates and let
\(f_*=f(b_*,K_*)\), \(k_*=\sqrt{b_*}\), \(R_*=K_*/k_*\). Then
\[
 \begin{gathered}
 .298592<b_*<.298593,\quad51.4982<K_*<51.4984,\\
 12.805697634044<d_*<12.805697634045,\qquad d_*=d(y_*,z_*) .
 \end{gathered}
\]
\item Throughout \(\mathcal R\) exactly one determinant zero for each \(n=\pm1\)
satisfies \(\Re f\le13\). It is simple and has \(\Re f<13\).
\end{enumerate}
\end{proposition}

\begin{proof}
Let \(p=(y,z)\) and let \(F(x,p)\) denote \(F_1(f,b,K)\) in the
coordinates
\[
 f=12.806+25.892\ii+x+\ii(.8778y+6.16z),\quad
 b=.3+.33y,\qquad K=51.5+11z .
\]
At a minimum of \(\Re f\), \(\Im f\) may still vary to first
order. The imaginary shift compensates for this variation without
affecting \(d\). For power series on the unit polydisk we use
the submultiplicative norm obtained by summing the absolute
values of the real and imaginary parts of the coefficients.

Appendix~\ref{calc:local-surface} constructs a simple zero \(x=X(p)\)
by Rouch\'e's theorem and proves the bounds on \(d\) and its
derivatives in both coordinate systems. Here
\(d(p)=12.806+(X(p)+\overline{X(\bar p)})/2\) extends
\(12.806+\Re X\) holomorphically. Since \(d<12.985\) on \(I^+\),
Proposition~\ref{prop:where}(1) gives part~(2).

Let \(\mu=.039\). By Appendix~\ref{app:local}, the point \(p_0\)
of Supplement~S8.3 satisfies \(\|p_0\|_\infty<.01\) and
\(e:=\|\nabla d(p_0)\|_2<.01\). Thus the closed ball of radius
\(1/2\) about \(p_0\) lies in the square \([-10/11,10/11]^2\).
On its boundary the outward derivative is at least \(\mu/2-e>0\).
The minimum on the ball is therefore interior and, by strict
convexity, is the unique stationary point on the square.
Integrating \(D^2d\ge\mu I_2\) along the segment from \(p_0\)
to \(p_*\) gives
\[
 \|p_*-p_0\|_2\le e/\mu,\qquad
 0\le d(p_0)-d_*\le e^2/(2\mu).
\]
For the second bound maximize \(er-\mu r^2/2\) over \(r\ge0\).
Substitution of the bound on \(e\) from Supplement~S8.3 gives
the stated enclosures and \(25.88780<\Im f_*<25.88781\).
\end{proof}

\subsection{A quantitative separation from the minimum}
To compare the minimum \(d_*\) of this branch with the decay rates
of all other modes, we use the strict inequality \(d_*<12.818\).
Define
\[
 Q_1=\left(\frac{b-b_*}{.33}\right)^2+\left(\frac{K-K_*}{11}\right)^2,\qquad
 Q_2=\left(\frac{b-b_*}{.33}\right)^2+
                       \left(\frac{K^2-K_*^2}{1133}\right)^2 .
\]
\begin{theorem}[A lower bound for the excess decay rate]\label{thm:barrier}
For every normal mode with \(k\ne0\),
\[
 \Re f-d_*\ge
      \min\{12.818-d_*,\ .0195\,\max(Q_1,Q_2)\} .
\]
In particular, for every finite \(R>0\),
\[
 D(R)-d_*\ge
 \min\left\{12.818-d_*,\
     .0195\,\frac{(R^2b_*-K_*^2)^2}{.33^2R^4+1133^2}\right\}.
\]
\end{theorem}
\begin{proof}
By Propositions~\ref{prop:where} and~\ref{prop:local}, every mode
with \(\Re f\le12.818\) lies on the analytic branch. In either
coordinate system the rectangle is convex. Integrating the Hessian
bound along the segment from the stationary point gives the
quadratic lower bound with constant \(.039/2=.0195\).
Completing the square to minimize \(Q_2\) subject to \(K^2=R^2b\)
gives the second inequality. The constrained mode at \(k=0\)
also satisfies this bound since \(a>12.818\).
\end{proof}

\subsection{The two pipe gaps}
\begin{proof}[Proof of Theorem~\ref{thm:main}]
By Proposition~\ref{prop:transfer}, \(D(R)\) is attained among
the modes of the cross-sectional problems. For \(k=0\) the least rate is \(a>d_*\), and for
\(k\ne0\) Theorem~\ref{thm:barrier} gives the lower bound \(d_*\).
Conversely, at \(R_*\) the minimizing mode gives a spectral point
\(-f_*/R_*\) of the infinite-pipe operator by
Proposition~\ref{prop:transfer}. Hence \(D(R_*)=D_*=d_*\).
The quadratic bound implies \((b,K)\to(b_*,K_*)\) along every
minimizing sequence, and therefore \((|k|,R)\to(k_*,R_*)\).
Equality requires \(|k|=k_*\) and \(R=R_*\).
Reflection gives the same root for \(n=\pm1\). Reversing the
sign of \(k\) conjugates the root. Since \(\Im f_*\ne0\), the two
spectral points are distinct, and both belong to the continuous
spectrum by Proposition~\ref{prop:transfer}.

Finally \(a_0<29/5\) and \(d_*>12.8\). Equation~\eqref{rankreturn}
therefore gives \(D_\ell(R)=a_0\) for every \(\ell\). All spectral
points with \(k\ne0\) lie at least \((d_*-a_0)/R\) to the left
of \(-a_0/R\). The simplicity of this eigenvalue follows from the
triangular decomposition in Section~\ref{sec:means}.
\end{proof}
Appendix~\ref{sec:formula} gives a fixed-contour formula for \(D_*\).
To determine \(D(R)\) for all Reynolds numbers we must also
consider rays that do not intersect \(\mathcal R\).
\section{Dependence on the Reynolds number}\label{sec:profile}

We begin the proof of Theorem~\ref{thm:profile} at \(R=0\), where
the problem is self-adjoint.

\subsection{The Stokes limit}
At \(R=0\), \(RL_R\) extends to the negative Stokes operator.
Let \(D(0)\) denote the minimum Stokes decay rate with the zero-flux
constraint at \(k=0\).

To understand how the rate can fall below \(a\) for \(k\ne0\),
consider the azimuthal dependence of the Cartesian components.
For \(n=m\ge1\) the transverse combinations \(v_1\pm\ii v_2\)
have orders \(m+1,m-1\), while the axial component has order \(m\).
Reflection gives the same orders for \(n=-m\). Thus only \(m=1\)
admits a transverse component of order zero, for which the angular
derivative makes no contribution to the Dirichlet energy.

Fix \(b>0,\ k=\sqrt b\). For each \(n=\pm1\) the component
orders \(2,0,1\) give exactly one Dirichlet eigenvalue below
\(a+b\) before imposing incompressibility, since
\(J_0'=-J_1\). Its eigenfield is a constant transverse vector times
\(J_0(j_{0,1}r)\) and has nonzero divergence. By the min--max
principle there is at most one Stokes rate below \(a+b\) in each
of these modes, and it must exceed \(a_0+b\). In every other
azimuthal mode the rates are at least \(a+b\), by the zero-flux
constraint of Section~\ref{sec:means} for the axisymmetric axial
component.

To prove existence of the lower rate we solve for the pressure.
By reflection we may take \(n=1\). In this subsection \(\Phi_j(t)\)
denotes the regular radial solution of order \(j\) for
\(-\Delta_x+t\), normalized to one at the wall, and \(q_j(t)\)
its wall derivative. The series in Section~\ref{sec:operator}
continues both functions to negative \(t\) away from the Dirichlet
poles. Suppressing \(e^{\ii\theta}\) in the pressure, we define
for \(a_0<\nu<a\)
\[
 h=\nabla_k\Phi_1(b),\quad J_\nu=(-\Delta_x-\nu)_D^{-1},
 \qquad q=q_1(b),\quad z=-q_1(-\nu).
\]
For a candidate rate \(b+\nu\), the pressure equation at \(K=0\)
is \((-\Delta_x+b)P=0\). The pressure cannot vanish since \(\nu\)
lies between successive Dirichlet eigenvalues. Normalizing it to
\(\Phi_1(b)\) gives the velocity \(-J_\nu h\).
Since \(\divg_k h=0\), taking the divergence gives
\((-\Delta_x-\nu)\divg_k J_\nu h=0\). Thus the divergence is determined
by its wall value and the radial factor \(\Phi_1(-\nu)\).

To find that value, consider the extension
\(h+(b+\nu)J_\nu h\). It solves the homogeneous Helmholtz
equation at \(\nu\) and has wall data \((q-1,q+1,\ii k)\) in
the two circular components and the axial component. Its divergence
is \((b+\nu)\divg_k J_\nu h\). The regular series gives
\(q_j(t)=j+t/(j+1+q_{j+1}(t))\) as a meromorphic identity, so
\(q_2(-\nu)=-2+\nu/(1+z)\) and \(q_0(-\nu)=\nu/(z-1)\).
The wall divergence of the extension is
\[
 \tfrac12\big[(q_2(-\nu)+2)(q-1)+q_0(-\nu)(q+1)\big]-b
 =\nu(qz+1)/(z^2-1)-b .
\]
Consequently incompressibility is precisely
\(P(\nu,b):=b(z^2-1)-\nu(qz+1)=0\).
At the first pole of \(q_0(-\nu)\) we have \(z=1\).
Since \(2\nu z'=z^2+\nu-1\) and the first pole of \(q_1(-\nu)\)
is at \(\nu=a\), \(z\) increases to infinity. Hence \(P\) changes
sign from negative to positive on \((a_0,a)\). The root gives a
solenoidal velocity with zero trace, so the min--max argument
shows that it is unique. Denote this rate by \(d_0(b)=b+\nu(b)\).

To justify implicit differentiation, we show that \(P_\nu>0\)
at every root. Substituting \(b=\nu(qz+1)/(z^2-1)\) in \(P_\nu\)
and using \(\nu z'>(z^2-1)/2\), we obtain
\[
 P_\nu=\frac{qz^2+2z+q}{z^2-1}\nu z'-(qz+1)
 >\tfrac12 q(z-1)^2+z-1>0 .
\]
For the other derivative recall the variational identity
\[
 q(b)=\min_{u(1)=1}\int_0^1
 \big(|u'|^2+(r^{-2}+b)|u|^2\big)r\dd r ,
\]
where the minimum over finite-energy functions is attained at
\(\Phi_1(b)\), by Green's formula. Thus \(q\) is concave as an
infimum of affine functions, with
\(q'(b)=\int_0^1\Phi_1(b)^2r\dd r>0\),
\(q(0)=1\) and \(q'(0)=1/4\). In particular \(bq'\le q-1\).
At a root this gives
\[
 P_b=(z^2-1)\left(1-\frac{bq'z}{qz+1}\right)>0 .
\]
Consequently \(\nu'=-P_b/P_\nu<0\), so \(z(\nu(b))\) decreases
and \(d_0'=1-P_b/P_\nu\).
Also \(2bq'=1+b-q^2\), by
applying \(T\) to \(T\Phi_1/\Phi_1\) at the wall and using the
dependence of this quotient on \(br^2\). Substitution gives
\[
 \frac{2(qz+1)P_\nu d_0'(b)}{z^2(z+q)}
     =1+b-2q+2(q-1)/z+(1+b)/z^2 .
\]
As \(b\downarrow0\), the equation \(P=0\) forces \(z\to\infty\).
The right side thus tends to \(-1\). The derivative of \(1+b-2q\)
is at least \(1/2\), and both remaining terms increase because
\(q\ge1\) increases and \(z\) decreases. At \(b=2\) the bound
\(q\le1+b/4\) gives strict positivity. Thus \(d_0\) has a unique
nondegenerate minimum at some \(b_0\). Since \(P=0\) implies
\(\nu\to a\) as \(b\downarrow0\), we have \(d_0(b)\to a\).

It follows that \(D(0)=D_0:=d_0(b_0)<a\).
Appendix~\ref{app:small} proves that for \(0\le R\le .1\) the
minimizing \(|k|\) is unique and the corresponding zero of \(F_1\)
is simple. Both \(k^2\) and \(D(R)\) are even analytic functions
of \(R\) near zero, and \(D'(R)<0\) for \(0<R\le .1\).
More precisely,
\[
 D(R)=D_0+D_2R^2+O(R^4),\qquad
       -.001478842<D_2<-.001478841 .
\]

\subsection{Minimization over an interval}
Two branches could exchange their roles as minimizers as \(R\)
varies. To prove strict decrease of \(D\) up to \(R=74\), it
suffices to show that for \(0<R_1\le74\) the minimum over
\(0\le R\le R_1\) occurs only at \(R_1\). We can exclude an
interior minimum directly from the determinant, even at a
multiple zero. Let \(\xi=K-\Im f\) and define
\[
 \mathcal F(\sigma,b,\xi,K)=-F_1(\sigma+\ii(K-\xi),b,K),\qquad
 \mathcal J=\partial_{(b,\xi,K)}(\Re\mathcal F,\Im\mathcal F).
\]
The sign of \(\mathcal F\) corresponds to the row order
\(W,\zeta,TW\) in Section~\ref{sec:pressure}. If two columns of
\(\mathcal J\) span the plane, the implicit function theorem allows
us to decrease \(\sigma\) by varying the corresponding parameters.
A nonzero minor involving the \(\xi\) column also implies simplicity.
The bounds on \(K^2\) below are equivalent to \(.1\le R\le74\).

\begin{lemma}[Transversality]\label{lem:trans}
For \(0<b\le16,\ 0<K\le128,\ .01b\le K^2\le5476b\) and
\(12\le\sigma\le14\), every zero of \(\mathcal F\) has
a nonzero \(2\times2\) minor of \(\mathcal J\) involving the \(\xi\) column.
\end{lemma}
Appendix~\ref{app:rank} proves this in the same computation as
Lemma~\ref{lem:face}. At a zero, multiplying the determinant by a
polynomial multiplies every column of its real Jacobian by the same
complex number. Thus a nonzero minor for the product certifies a
nonzero minor for the determinant.

\begin{proposition}[Joint minimization]\label{thm:order}
For \(0<R_1\le74\), the minimum of \(D\) on \([0,R_1]\) occurs only
at \(R_1\). At every finite Reynolds number all minimizing modes
satisfy \(k\ne0\) and \(m=1\).
\end{proposition}
\begin{proof}
For \(R\ge55\) the choice \(K=42\) gives \(b=(42/R)^2<.6\).
Proposition~\ref{prop:local} therefore gives a mode with decay
rate below \(12.985\). By \eqref{eq:higher13} and the lower bound
\(a\) for the constrained mean, every minimizing mode in this
range satisfies \(m=1\) and \(k\ne0\).

The expansion at the Stokes limit proves the assertion for
\(R_1\le .1\). For \(.1<R_1\le74\) we minimize over
\(0\le R\le R_1\) and all azimuthal and axial wavenumbers. It suffices to consider
\(\sigma\le D(.1)<D(0)<14\), which excludes the constrained mean.
For \(R\le55\) Proposition~\ref{prop:where}(2) implies \(m=1\).
For \(R\ge55\) the preceding argument gives the same conclusion
at a minimum.

On this sublevel set, \eqref{energy} gives \(b<84\) and
\(|\Im f|\le74(1+\sqrt{84})\). Hence \(K<74\sqrt{84}<1024\).
Lemma~\ref{lem:count} gives compactness under the closed constraints
\(0\le R\le R_1\), \(K=R\sqrt b\) and \(\sigma\le D(.1)\).
Thus the minimum is attained, and at every minimizing root
Proposition~\ref{prop:where}(3) gives
\(b<16,\ K<128\) and \(\sigma>12\).

Suppose the minimum occurs at \(R_0\). Then \(R_0\ge .1\) by
strict decrease on \([0,.1]\). If \(R_0<R_1\), Lemma~\ref{lem:trans}
permits us to decrease \(\sigma\) by solving for two of \(b,\xi,K\)
with the third fixed. The implicit function theorem applies in
the open quadrant \(b,K>0\), even if one of the inequalities in
the lemma is an equality. For sufficiently small variations,
\(K/\sqrt b\) remains in \((0,R_1)\), a contradiction. Thus
every minimum occurs at \(R_1\). Taking \(R_1=R\) gives the
asserted bounds for \(.1<R\le74\). At \(R=.1\) they follow from
the Stokes estimates and Proposition~\ref{prop:where}(3). The
argument with \(K=42\) already covers \(R>74\).
\end{proof}

It follows that \(D\) decreases strictly on \([0,74]\).
For \(.1\le R\le74\), Lemma~\ref{lem:trans} applies at every
minimizing root. Since \(\mathcal F_\xi=\ii(F_1)_f\), the nonzero
minor involving this column implies simplicity.
Along a convergent sequence of Reynolds numbers in this interval,
the minimizing roots and wavenumbers lie in a compact set.
Every limit point is a minimizer, since a simple minimizing root
at the limiting Reynolds number continues at fixed wavenumber
and gives an upper bound for \(D\) nearby. This proves continuity.
Near \(R=0\) continuity follows from the analytic expansion.

Proposition~\ref{thm:order} and the bound at \(K=42\) give
\begin{equation}\label{eq:strict-upper}
                   D(R)\le D(0)<14<a\qquad (0<R<\infty).
\end{equation}
Thus the constrained mean never minimizes, and all minimizers
satisfy \(b<16,\ K<128\), as used in Figure~\ref{fig:gap}.

\subsection{Analyticity for \texorpdfstring{\(R\ge74\)}{R at least 74}}
To apply Proposition~\ref{prop:local} we must locate every minimum
in \(\mathcal R\). For \(t=R^{-2}\) the constraint is \(b=tK^2\).
At \(t=0\) let \(D(\infty)\) be the infimum of the rates for
\(m=1,\ b=0,\ K\ge0\). We show below that \(D(R)\to D(\infty)\).

\paragraph{Upper bounds by convexity.}
In the \((b,K^2)\)-plane join the stationary point to each
of two points. The first has \((b,K)=(.465,50.4)\).
The second has \((y,z)=p=(-10/11,-.1346820622192)\), hence \(b=0\).
Supplement~S8.2 bounds \(\Re G\) at these points by .011713 and
.034588353089, respectively. The rates are therefore below 12.818
and 12.841. Since \(50.4^2<74^2(.465)\), each ray for
\(74\le R\le R_*\) meets the first segment. Each ray for
\(R_*\le R\le\infty\) meets the second. Convexity gives
\[
 D(R)<12.818\quad(74\le R\le R_*),\qquad
 D(R)<12.841\quad(R_*\le R\le\infty).
\]
In particular a minimizing sequence on \(b=0\) eventually
has rate below \(12.85\). By Proposition~\ref{prop:where}(1) its
parameters satisfy \(42<K<61\), and Lemma~\ref{lem:count} gives
attainment. Every minimizing root lies on the branch of
Proposition~\ref{prop:local}. Since \(d_{zz}>.190\), there is
a unique minimizing \(K_\infty\),
characterized by \(\widehat d_K(0,K_\infty)=0\).

\begin{theorem}[The minimum at large Reynolds number]\label{thm:increase}
For \(R\ge74\) the minimizing \(|k|\) is unique.
The minimizing scaled axial wavenumber and the scaled gap are real analytic in
\(t=R^{-2}\), including \(t=0\). We have \(D'(R)<0\) for \(74\le R<R_*\)
and \(D'(R)>0\) for every \(R>R_*\).
\end{theorem}

\begin{proof}
For every finite \(R\ge74\) the two segments give the common
upper bound \(12.85\). Hence \(42<K<61\) at every minimum by
Proposition~\ref{prop:where}(1). For \(74\le R\le R_*\) the
stronger bound \(12.818\) forces \(b<.6\). For \(R>R_*\) we have
\(b\le(61/R_*)^2<.6\). Thus all these minima lie on the simple
branch in \(\mathcal R\).

Let \(q=K^2\) and \(h_t(q)=\widehat d(tq,\sqrt q)\).
The ray \(b=tq\) cuts the rectangle
\([0,.6]\times[42^2,61^2]\) in the \((b,q)\)-plane in a line
segment. The bounds just proved place the minimum in its relative
interior, also at \(t=0\). Strong convexity in
these coordinates gives \(h_t''>0\), hence a unique minimizer
\(q=K(t)^2\). The implicit function theorem applied to \(h_t'=0\)
gives analyticity of \(K(t)\), with \(K(0)=K_\infty\).
At \(R=74\), compactness and uniqueness ensure that the same
branch minimizes for \(R\) sufficiently close to \(74\) from
below. Defining \(\mathcal D(t)=h_t(K(t)^2)\), we obtain
\(\mathcal D(t)=D(t^{-1/2})\) for \(t>0\) in this range and
\(\mathcal D(0)=D(\infty)\).

Set \(t_*=R_*^{-2}\). At a constrained minimum the gradient
of \((b,q)\mapsto\widehat d(b,\sqrt q)\) is normal to the ray,
so it equals \(\widehat d_b(b,K)(1,-t)\).
Subtract the zero gradient at \((b_*,K_*^2)\), take the scalar
product with \((b-b_*,q-K_*^2)\) and use the Hessian bound in
\((y,Z)\) from Proposition~\ref{prop:local}. Since \(b=tq\)
and \(b_*=t_*K_*^2\), this yields
\[
 K_*^2(t-t_*)\widehat d_b\ge
 .039\left[\left(\frac{b-b_*}{.33}\right)^2+
 \left(\frac{K^2-K_*^2}{1133}\right)^2\right].
\]
The right side is strictly positive for \(t\ne t_*\).
Since \(h_t'(K(t)^2)=0\), differentiation of \(\mathcal D\) gives
\[
 \mathcal D'(t)=K(t)^2\widehat d_b(tK(t)^2,K(t)),\qquad
 D'(R)=-2R^{-3}\mathcal D'(R^{-2}).
\]
Thus \(\mathcal D'(t)\) has the sign of \(t-t_*\), which gives
the asserted signs for \(D'(R)\).
\end{proof}

Set \(c_\infty=-\mathcal D'(0)=-K_\infty^2\widehat d_b(0,K_\infty)\).
Expanding \(K(t)\) and \(\mathcal D(t)\) at zero gives
\[
 |k|=K_\infty/R+O(R^{-3}),\qquad
 D(R)=D(\infty)+K_\infty^2\widehat d_b(0,K_\infty)R^{-2}
                         +O(R^{-4}) .
\]
Strong convexity gives
\(-b_*\widehat d_b(0,K_\infty)\ge
 .039[(b_*/.33)^2+((K_\infty-K_*)/11)^2]\),
so \(\widehat d_b(0,K_\infty)<-.106\).

At the point \(p\) with \(b=0\), Cauchy's estimates with radii
\(1/11,.86\) bound the derivative errors by
\(1.76\cdot10^{-8},1.87\cdot10^{-9}\), respectively.
The polynomial bounds in Supplement~S8.2 and \(d_{zz}>.190\)
give \(|(K_\infty-51.5)/11-p_2|<10^{-8}\).
Using \(d_{zz}<.275,\ |d_{yz}|<.091\) to estimate the variation
between \(p\) and the minimum gives
\[
 \begin{aligned}
  50.01849720&<K_\infty<50.01849743,\\
  12.840588351&<D(\infty)<12.840588355,\\
  -606.662&<K_\infty^2\widehat d_b(0,K_\infty)<-606.661 .
 \end{aligned}
\]
Together with strict monotonicity on either side of \(R_*\),
the inequality \(D(0)>D(\infty)\) gives the unique maximum at zero.

\subsection{Regularity of the minimum and slopes of the active branches}
Each minimizing root is simple and hence admits a local analytic
continuation. The minimum may nevertheless pass from one branch
to another. To study its regularity we first place all minimizers
in a common compact set.

\paragraph{Compactness and regularity.}
To include both \(R=0\) and \(R=\infty\), let
\(\theta=\arctan R,\ \sqrt b=h\cos\theta,\ K=h\sin\theta\).
With the convention \(\tan(\pi/2)=\infty\), the preceding
results give for \(0\le\theta\le\pi/2\)
\begin{equation}\label{eq:profile}
 D^\circ(\theta):=D(\tan\theta)=
 \min\{\Re f:h\ge0,\ F_1(f,h^2\cos^2\theta,h\sin\theta)=0\}.
\end{equation}
The minimizing triples \((h,\theta,f)\) form a compact set with
\(h>0\), by the finite-interval bounds and the analytic branches at
the endpoints. Near each such triple the root depends analytically
on \(h,\theta\). A finite covering by smaller neighborhoods gives
a uniform upper bound \(C\) on the second derivative of its real
part with respect to \(\theta\). Evaluating the same branch at
the minimizing radius for \(\theta\) and at both
neighboring angles gives, for all sufficiently small admissible \(t\),
\[
 D^\circ(\theta+t)+D^\circ(\theta-t)-2D^\circ(\theta)\le Ct^2 .
\]
Thus \(D^\circ-C\theta^2/2\) is locally midpoint concave and
hence locally concave by continuity. This proves semiconcavity.
In particular the profile is locally Lipschitz in the interior.

\paragraph{One-sided derivatives.}
Fix \(.1\le R\le74\). Near a minimizing pair \((b,K)\) let
\(u(b,K)\) denote the real part of the corresponding simple root.
Stationarity along the ray gives \(2b\,u_b+K\,u_K=0\).
Lemma~\ref{lem:trans} implies \((u_b,u_K)\ne(0,0)\).
Indeed, if both derivatives vanished, differentiation of the
determinant identity would imply that the \(b\) and \(K\)
columns both belong to the real span of \(\mathcal F_\xi\).
In particular \(u_K\ne0\).
The function \(g(r)=u(b,r\sqrt b)\) touches \(D\) from above at \(R\).
Since \(D(r)>D(R)\) for \(r<R\) nearby, \(g(r)>g(R)\) there.
Thus \(g'(R)\le0\) and, since \(u_K\ne0\), we have
\(g'(R)=\sqrt b\,u_K<0\).
In the two remaining ranges \(D\) is analytic. Hence the rate
at fixed wavenumber, which agrees with \(D\) at the minimum and
bounds it from above nearby, has derivative \(D'(R)\). This proves
the asserted signs for all active branches.

For finite \(R>0\), let \(\mathcal A(R)\) consist of all minimizing
roots and their wavenumbers, and let \(g_j\) denote the corresponding
rates at fixed wavenumber. Then
\[
 D'_+(R)=\min_{j\in\mathcal A(R)}g_j'(R),\qquad
 D'_-(R)=\max_{j\in\mathcal A(R)}g_j'(R).
\]
For the first identity, every active branch gives an upper bound on
the right difference quotient. Conversely, choose \(h\downarrow0\)
along a sequence realizing the lower limit and take minimizers at
\(R+h\). By compactness a subsequence converges to a minimizer
at \(R\). Continue each root back to \(R\) at its own wavenumber.
The resulting rates are at least \(D(R)\) and their derivatives
converge by simplicity. This gives the reverse inequality. Negative
increments give the second identity. Thus \(D'_+(R)\le D'_-(R)\).

\subsection{Piecewise analyticity}\label{th:geom}
At a minimizing triple in \eqref{eq:profile} the simple root has
a unique local analytic continuation \(f(h,\theta)\). Let
\(v(h,\theta)=\Re f(h,\theta)\). If there were infinitely many
minimizing radii at a fixed angle, compactness would give a largest
accumulation point. Choose distinct minimizing radii converging
to it. By compactness a subsequence of their roots converges to
a minimizing root there. Simplicity places the subsequence on its
local branch. The real analytic function \(v(\cdot,\theta)\) must
therefore be constant on an interval around the accumulation point.
Every radius in this interval is then optimal, contradicting
maximality of the accumulation point.

Every minimizing radius is interior and satisfies \(v_h=0\).
By finiteness, \(v_h\) vanishes to finite order in \(h\) there.
The Weierstrass preparation theorem applied to its local
complexification gives a monic polynomial in the displacement
of \(h\) with analytic coefficients in \(\theta\). A finite cover
of the compact minimizing set bounds the number of minimizing
triples uniformly in \(\theta\).

Fix an angle \(\theta_0\). By compactness a finite family of these
polynomials covers all nearby minimizers. After removal of repeated
factors over the field of meromorphic germs at \(\theta_0\), analytic
continuation on a sufficiently small punctured disk permutes finitely
many simple roots. A substitution \(\theta-\theta_0=z^N\) for a
suitable positive integer \(N\) removes this monodromy. The original
monic polynomials bound the roots, so the singularity at \(z=0\)
is removable. Hence the critical radii and rates admit convergent
one-sided Puiseux expansions. On either side of \(\theta_0\) the
reality of the radii and the ordering of the corresponding rates
are determined by the first nonvanishing terms of imaginary parts
and pairwise differences, with identically vanishing series giving
exact equalities. A finite cover of the closed interval of angles
gives the asserted finite partition.
This proves Theorem~\ref{thm:profile}.
\section{Periodic sampling and resonance}\label{sec:lattice}
In the channel the longest spanwise wave attains the gap on a
square cell after removal of the horizontal mean
(Corollary~\ref{c:sampling}). In the pipe a minimizing wavelength
may divide a shorter period exactly and fail to divide a longer one.

Let \(D_\ell^{\ne0}(R)\) denote the scaled gap after removal of
the axial mean, a stronger restriction than zero flux. By
Proposition~\ref{prop:transfer} we need only restrict \(\sqrt b\)
in \eqref{eq:disk-minimum} to \(2\pi\mathbb N_{>0}/\ell\).

\subsection{Asymptotics at fixed Reynolds number}
For fixed \(R>0\), the positive minimizing wavenumbers \(k_j\)
are finite in number by Section~\ref{th:geom}. By simplicity, each
minimizing root gives a real analytic decay rate near \(k_j\).
Its first nonconstant Taylor term is \(c(k-k_j)^n\) with \(n\)
positive and even and \(c>0\).
Indeed, \(k_j\) is an interior minimum and local constancy would
contradict finiteness. If several roots minimize at \(k_j\), let
\(n_j\) be the largest such exponent and \(c_j\) the smallest
coefficient at that exponent.
\begin{proposition}[Sampling of minimizing wavenumbers]\label{prop:sampling}
With the preceding notation,
\[
 D_\ell^{\ne0}(R)-D(R)=\big(1+O_R(\ell^{-1})\big)
    \min_j c_j\,\operatorname{dist}
       \left(k_j,\tfrac{2\pi}{\ell}\mathbb N_{>0}\right)^{n_j}
                      \qquad(\ell\to\infty).
\]
In particular the difference is \(O_R(\ell^{-2})\).
Equality \(D_\ell^{\ne0}(R)=D(R)\) holds exactly when the
lattice contains a minimizing wavenumber. Consequently
\(D_\ell^{\ne0}(R)=D_*\) precisely at \(R=R_*\) with
\(\ell k_*/(2\pi)\) a positive integer. The full periodic
gap remains \(D_\ell(R)=a_0\).
\end{proposition}
\begin{proof}
At fixed \(k\ne0\) the swirl operator
in scaled units is a perturbation of norm at most \(R|k|\)
of the negative order-one Dirichlet operator shifted by \(-k^2\).
Consecutive Bessel zeros are separated by at least \(\pi\)
by Sturm comparison, so the gaps of their squares tend to infinity.
For a sufficiently large unperturbed eigenvalue in modulus,
the circle of radius \(R|k|+1\) centered at it has distance
\(R|k|+1\) from the unperturbed spectrum. By self-adjointness,
the resolvent norm on this circle is \(1/(R|k|+1)\). A Neumann
series keeps the circle in the resolvent set throughout the linear
homotopy, so the enclosed spectral projection retains rank one.
Hence the restricted spectrum is nonempty, and \eqref{energy}
gives attainment on the lattice.

At fixed \(R\), \eqref{energy} bounds \(|k|\) and \(|\Im f|\) on
each sublevel set of the decay rate. Lemma~\ref{lem:count} then
gives compactness. Since the constrained mean has strictly larger
rate, the rate is bounded away from \(D(R)\) outside the chosen
neighborhoods. Near \(k_j\) each minimizing branch is strictly
decreasing on the left and strictly increasing on the right.
It therefore suffices to compare the two adjacent lattice points.
At either point the least excess over \(D(R)\) is
\(c_j|k-k_j|^{n_j}(1+O_R(|k-k_j|))\), since larger powers give
smaller excess for sufficiently small \(|k-k_j|\), and at equal
powers the least leading coefficient suffices.
Both distances are at most \(2\pi/\ell\), so the relative error
is uniform even when one distance is arbitrarily small.
If \(k_j\) is a lattice point the difference vanishes. Minimizing
over \(j\) proves the formula. Attainment and Theorem~\ref{thm:main}
give both equality criteria for every \(\ell>0\).
\end{proof}

\subsection{Uniform estimates for large Reynolds numbers}
The lattice spacing \(2\pi/\ell\) tends to zero as \(\ell\to\infty\),
but the minimizing wavenumber is itself of order \(R^{-1}\) for large
\(R\). We therefore measure the spacing in \(K=R|k|\).
For \(74\le R<\infty\) define
\[
 t=R^{-2},\qquad g_t(K)=\widehat d(tK^2,K),\qquad
 \Delta=\operatorname{dist}\big(K(t),(2\pi R/\ell)\mathbb N_{>0}\big).
\]
In the notation of the proof of Theorem~\ref{thm:increase},
\(g_t(K)=h_t(K^2)\). Since \(h_t'(K(t)^2)=0\),
\[
 g_t''(K(t))=4K(t)^2h_t''(K(t)^2)>0 .
\]
This lower bound is uniform by compactness of \(0\le t\le74^{-2}\).
The minimizing points stay a positive distance from the sides
\(K=42,61\) and \(b=.6\). Hence \(g_t\) is defined on a neighborhood
of \(K(t)\) of radius independent of \(t\), with uniformly bounded
third derivative.
\begin{proposition}[Sampling in the scaled axial wavenumber]\label{prop:shear-sampling}
Along any sequence of periods and Reynolds numbers \(R\ge74\),
the difference \(D_\ell^{\ne0}(R)-D(R)\) tends to zero exactly
when \(\Delta\to0\). In this case, uniformly in \(R\),
\[
 D_\ell^{\ne0}(R)-D(R)
    =\tfrac12 g_t''(K(t))\Delta^2+O(\Delta^3).
\]
\end{proposition}
\begin{proof}
If \(\Delta\to0\), the nearest point of the scaled lattice
eventually lies in this neighborhood. Taylor expansion at \(K(t)\)
gives the upper bound and hence convergence of the difference to
zero. Conversely, if the difference tends to zero, the uniform
bound \(D(R)<12.841\) implies that all minimizing lattice modes
eventually have rate below \(12.85\). By
Proposition~\ref{prop:where}(1) they satisfy \(m=1\) and
\(42<K<61\).
By Lemma~\ref{lem:count} any sequence of such modes has a subsequence
along which \(t\to t_0\), \(K\to K_0\) and \(f\to f_0\).
By continuity the limiting root minimizes on
\(b=t_0K^2\), also when \(t_0=0\). Uniqueness gives
\(K_0=K(t_0)\). Thus the distance to \(K(t)\) tends to zero along
the full sequence, so \(\Delta\to0\).

These modes eventually lie on the same simple branch. The uniform
curvature bound and the upper estimate give
\(|K-K(t)|=O(\Delta)\). Taylor expansion at \(K(t)\), now using
\(|K-K(t)|\ge\Delta\), gives the reverse bound with a uniform
\(O(\Delta^3)\) remainder.
\end{proof}

At \(R_*\), for large \(\ell\) we have
\(\Delta=R_*\Delta_\ell\) with
\(\Delta_\ell=\operatorname{dist}(k_*,(2\pi/\ell)\mathbb Z)\).
Let \(t_*=R_*^{-2}\). The coefficient of \(\Delta_\ell^2\) is
\(\gamma_*=\tfrac12 R_*^2g_{t_*}''(K_*)>0\).
Thus the resonant periods are precisely the positive integer multiples
of the wavelength \(2\pi/k_*\simeq 11.4985\), in units of the pipe radius.
The exponent two is sharp since \(\Delta_\ell=\pi/\ell\) at
half-integer \(\ell k_*/(2\pi)\).

\paragraph{Simultaneous limits.}
As \(R\to\infty\) and the period varies, continuity gives
\(D_\ell^{\ne0}(R)\to D(\infty)\) exactly when \(\Delta\to0\).
In this case analyticity gives
\[
 D_\ell^{\ne0}(R)-D(R)=
 \tfrac12\widehat d_{KK}(0,K_\infty)\Delta^2+
 O\big((R^{-2}+\Delta)\Delta^2\big).
\]
For instance, if \(\ell/R\to c\in(0,\infty)\), convergence to
\(D(\infty)\) is equivalent to \(cK_\infty/(2\pi)\) being a positive
integer. Indeed the lattice spacing tends to \(2\pi/c>0\), so only
finitely many lattice indices can approach \(K_\infty\).
If \(\ell/R\to\infty\), convergence always holds.

\paragraph{A bound for every period.}
Set \(A_R=.33^{-2}+R^4/1133^2\),
\(b_R=(b_*/.33^2+R^2 K_*^2/1133^2)/A_R\) and
\(\mathcal B_\ell=\{(2\pi n/\ell)^2:n\ge1\}\).
Completing the square in \(Q_2\) on this lattice gives
\[
 D_\ell^{\ne0}(R)-d_*\ge\min\left\{12.818-d_*,\
 .0195\left[\frac{(R^2 b_*-K_*^2)^2}{.33^2R^4+1133^2}
         +A_R\operatorname{dist}(b_R,\mathcal B_\ell)^2\right]\right\}.
\]

\subsection{Curvature at the minimum}
The same Hessian determines \(D''(R_*)\), the curvature after
minimization over \(k\), and \(\gamma_*\), the quadratic coefficient
at fixed \(R_*\).

Let \(H=D^2\widehat d(b_*,K_*)\) in the physical coordinates \((b,K)\).
With \(u=(1,K_*/(2b_*))^t\), \(v=(0,\sqrt{b_*})^t\), stationarity gives
the Hessian of \(g(b,R)=\widehat d(b,R\sqrt b)\) at its minimum as
\([u\ v]^t H [u\ v]\). Minimizing in \(b\) takes the Schur complement
of \(g_{bb}=u^tHu>0\). The determinant of this Hessian is
\(b_*\det H\). At \(R=R_*\) the function \(k\mapsto g(k^2,R_*)\) equals
\(g_{t_*}(R_*k)\) near \(k_*\). Since \(g_b=0\) at the minimum,
\(R_*^2 g_{t_*}''(K_*)=4b_*g_{bb}\).
Consequently
\[
 D''(R_*)=\frac{b_*\det H}{u^tHu},\qquad
 \gamma_*=2b_*u^tHu,\qquad
 \gamma_*D''(R_*)=2b_*^2\det H>0 .
\]
\section{The axisymmetric modes}\label{sec:axis}
The curvature estimates are local. To deduce the sharp spectral gap
we must also exclude more weakly damped modes outside the region
where these estimates hold. We now prove Proposition~\ref{prop:where},
starting with the two factors of \(F_0\). Section~\ref{sec:pressure}
treats the azimuthal orders \(m\ge2\) and the case \(m=1\) for
bounded \(K\). Section~\ref{sec:walls} completes the proof for
\(m=1\) and large \(K\).

For the swirl component, taking the inner product of
\((A_1-f+\ii K(1-r^2))u_\theta=0\) with \(u_\theta\) in
\(L^2(r\,\dd r)\) gives \(\Re f\ge a+b\) for all \(b,K\ge0\).
For the meridional component we use the following estimate.

\begin{proposition}\label{th:axisnew}
For \(b,K\ge0\) every zero of the meridional factor satisfies
\[
                  \Re f>\frac{74}{5}+\frac b2+10^{-5}\sqrt K .
\]
\end{proposition}
\begin{proof}
The meridional vorticity need not vanish at the wall, so testing its
equation against the vorticity leaves an unknown boundary term.
The integral in \eqref{eq:axis-moment}, with variable upper limit,
defines a primitive that vanishes at both endpoints. We divide
this primitive by the regular solution of the homogeneous equation
to retain a lower bound of \(b/2\) for the axial diffusion term.

\paragraph{Normalization by the homogeneous solution.}
Let $X=r^2$, $Y=r\omega(r)$ and $h=\Phi_1(r)/r$, where $\omega$
is the regular solution and $\Phi_1$ solves $A_1\Phi_1=0$ with
$\Phi_1(1)=1$ as in Section~\ref{sec:operator}.
Set $\sigma=\Re f$ and $\xi=K-\Im f$. The two scalar equations and the
wall moment are
\[
 -4XY_{XX}+[b-\sigma+\ii(\xi-KX)]Y=0,\qquad
 Xh_{XX}+2h_X=bh/4,\qquad \int_0^1 hY\,\dd X=0.
\]
Define $U(X)=\int_0^X hY\,\dd X$, $V(X)=\int_0^X U\,\dd X$ and $u=U/h$.
The power series at the origin imply that the integrals are
independent of the path. We have $u=O(X^2)$ and $V=O(X^3)$ at
zero, and $u(1)=0$. Let $q=1+2Xh_X/h$.
Differentiating $XhY_X-(Xh)_XY=XU_{XX}-qU_X$ and integrating
the resulting identity from zero gives
\[
 -4XU_{XX}+4qU_X+[-\sigma+\ii(\xi-KX)]U+\ii KV=0.
\]
After division by $h$ this becomes
\begin{equation}\label{eq:axu}
 -4Xu_{XX}+4u_X+[B_b-\sigma+\ii(\xi-KX)]u+\ii K V/h=0,
 \qquad B_b=b+2(q-1)/X-4q_X .
\end{equation}
Indeed, $2Xq_X=1+bX-q^2$. Moreover, $h$ has no zeros for
$\Re X\ge0$. A zero away from the origin would give a nontrivial
regular solution of the homogeneous Dirichlet problem with
parameter $bX$, contradicting the energy identity.

Let $G$ be the Dirichlet inverse of $A_1$ at $b=0$ and $v(r)=r$.
For parameter $t$, the regular solution with boundary value one
is $(I+tG)^{-1}v$. By Green's formula, its derivative at the wall
is $1+t((I+tG)^{-1}v,v)$ in $L^2(r\,\dd r)$. Since $\|v\|^2=1/4$,
the spectral theorem applied to $G$ with $t=bX$~gives
\[
 q-1=\frac{bX}{4}\,\mathbb E M,\qquad M=(1+\nu bX)^{-1},\qquad \nu\ge0.
\]
Here $\mathbb E$ denotes integration against the normalized spectral
measure of $v$. Thus $B_b=b\,\mathbb E(1+M/2-M^2)$. In the closed right half-plane,
$0\le\Re M\le1$ and $\Re(M^2)\le(\Re M)^2$. It follows that
\begin{equation}\label{eq:masshalf}
                      \Re B_b\ge b/2.
\end{equation}

\paragraph{An energy estimate on a complex contour.}
For real \(X\) the transport coefficient \(\ii(\xi-KX)\) is purely
imaginary. Deforming \([0,1]\) into the upper half-plane with both
endpoints fixed preserves the boundary conditions and gives a
positive real part \(K\Im X\) in the interior when \(K>0\).
For a related use of complex deformation in the
inviscid limit of the Orr--Sommerfeld problem in a channel see
J\'ez\'equel and Wang \cite{JW}. In the remainder of the proof primes
denote differentiation with respect to \(x\). Let
\[
 0<x<1,\quad w=1-x,\quad \theta=13/20,\quad
 X=x\rho,\quad \rho=1+\ii\theta w,\quad
 j=X'=1+\ii z,\quad z=\theta(1-2x).
\]
Let $J=1+z^2$ and $g=1+\theta z$.
The same spectral measure gives
\(h'/h=(b/8)\mathbb E[j/(1+\nu bX)]\). Its real part is nonnegative because
$\Re(j\overline X)=x(1+z\theta w)>0$ and $\Re j=1$.
Introduce
\[
 \kappa=57/20,\qquad \delta=3/2,\qquad
 t=2\sqrt K\,w^{3/2}/15,\qquad y=t/(1+t),\qquad p=Jx^{-\kappa}(1+t).
\]
Then $wy'=-\delta y(1-y)$ and $\ell=p'/p=J'/J-\kappa/x-\delta y/w$.
Let $s_+=\max(0,\sigma-74/5-b/2)$. We multiply \eqref{eq:axu} by
$p\bar u$ and integrate by parts in $x$. With
\[
 A=\Re(X/j^2)=xg/J^2,\qquad
 B=(X/j^2)(\ell-j'/j)+2/j ,
\]
we obtain from \eqref{eq:masshalf} and $V'=jhu$ that
\begin{align*}
 s_+\int_0^1p|u|^2\dd x\ge {}&4\int_0^1 p\left(A|u'|^2+\Re(Bu'\bar u)-\tfrac{37}{10}|u|^2\right)\,\dd x\\
 &+K\int_0^1\frac{p}{J|h|^2}
 \left(\theta xw|V'|^2+\Re((-z-\ii)V'\bar V)\right)\,\dd x .
\end{align*}
For real functions $H$ and $k_0\ge0$ specified below, we subtract
$(pH|u|^2)'$ and $(p k_0|V|^2/(J|h|^2))'$ from the respective
integrands, keeping the factors $4,K$ outside. The boundary terms
vanish by the estimates at zero, $u(1)=0$, $H=O(w^{-1})$ and
$k_0(1)=0$. Dropping the nonnegative term $2k_0\Re(h'/h)|V|^2$
in the second integrand and completing the squares in $u'$ and $V$ gives
\begin{align}
 s_+\int_0^1p|u|^2\dd x&\ge\int_0^1 p(4D+KT)|u|^2\,\dd x,\label{eq:axsign}\\
 D&=-H'-\ell H-\frac{|B-2H|^2}{4A}-\frac{37}{10},\qquad
 T=\theta xw-\frac{1+(z+2k_0)^2}{4G_0},\nonumber\\
 G_0&=(\kappa/x+\delta y/w)k_0-k_0'.\nonumber
\end{align}
For \(K>0\) the coefficient \(G_0\) is positive, as verified below.
At \(K=0\) omit the second square and interpret \(KT\) as zero.

The choice of $t$ ensures that multiplication by $xw^2$ transforms
$Kxw$ into a multiple of $x^2t^2$. The substitution $y=t/(1+t)$
then reduces the estimate for all $K$ to one on the unit square.
We choose $H=P/(Jw)$ and $k_0=yL$, where
\[
 P=1.86w^2-.39x+.70xy(2x-1),\qquad
 L=2.40-1.85y .
\]
Let $v=\kappa w+\delta xy$. Then $xwG_0=yG$ with
\[
 G=vL+\delta x(1-y)\partial_y(yL)
   =\kappa wL+\delta x\{.55+1.85(1-y)^2\}>0 .
\]
To estimate the right-hand side of \eqref{eq:axsign}, define
\begin{align*}
 C&=2Jw-v(1+\theta wz)-2\theta^2xw^2,\qquad
 E=\theta x(2w-v),\\
 D_{\rm ax}&=4g\left((v-x)P-xwP_x+\delta xy(1-y)P_y\right)
 -\tfrac{74}{5}xw^2gJ-(C-2P)^2-(E-2zP)^2,\\
 N&=(1-y)^2GD_{\rm ax}+
  \tfrac{225}4 x^2gJy\left(\theta yG-\tfrac14[1+(z+2yL)^2]\right).
\end{align*}
Indeed $wjJ(B-2H)=C+\ii E-2jP$, and $D_{\rm ax}=4xw^2gJD$.
Using $Kw^3=\tfrac{225}4 y^2/(1-y)^2$ yields
\(N=xw^2gJ(1-y)^2G(4D+KT)\).
Appendix~\ref{app:axis-sign} gives $1000N>(1-y)^2+\tfrac38 x^2y^2$.
Since $gJG\le(1+\theta^2)^2 \kappa(2.40)<15$, this implies
\[
 4D+KT>\frac1{15000}\left(\frac1{xw^2}+\frac{Kxw}{150}\right)
          \ge 10^{-5}\sqrt K .
\]
The last inequality follows from the arithmetic--geometric mean
inequality and $w\le1$. Since $u=0$ would imply $Y=0$,
\eqref{eq:axsign} proves the assertion, including the case $K=0$.
\end{proof}
\section{Localization of the non-axisymmetric modes}\label{sec:pressure}

For \(m\ge1\) the pressure couples the radial and axial equations.
We use two formulations of this system. Retaining both wall
conditions on \(W\) gives a bound on the phase speed and a
fourth-order estimate for \(m\ge2\). We also use this formulation
in Section~\ref{sec:walls} to estimate the wall derivative.
Alternatively, imposing \(W'(1)=0\) via \eqref{eq:moment-bridge}
eliminates \(\Im f\) from the energy inequality. The resulting
estimate holds on an entire vertical line.

\subsection{Elimination of the pressure and bounds on the phase speed}\label{sec:speed}
We use the cancellation of Chen, Wei and Zhang
\cite[Lemma~2.1 and (2.8)]{CWZpipe} to eliminate the pressure
while retaining both wall conditions. As in Section~\ref{sec:det},
let \(A=A_m\). For \(m\ge1\), define $x=r^2$, $\gamma=b/m^2$,
$p=m^2+bx$, $g=m^2/p$, $h=1-g$, $d=2\gamma rg$ and $e=4\gamma g^2$.
For \(K>0\), let
\[
  \sigma=\Re f,\qquad \xi=K-\Im f,\qquad \alpha=\xi/K,
  \qquad Q=-\sigma+\ii K(\alpha-x).
\]
For \(k>0\) the phase speed is \(-\Im\lambda/k=\Im f/K=1-\alpha\).
Since the fluid speed is \(1-r^2\), the critical circle on which
the fluid travels with the wave has radius \(\sqrt\alpha\) when
\(0<\alpha<1\).

Let $B=A+d\partial_r$, $C=A-d\partial_r$, $S=B+e$
and $\dd\omega=r\dd r$, $\dd\mu=g\dd\omega$, $\dd\nu=\dd\omega/g$.
The Dirichlet forms of $B,C$ in $\mu,\nu$ respectively have
density $E(u)=|u'|^2+(p/x)|u|^2$. In $\omega$, $B^\dagger=C-e$.
To check $B^\dagger B=A^2$ as differential expressions, use
\[
 g'=-dg,\qquad d'+d/r=2d'+d^2=e,\qquad e'=-2de .
\]
Indeed in \(B^\dagger B-A^2\) the second and first derivative
coefficients reduce to \(e-2d'-d^2\) and \(-d''-dd'-ed\), respectively.
Both vanish. The constant term vanishes since \(d(p/x)'+e\,p/x=0\).
The same identities give \(C(gu)=gSu\). Throughout this
calculation \(T=r\partial_r\), as in Section~\ref{sec:det}.

For the construction of approximate solutions in Section~\ref{sec:walls},
it is useful to prescribe the pressure. The pressure equation then
determines the radial velocity, and the radial momentum equation
determines \(\zeta\), even at \(b=0\). For a regular function
\(\Phi\), let
\[
 P=-4\ii K\Phi,\qquad W=A\Phi,\qquad U=QW+TP,\qquad
 V=-BW,\qquad 2\zeta=AW+U .
\]
This parametrizes all solutions of the first and third equations
of Section~\ref{sec:det}, since \(K>0\).
By \([A,T]=2(A-b),\ [A,Q]=4\ii K(1+T)\),
\[
 AU=QAW-4\ii KW-2bP,\qquad BU=QBW-4\ii KgW,
\]
where the second identity uses \(T^2P=pP+4\ii KxW\).
Only the axial equation remains to be imposed. Twice its residual is
\begin{equation}\label{eq:scalar25}
\begin{aligned}
 \mathscr R&=(2A+Q)U-B^\dagger V=2[(A+Q)\zeta-2\ii KW-bP]\\
  &=[A^3+2QA^2+Q^2A+8\ii K(2b-A)-4\ii KQT]\Phi .
\end{aligned}
\end{equation}
At the wall, the boundary conditions give \(U-V=2\zeta+dW'=0\).
Consequently every mode satisfies
\begin{equation}\label{pair}
 \begin{gathered}
 (2A+Q)U-B^\dagger V=0,\qquad BU+QV-4\ii KgB_D^{-1}V=0,\\
 U(1)=V(1),\qquad W=-B_D^{-1}V,\qquad W'(1)=0 .
 \end{gathered}
\end{equation}
Here \(B_D^{-1}\) denotes the regular Dirichlet inverse of \(B\).
Its existence follows from positivity of the Dirichlet form in
\(L^2(\dd\mu)\). The inverse imposes only \(W(1)=0\).

To estimate the phase speed, define \(Z\) by \(4gZ=U-V\), so that
\(Z(1)=0\). Subtracting the second equation of \eqref{pair} from the
first and using \(2A-B=C\), \(B^\dagger=C-e\) and \(C(gZ)=gSZ\)
gives the first equation below. Substituting \(U=4gZ-BW\) into
the second equation of \eqref{pair} gives the second.
\begin{equation}\label{Zsystem}
 (S+Q)Z=\ii KW+\gamma g BW,\qquad
 B^2W+QBW-4\ii KgW=4B(gZ).
\end{equation}

\begin{lemma}\label{lem:speed}
Let \(m\ge1,\ b\ge0,\ K>0\) and let \(f\) be a zero of \(F_m\)
with \(\sigma=\Re f\le14\). This includes the formal case \(b=0\).
For \(t=\operatorname{dist}(\xi,[0,K])>0\),
\(14t^4<16K^2(14+t/2)\).
We have \(\xi>0\) if \(\sigma\le13\) or \(b\ge1\).
When \(\sigma\le13\) we also have \(\xi<K\) whenever \(m\ge2\),
\(b\ge13\) or \(K\ge18600\).
\end{lemma}

In particular, on the line \(\sigma=13\) we have \(0<\alpha<1\)
if \(m\ge2\) or \(K\ge18600\).
In Sections~\ref{app:speed} and~\ref{calc:faces-wall-speed} we prove
the lemma by estimating the pressure contribution at each endpoint
of the phase speed interval. Near the axis we separate the
contributions of the modulus and phase to the energy. Near the wall
we divide \(W\) by \(\alpha-r^2\). Even at \(\alpha=1\) the
quotient vanishes at the wall, since \(W(1)=W'(1)=0\).

\subsection{The projected pressure equation}
For estimates on a vertical line we can avoid a separate bound on
the phase speed. Returning to the three equations of
Section~\ref{sec:det}, we introduce two unknowns with zero trace.
An orthogonal projection then eliminates \(\Im f\) from the real
part of the energy identity. The argument applies also to \(K=0\).

For \(m\ge1\), let \(G,N\) denote the Dirichlet and Neumann
inverses of \(A\), respectively. Let \(\phi\) be the regular
solution of \(A\phi=0,\ \phi(1)=1\) and let \(q_h=\phi'(1)\).
We use the inner product of \(L^2(r\,\dd r)\).
Set \(w_0=AW,\ a_w=-w_0(1),\ v_0=w_0+a_w\phi\).
By Green's formula, \(W'(1)=0\) implies \((w_0,\phi)=0\). Thus
\(w_0\) is the orthogonal projection of \(v_0\) onto \(\phi^\perp\).
The radial momentum equation at the wall gives \(P'(1)=a_w\). Hence
\begin{equation}\label{eq:projected}
 \begin{aligned}
 P&=-4\ii KNGw_0+(a_w/q_h)\phi,\\
 F&=2\ii K(I-2bN)Gw_0+(ba_w/q_h)\phi,\\
 (A+Q)\zeta&=F,\qquad Av_0+Qw_0=2A\zeta+2F .
 \end{aligned}
\end{equation}
Indeed \(W=Gw_0\), and the first line follows by lifting the
Neumann data with \(\phi/q_h\). Applying \(A\) to radial momentum
gives the last identity since \([A,Q]=4\ii K(T+1)\) and
\(ATP=TAP+2(A-b)P\). In particular
\([A,Q]W+ATP=-4\ii KW-2bP\).
We test the equations for \(\zeta\) and \(v_0\) against \(\zeta\)
and \(v_0\), respectively. Let \(X=G^{-1/2}v_0,\ Y=G^{-1/2}\zeta\)
and \(Z=G^{1/2}F\), where \(Z\) now replaces the auxiliary variable
of \eqref{Zsystem}. For any \(s\in\R\) a root with $\Re f\le s$
satisfies
\[
 \|X\|^2-s\|w_0\|^2+\Re(\ii K(1-r^2)w_0,v_0)\le 2\Re(Y+Z,X),\qquad
 \|Y\|^2-s\|\zeta\|^2\le\Re(Z,Y).
\]
The terms involving $\Im f$ vanish since $(w_0,v_0)=\|w_0\|^2$.

For later use let $H=\|\phi\|^2$, $P_0=m^2+b$ and
$e=G^{1/2}\phi/\sqrt H$, $E=e\otimes e$.
We use $(u\otimes v)X=(X,v)u$.
Green's formula gives \((Gv)'(1)=-(v,\phi)\) for any radial source
\(v\), hence the Neumann correction below. Apply it also to
\(A(T\phi)=-2b\phi\), using \((T\phi)'(1)=P_0\), to obtain
\begin{equation}\label{moments}
 \begin{gathered}
 T\phi=q_h\phi-2bG\phi,\qquad q_h^2+2bH=P_0,\qquad
 N=G+\phi\otimes\phi/q_h,\\
 (1-r^2)\phi=4(1+q_h)G\phi-8bG^2\phi .
 \end{gathered}
\end{equation}
For the last identity use
\(A[(1-r^2)\phi]=4(1+T)\phi\) and the zero wall value.
Define \(r_h=b/q_h,\ \rho_h=2r_h H,\ J_l=\Re(\ii\bar a_w(w_0,G^l\phi))\).
Since \((w_0,\phi)=0\), we have \(Nw_0=Gw_0\) and
\(((I-2bN)Gw_0,w_0)=(Gw_0,w_0)-2b\|Gw_0\|^2\in\R\).
Thus \(\Re(F,w_0)=0\), leaving only the wall component of \(v_0\) in
\[
 \Re(F,v_0)=r_h H|a_w|^2+2K[(1-\rho_h)J_1-2bJ_2].
\]
Indeed \(G(I-2bN)\phi=(1-\rho_h)G\phi-2bG^2\phi\).
The transport term is \(4K[(1+q_h)J_1-2bJ_2]\).
The terms in \(J_2\) cancel. Since \(q_h+\rho_h=P_0/q_h\),
\begin{equation}\label{rankform}
 \Re(\ii K(1-r^2)w_0,v_0)-2\Re(F,v_0)
 =4K(P_0/q_h)J_1-2r_h H|a_w|^2 .
\end{equation}
Equivalently the \(X\) block on the left after this subtraction is
\(I-sG+(s-2r_h)E+2\ii K(P_0/q_h)[E,G]\),
since \(a_w=(v_0,\phi)/H\) and
\(2(\ii[E,G]X,X)=4J_1\).
Thus the commutator depends only on the moments against $e$ and $Ge$.
In particular,
$\|[E,G]\|^2=\|e\|^2\|Ge\|^2-|(e,Ge)|^2$.
Estimating the two terms of the commutator separately loses
the cancellation expressed by the last term.

\subsection{An estimate for a linear functional}
We need a bound on a single moment of the axial velocity.
Estimating its norm first would lose the dependence on the angle
between the forcing and the test function. The following lemma
retains this dependence and will also be used to estimate the
wall derivative in Section~\ref{sec:walls}.
\begin{lemma}\label{lem:obs}
In a complex Hilbert space, \(\|x\|^2\le\Re(P,x)\) is equivalent to
\(\|2x-P\|\le\|P\|\). In particular, for every \(h\),
\[
 2|(x,h)|\le\|P\|\|h\|+|(P,h)|,\qquad
 4\Re(x,h)\le\|P+h\|^2 .
\]
\end{lemma}
\begin{proof}
For the first inequality apply Cauchy--Schwarz to \((2x-P,h)\).
The second follows from \(\|2x-P-h\|^2\ge0\).
\end{proof}
\subsection{Bounds from the first two Dirichlet eigenvalues}
\begin{proposition}\label{prop:pressure}
Let \(M^2=m^2+b\). For the parameters in each row of the table,
every zero of \(F_m\) satisfies \(\Re f>s\).
\[
\begin{array}{c|c|c|c}
 m&\text{condition on }b& 0\le K\le&s\\\hline
 2& b\ge0 &135+6b&15\\
 2& b\ge16 &440&13\\
 \ge3& b\ge0&440&15\\
 1&M\ge11&M^3/[2(.60)^3]&13
\end{array}
\]
In particular, if \(R\le55\), then \(\Re f>15\) for every mode with
\(k\ne0\) and \(m\ge2\).
\end{proposition}
\begin{proof}
We apply Lemma~\ref{lem:obs} to the axial inequality with
\(x=(1-s/L)Y,\ P=Z\), where \(L>s\) is a lower bound for the
first Dirichlet eigenvalue. In the other inequality, the commutator
in \eqref{rankform} couples the real and imaginary parts of \(X\).
Multiplication by a constant phase makes these orthogonal. This
allows us to estimate the energy using the first two Dirichlet
eigenvalues and to bound each alternating term by the product of
the two norms and the square root of a Gram determinant.
Appendix~\ref{app:pressure} reduces the proof to three polynomial
inequalities per row, each valid on the full parameter range.

Now \(55\sqrt b<135+6b\). For \(m\ge3,\ b\le64\) we have \(K\le440\)
at \(R\le55\). For \(m\ge3,\ b>64\), the azimuthal orders of all
Cartesian components are at least two, so the energy bound improves to
\(26+b-R>15\).
\end{proof}

\begin{theorem}[Higher azimuthal orders]\label{thm:higher}
For every \(m\ge2\) and every \(b,K\ge0\), each zero of \(F_m\)
satisfies \(\Re f>13\).
\end{theorem}
\begin{proof}
Let \(K_0=135\) for \(m=2,\ b\le16\) and \(K_0=440\) otherwise.
Proposition~\ref{prop:pressure} gives the assertion for \(0\le K\le K_0\).
For \(K\ge K_0\) we exclude zeros on \(\Re f=13\) by the argument
in Appendix~\ref{sec:clamped-test}. We outline the main steps.

The system \eqref{Zsystem} allows us to integrate the fourth
derivative of \(W\) by parts twice without introducing unknown
boundary terms. A complex translation in the variable
\(t=\log(x/(1-x))\) fixes the endpoints in \(x\) and preserves
the differential equation for the squared radius. Indeed, for a
fixed complex number \(e\) in the first quadrant, the continued
squared radius is \(X=e x/(1-x+e x)\) and \(\partial_t X=X(1-X)\).
The ratio
\[
       z=\frac{(1-\alpha)x}{\alpha(1-x)+(1-\alpha)x}
\]
lies in \((0,1)\) by Lemma~\ref{lem:speed} and measures position
relative to the critical level. A further change of variables for
\(b\) reduces the estimates to the unit cube. The two integrations
by parts give a quadratic form affine in \(K\). By adding total
derivatives whose integrals vanish, we obtain a positive definite
form at \(K_0\) with positive semidefinite coefficient of \(K\).
The bound for \(K_0=440\) is uniform in \(m\) and \(b\) in the
stated range. At \(K_0=135\) we retain the dependence on \(b\).
Thus no zero can cross \(\Re f=13\) as \(K\) increases at fixed
\(b\), and the result follows from Lemma~\ref{lem:count}.
\end{proof}

\subsection{A finite-rank multiplier for the first azimuthal mode}\label{sec:mult}
For \(m=1\) the aim is to localize the least damped modes in a
rectangle in the \((b,K)\)-plane. To this end we modify the weights
of the first few radial modes in the projected equations. The
multiplier must preserve the cancellation of \(\Im f\) and give a
quadratic form that is positive on an interval of \(K\).

On the line \(\Re f=s\) let \(\xi=K-\Im f,\ x=r^2\), so that
\(Q=-s+\ii\xi-\ii Kx\). In this subsection \(G\) denotes the
Dirichlet inverse of \(A_m\) at \(b=0\). The Dirichlet inverse in
\eqref{eq:projected} is then \(R_bG\), with \(R_b\) defined below.
Let \(E\) be the Dirichlet energy space at \(b=0\), with embedding
\(\iota:E\to L^2(r\dd r)\). Thus \(G=\iota^*\iota\) on \(E\),
and \(G\) acting from \(L^2(r\dd r)\) to \(E\) denotes \(\iota^*\).
We use the notation
\[
 \begin{gathered}
 G_x=\iota^*x\iota,\quad A_b=I+bG,\quad R_b=A_b^{-1},\quad
 e=Gr^m,\quad u=R_b e,\quad \phi=r^m-bu,\quad u_x=G(x\phi),\\
 H=\|\phi\|_{\rm mass}^2,\quad q_h=\phi'(1),\quad
 P_b=u\otimes u/H,\quad D=G-P_b,\quad D_x=G_x-u_x\otimes u/H .
 \end{gathered}
\]
The subscript \(x\) on \(G_x,u_x,D_x\) indicates multiplication
by \(x\). Outer products use the energy inner product, and the
subscript \({\rm mass}\) denotes the norm or inner product of
\(L^2(r\,\dd r)\). Recall from Section~\ref{sec:pressure} that
\(w_0=AW,\ v_0=w_0-w_0(1)\phi\)
and \(w_0\) is the \(L^2(r\,\dd r)\) projection of \(v_0\) onto
\(\phi^\perp\). Since \(u=G\phi\), we have \(Gw_0=Dv_0\),
\(G(xw_0)=D_xv_0\) and \(W=R_bDv_0\). Let \(N_b\) denote the
Neumann inverse of \(A_m\). Here and in
Sections~\ref{calc:fixed}--\ref{calc:link}, \(B,C\) now denote
bounded operators on \(E\) in place of the differential expressions
of Section~\ref{sec:speed}. We define them together with \(J_b\) by
\[
 B=\iota^*(I-2bN_b)\iota=G-2b(G^2R_b+u\otimes u/q_h),
 \qquad C=BR_bD,\qquad J_b=2bP_b/q_h .
\]
Indeed the pressure \(P\) is \(-4\ii K N_bW+(v_0,\phi)_{\rm mass}\phi/(Hq_h)\).
Applying \(G\) to \(4\ii KW+2bP\) gives
\(4\ii KCv_0+J_bv_0\). This source occurs in both equations when the
second unknown is \(2\zeta\). Consequently
\[
 \begin{gathered}
 (\mathsf F+\ii\xi M)(v_0,2\zeta)^t=0,\quad M=\operatorname{diag}(D,G),
 \qquad T=\begin{pmatrix}A_b&-A_b\\0&A_b\end{pmatrix},\\
 V_0=-sM-\begin{pmatrix}J_b&0\\J_b&0\end{pmatrix},\quad \mathsf F_0=T+V_0,\quad
 \mathsf F_1=\begin{pmatrix}-D_x-4C&0\\-4C&-G_x\end{pmatrix},\quad
 \mathsf F=\mathsf F_0+\ii K\mathsf F_1 .
 \end{gathered}
\]
If the pair vanished, \(w_0,W\) and the pressure would vanish too.

The following identities in \(L^2(r\,\dd r)\) remain valid if we
restrict the embedding \(J=\iota\) to a finite-dimensional subspace
of \(E\) containing \(e\). Let \(v=r^m,\ E_b=I+bJJ^*,\ N_0=JJ^*+v\otimes v/m\).
Then \(\phi=E_b^{-1}v=v-bJu,\ q_h=m+b(\phi,v)\).
In a compression the latter formula defines \(q_h\).
Only in the full space do we identify it with \(\phi'(1)\).
For the orthogonal projection \(\Pi_b\) onto \(\phi^\perp\),
\[
 D=J^*\Pi_bJ,\quad D_x=J^*r^2\Pi_bJ,\quad
 R_bJ^*=J^*E_b^{-1},\quad
 B=J^*(I-bN_0)(I+bN_0)^{-1}J .
\]
The last identity follows from
\(N_0(I+bN_0)^{-1}=JJ^*E_b^{-1}+\phi\otimes\phi/q_h\)
by the rank-one inverse formula.

Now let \(W\) denote a positive diagonal operator commuting
with \(M\), and \(Z\) Hermitian on \(E^2\).~Then
\[
 \operatorname{sym}[(W+MZ)(\mathsf F+\ii\xi M)]
    =\operatorname{sym}[(W+MZ)\mathsf F],\qquad
 \operatorname{sym}U=(U+U^*)/2 ,
\]
since \(WM+MZM\) is Hermitian. It suffices to prove positivity of
the Hermitian part on the right. For fixed \(b\) and multiplier,
it depends affinely on \(K\).

We choose \(Z\) supported on the first few Jacobi polynomials.
Appendix~\ref{app:pressure} bounds the coupling of these polynomials
to the remaining radial modes. The argument does not require
positivity of the multiplier itself.

\begin{proposition}[Bounds for the first azimuthal mode]\label{prop:fixed}
For the parameters in each row of the table, every zero of \(F_1\)
satisfies \(\Re f>s\).
\[
\begin{array}{c|c|c|c}
 m&b&K&s\\\hline
 1&[16,\infty)&[0,1024]&14.8\\
 1&[0,16]&[128,1024]&14.8\\
 1&[0,\infty)&[1024,18600]&13
\end{array}
\]
\end{proposition}
\begin{proof}
For \(0\le b\le120\), define
\[
 t=\frac{4b}{120+3b},\qquad K_-(b)=128-882t^2.
\]
The first two rows follow from a common lower endpoint \(K_-(b)\),
which decreases from \(K_-(0)=128\) to \(K_-(16)=0\) and is
negative for \(b>16\). For \(b\le120\), Section~\ref{calc:fixed}
establishes positivity at \(K_-(b)\) and \(1536\) for \(s=14.8\),
and at \(1536\) and \(18600\) for \(s=13\). The second multiplier
also applies on an overlapping interval extending to \(b=408\).
For fixed \(b\), affine dependence on \(K\) gives positivity between
the endpoints. Only the quadratic form is evaluated for negative
\(K\). Section~\ref{calc:link} extends the estimates to the full
radial space.

To pass from a line to a half-plane we use Lemma~\ref{lem:count}.
For \(16\le b\le120\), start at \(K=0\), where the Stokes rates
are at least \(a_0+b>14.8\). Since \(K_-(b)\le0\), the first test
excludes crossings of \(14.8\) up to \(K=1536\).
For \(128\le K\le1536\) now decrease \(b\) from 16 to zero at
fixed \(K\). The same test applies since \(K_-(b)\le128\).
For \(b>120,\ K\le1024\), \eqref{energy} gives
\(\Re f\ge4+b-K/\sqrt b>14.8\). This proves the first two rows.

In particular, if \(b\le120\) and \(1024\le K\le1536\), then
\(\Re f>13\). For \(b>120\) the same conclusion follows from
Proposition~\ref{prop:pressure}, since \(11^3/[2(.60)^3]>1536\).
Thus \(F_1\) has no zeros in \(\Re f\le13\) at \(K=1536\) for any
\(b\). For \(0\le b\le408\) the second multiplier allows us to
continue to \(K=18600\). For \(b>408\) Proposition~\ref{prop:pressure}
applies directly, since \(409^{3/2}/[2(.60)^3]>18600\).
\end{proof}
\subsection{Localization and simplicity of the least damped mode}
For \(K\le18600\), Proposition~\ref{prop:fixed} confines zeros of
\(F_1\) with \(\Re f\le13\) to \(b<16,\ K<128\). For \(K\le1024\)
the same rectangle suffices for \(\Re f\le14\). To distinguish
the least damped mode from the others in this rectangle, we use
the determinant of Section~\ref{sec:det} with the normalization of
Lemma~\ref{lem:trans}. Define
\begin{equation}\label{eq:slow-variables}
 \mathcal F(\sigma,b,\xi,K)=-F_1(\sigma+\ii(K-\xi),b,K),\qquad
 \eta=\xi-(K+64)/3,\qquad Y=(\eta+\ii(\sigma-13))/92 .
\end{equation}
The minus sign corresponds to ordering the boundary conditions as
\(W,\zeta,TW\). For fixed \(b,K\), the dependence on \(\xi,\sigma\)
is through the single complex variable \(Y\). We prove uniqueness
by integrating a derivative along the segment joining two putative
zeros.

\begin{lemma}\label{lem:face}
For \(b\ge0,\ 0\le K\le128\), every zero of \(F_1\)
has \(\sigma=\Re f>12\). More precisely,
\[
 \sigma\le12.85\ \Longrightarrow\ 42<K<61,\ b<1,\qquad
 \sigma\le12.818\ \Longrightarrow\ b<.6 .
\]
For each \((b,K)\in\mathcal R=[0,.6]\times[42,61]\) and each
\(n=\pm1\), there is at most one root with \(\Re f\le13\).
Any such root is simple.
\end{lemma}
\begin{proof}
By Proposition~\ref{prop:fixed} we need only \(b\le16\).
Appendix~\ref{app:rank} uses a polynomial multiple \(H\) of
\(\mathcal F\) to obtain both implications in the strip
\(12\le\sigma\le14\) and exclude zeros on \(\sigma=12\).
At \(b=16\) there are no zeros in \(\Re f\le12\) by the first row of
Proposition~\ref{prop:fixed}. By Lemma~\ref{lem:count} this remains
true as \(b\) decreases to zero at fixed \(K\).

For \((b,K)\in\mathcal R\), the same calculation places every root
with \(\Re f\le13\) in \(-20\le\eta\le-6\)~and~gives
\[
 \Im H_Y<0\qquad (12\le\sigma\le13,\ -20\le\eta\le-6).
\]
Two zeros would give a vanishing divided difference of \(H\).
But that difference is the integral of \(H_Y\) along the segment
in this rectangle, parametrized on \([0,1]\), and has strictly
negative imaginary part. At a zero the derivative of \(H\) is a
multiple of the derivative of \(\mathcal F\), proving simplicity.
\end{proof}
\section{The first azimuthal mode at large scaled wavenumbers}\label{sec:walls}
By Proposition~\ref{prop:fixed}, it remains to exclude zeros of
\(F_1\) on \(\Re f=13\) for \(K>18600\). When \(m=1\), the leading power of \(W\) at the
axis is \(x^{1/2}\), so a boundary term need not vanish in the
fourth-order estimate of Appendix~\ref{sec:clamped-test}.
We return to \eqref{pair} and show that a nontrivial solution
of the other equations cannot satisfy \(W'(1)=0\).

The radial scale near the wall follows from
\(1-r^2=2(1-r)-(1-r)^2\). Across a layer of thickness \(\delta\)
the transport coefficient varies by about \(2K\delta\), while
radial diffusion is of order \(\delta^{-2}\). Balancing these
gives the Airy scale \(L^{-1}=(2K)^{-1/3}\). For \(M^2=1+b\),
define
\[
 \mu=M/L,\qquad f=\sigma+\ii K(1-\alpha),\qquad s=L(1-\alpha)/2 .
\]
Thus \(\mu\) compares the tangential wavenumber with the inverse
layer thickness. When \(0<\alpha<1\), the critical circle has
radius \(\sqrt\alpha\), and
\(s=L(1-\sqrt\alpha)(1+\sqrt\alpha)/2\) measures its distance
from the wall on this scale.

\subsection*{An estimate for the wall derivative}

As in Section~\ref{sec:axis}, we deform the contour so that the
transport term has positive real part \(K\Im(z^2)\) in the interior.
The derivative of the regular solution at the wall is unchanged
by analytic continuation. Each contour \(z=z(r)\) from 0 to 1
satisfies \(\Re z^2>0\) away from the axis. Thus \(p_z=m^2+bz^2\)
does not vanish there and the series \eqref{rec} give the
continuation of every regular solution.

A subscript \(z\) on a coefficient denotes evaluation at \(z\).
In particular, \(g_z=m^2/p_z,\ h_z=1-g_z\). Along the contour,
\(\partial_z=(z')^{-1}\partial_r\). We choose the branches of the
square roots of \(z,p_z\) that are positive on the real radius.
We use three contours. On the first, \(z^2=r^2(1+.18\ii(1-r^2))\)
is quadratic in \(r^2\). On the other two,
\(z=r(1+\ii\theta(1-r))\). We refer to \(\theta=.20\) and \(\theta=.35\)
as the shallow and steep contours, respectively, according to the
slope at the wall.
Let \(\mathcal L\) denote the operator given by the two left-hand
sides of \eqref{pair} on this contour. Here \(B^\dagger\) denotes
the analytic continuation of the differential expression on the
real radius. The inner product is linear in the first argument
and uses the measure \(|zz'|\dd r\).

For any regular \(V\) define
\[
 W=-B_D^{-1}V,\qquad \ell(V)=\partial_z W(1),\qquad
 \varpi=\sqrt{\frac{p_z}{M^2z}} .
\]
The inverse imposes only \(W(1)=0\). To evaluate \(\ell\), note that
\[
 B(\varpi Y)=\varpi(-\partial_z^2+V_s)Y,\qquad
 V_s=b+\frac{m^2-1/4+3h_z^2-2h_z}{z^2}.
\]
If \(F_B\) is the regular solution of
\((-\partial_z^2+V_s)F_B=0\), \(F_B(1)=1\), then the bilinear
Green identity in \(\dd z\) gives
\begin{equation}\label{eq:wall-functional}
 \ell(V)=\int_0^1 F_B(z)\varpi^{-1}V(z) z'(r)\dd r .
\end{equation}
Indeed for \(Y=W/\varpi\) we have
\(\partial_z(F_B\partial_zY-Y\partial_zF_B)=F_B V/\varpi\).
Both \(F_B,Y\) are \(O(z^{3/2})\) at the axis, with derivatives
\(O(z^{1/2})\), and \(Y(1)=0,\ \varpi(1)=1\).
The estimates in the appendices justify these identities on the
corresponding energy spaces.

Let \(\phi\) be the regular solution of \(A\phi=0\) with \(\phi(1)=1\).
The series in Section~\ref{sec:operator} gives
\(q_h=\partial_z\phi(1)>0\). Equivalently, \(\ell\) has kernel
\(G_B=M^2z\,\partial_z\phi/(q_hp_z)\) in measure \(z\dd z\).
Indeed \(B(z\,\partial_z\phi)=0\) by differentiation, giving
\(F_B=z\,\partial_z\phi/(q_h\varpi)\). Thus
\(g_z\varpi F_B=(m/M)^2G_B\).

\paragraph{Comparison with an approximate solution.}
If a clamped mode exists, subtracting a multiple of it from an
approximate solution changes neither the residual nor the wall
derivative. We choose the multiple so that the difference has zero
trace and hence satisfies a coercive estimate.

More precisely, suppose that every pair \(Z\) with both traces zero
satisfies
\begin{equation}\label{eq:wall-energy}
             \Re\langle\mathcal L Z,H Z\rangle\ge\|Z\|_E^2
\end{equation}
for an energy norm \(\|\cdot\|_E\) and a matrix \(H\), which may
have a complex diagonal entry. Any nonzero clamped mode must
have nonzero common trace. Indeed, zero trace implies \(U=V=0\)
by \eqref{eq:wall-energy}, whence \(W=\zeta=0\) and the regular
pressure vanishes. Given \(Z_a=(U_a,V_a)\) with \(U_a(1)=V_a(1)\),
subtracting a multiple of the mode gives a pair \(Z\) with zero
trace satisfying
\[
      \mathcal L Z=\mathcal L Z_a=:\mathcal R_a,\qquad
                   \ell(Z_2)=\ell(V_a).
\]
In forming \(\mathcal R_a\), the inverse \(B_D^{-1}\) acts on
\(V_a\) without projection onto \(\ker\ell\).

In energy coordinates let \(x\) represent the error, \(P\) the
residual paired against \(H\), and \((x,h)\) the wall derivative.
Then \(\|x\|^2\le\Re(P,x)\). On the shallow contour we apply
Cauchy--Schwarz directly. On the quadratic contour the functional
acts only on the second component. If the two residual components
have norms bounded by \(p_1,p_2\), Lemma~\ref{lem:obs} gives
\[
  |\ell(V_a)|\le\tfrac12\|h\|(\sqrt{p_1^2+p_2^2}+p_2).
\]
On the steep contour the second inequality in Lemma~\ref{lem:obs}
retains the phase of the wall derivative.
\subsection{Exclusion of clamped modes}
\begin{proposition}\label{prop:wall-low}
If \(M\ge11\) or \(K\ge18600\), then every zero of \(F_1\) satisfies
\(\Re f>13\).
\end{proposition}
\begin{proof}
For \(K\le18600\) the assertion follows from Proposition~\ref{prop:fixed},
since \(M\ge11\) implies \(b\ge120\). For each fixed \(b\), we can
therefore start at \(K=18600\) and apply Lemma~\ref{lem:count}.
It suffices to exclude zeros on \(\Re f=13\) for \(K>18600\).
At any such zero, Lemma~\ref{lem:speed} gives \(0<s<L/2\).

\paragraph{Parameter ranges.}
For \(K>18600\) define
\[
 B(L)=\begin{cases}10& L<80,\\8& L\ge80.\end{cases}
\]
First suppose \(\mu\ge.60\). Then \(M\ge.60(37200)^{1/3}>11\)
and Proposition~\ref{prop:pressure} applies. For \(\mu\le.60\)
and \(b\ge B(L)\), the transport estimate and Hardy's inequality
on the shallow contour of Appendix~\ref{app:mass} give the required
bound on the wall derivative.

For \(0\le b\le B(L)\) we use the three parameter boxes in
Section~\ref{calc:faces-wall13} on the quadratic contour and the
two estimates of Section~\ref{calc:lift23} on the steep contour.
The latter correspond to \(H=H_0-\ii\gamma r^2 E_{22}\) with
\(\gamma=0,.08\) in Lemma~\ref{lem:contour-forms}. In the last
row \(t=s/\lambda^2\), where \(\lambda\) is the Airy scale factor
of Section~\ref{calc:lift23}.
\[
\begin{array}{c|c|c}
 \text{range}&\text{smaller phase speeds}&\text{larger phase speeds}\\\hline
 18600\le K\le50000 &\multicolumn{2}{c}{\text{Box 1 for all phase speeds}}\\
 K\ge50000,\ L\le80 & s\le16:\ \text{Box 2}&s\ge16:\ \gamma=.08\\
 80\le L\le150 &s\le16:\ \text{Box 3}&s\ge16:\ \gamma=.08\\
 L\ge150&t\le9:\ \gamma=0&t\ge9:\ \gamma=.08
\end{array}
\]
Here \(L\ge(37200)^{1/3}>100/3\), and in the second row
\(L\ge(100000)^{1/3}>46.4\). At \(L=80\) the bound \(b\le8\)
in Box~3 agrees with \(B(80)=8\). Box~3 extends to \(L=150\),
where \(K=1687500\).

On the quadratic contour the wall derivative of a single trial
may vanish. In Section~\ref{calc:faces-wall13} we use two trials
and show that the sum of the squared moduli of their wall
derivatives exceeds the bound imposed by a clamped mode.

On the steep contour we use an Airy primitive as in Chen, Wei
and Zhang \cite[Sections~5.3.2, 6 and 9.6]{CWZpipe}. When the
critical circle is far from the wall on the Airy scale,
\(\gamma=.08\) gives a positive multiple of \(K(1-\alpha)\)
in the energy estimate. Near the wall we take \(\gamma=0\). Here the
estimate depends on cancellation between the pressure and boundary
terms, so we retain their relative phase (Section~\ref{calc:lift23}).
\end{proof}

\subsection{Conclusion of the localization argument}
\begin{proof}[Proof of Proposition~\ref{prop:where}]
For \(m=0\) the swirl bound and Proposition~\ref{th:axisnew}
give \(\Re f>14\). For \(m\ge2\), Theorem~\ref{thm:higher}
gives \(\Re f>13\). When \(K=R\sqrt b\) and \(R\le55\),
Proposition~\ref{prop:pressure} gives the stronger conclusion of
part~(2), with \(b=K=0\) covered by Section~\ref{sec:det}.

For \(m=1\) and \(K\ge18600\) we apply Proposition~\ref{prop:wall-low}.
For \(1024\le K\le18600\) the last row of Proposition~\ref{prop:fixed}
applies. When \(K\le1024\) its first two rows imply \(b<16,\ K<128\)
for every root with \(\Re f\le14\). This proves \eqref{eq:higher13}.
On the remaining rectangle Lemma~\ref{lem:face} gives the lower
bound in part~(3), the two sharper localization estimates and the
root count in part~(1).
\end{proof}
\label{lastmain}

\appendix
\section{Scalar estimates and bounds on the phase speed}\label{calc:scalar21}
We use the following bounds on the Dirichlet eigenvalues of the
disk. Throughout this appendix \(x=r^2\).
\[
 j_{m,1}^2>z_m,\qquad (z_0,\ldots,z_4)=(5,14.5,26.25,40.5,57),
 \qquad a_0<29/5,\quad a<14.8 .
\]
For the lower bounds it suffices to check \(\mathfrak j_m(z_m)>0\).
For \(m\ge1\), conjugation by \(\sqrt r\) gives
\(j_{m,1}^2\ge\pi^2+m^2-1/4\), and consecutive zeros are separated
by at least \(\pi\) by Sturm comparison. Thus each test point lies
below the second zero. For \(m=0\) we use \(J_0'=-J_1\).
Supplement~S1.1 gives the alternating sums and the Rayleigh
quotients for the two upper bounds.

\subsection{The meridional polynomial}\label{app:axis-sign}
We use the same positivity criterion here and in
Appendices~\ref{app:pressure}, \ref{sec:clamped-test} and~\ref{app:wide}.
At each point of an interval the value of a polynomial is a
convex combination of its B-spline coefficients. The weights depend only on the degree,
knots and point of evaluation (Supplement~S1.1). Applying this in
each variable gives common weights for all entries of a Hermitian
matrix and hence preserves lower bounds in the sense of forms.

For \(N\) in Section~\ref{sec:axis}, the coefficients of
\(P_{\rm ax}=1000N-(1-y)^2-\tfrac38 x^2y^2\) on the unit square
are positive except for four zeros (Supplement~S1.1). At these four
indices the corresponding coefficients of \(x^2\) vanish as well.
Thus for \(x>0\) some positive coefficient of \(P_{\rm ax}\) has
positive weight, proving the strict inequality used there.

\subsection{The phase identity and the speed bounds}\label{app:speed}
\begin{proof}[Proof of Lemma~\ref{lem:speed}]
We use the differential operators and variables \(W,Z\) in
\eqref{Zsystem}. Throughout \(m\ge1,\ b\ge0,\ K>0,\ \sigma\le14\).
Conjugation of \(B,S\) to \(\omega\) by \(\sqrt g\) gives
\(A+(3h^2-2h)/x\) and \(A+(2h-h^2)/x\), respectively.
Since \(p=m^2/(1-h)\),
\(p+3h^2-2h\ge1-h+4h^2\ge15/16\).
After multiplication by \(\sqrt r\) the angular coefficient is
therefore at least \(11/16\). The form dominates \(11/12\) of
the similarly transformed form for \(m=1,\ b=0\) plus \(1/12\)
of the Dirichlet integral on \((0,1)\). Thus \(B\) has spectral gap
above \((11\cdot14.5+\pi^2)/12>14\).
The gaps of \(C,S\) are at least \(a+b\). For \(m\ge2\) use
\(3h^2-2h\ge-1/3\) to obtain the respective lower bounds
\((11/12)26+b\) for \(B\) and \(26+b\) for \(C,S\).

Split $Z=Z_1+Z_2$ according to the two forces in \eqref{Zsystem},
with homogeneous Dirichlet conditions at the wall. Coercivity follows from the
gap of \(S\) and \(\sigma\le14\). These solutions are regular at
the axis. Indeed the forcing is \(r^m\) times an analytic function
of \(r^2\), so series substitution gives a particular solution
\(O(r^{m+2})\), and the singular homogeneous branch is excluded by
finite energy. The same argument applies to the adjoint problem below.
If \(W=0\), then \(Z=V=U=0\), which would give the zero field.
Testing the second equation against the clamped $W$ gives
\begin{equation}\label{phaseid}
 4\Im(gZ,BW)_\mu=K\int[(\alpha-x)E(W)-2g|W|^2]\,\dd\mu .
\end{equation}
Indeed both wall data of \(W\) vanish, so the fourth-order term
gives \(\|BW\|_\mu^2\). The cross term in
\(\Re(BW,(\alpha-x)W)_\mu\) is
\[
 -\int_0^1 xg\,\partial_r |W|^2\,\dd r
     =2\int g|W|^2\,\dd\mu .
\]
The term \(-4\ii KgW\) in \eqref{Zsystem} therefore leaves
the coefficient \(-2g\) in \eqref{phaseid}.
For \(\gamma>0\), take the imaginary part of the equation for
\(Z_2\) tested against \(Z_2\). Conjugating the pairing on the
right gives
\[
 \gamma\Im(gZ_2,BW)_\mu=-K\int(\alpha-x)|Z_2|^2\,\dd\mu .
\]
When \(\gamma=0\) the second forcing vanishes and we take \(Z_2=0\).

\emph{The velocity at the axis.}
Assume \(\sigma\le13\) or \(b\ge1\), and suppose \(\alpha=-\delta,\ \delta\ge0\). Set \(X=gZ_1,\ t=K(x+\delta),\ D=C-\sigma-\ii t\), so \(DX=\ii KgW\). Expand \(\int|rW'+W/2|^2\dd\mu\ge0\), integrating the cross term by parts. Then
\[
 \int x|W'|^2\dd\mu\ge\int(g-1/4)|W|^2\dd\mu,\qquad
 p+3g-1/4\ge 2\sqrt3\,m-1/4>16/5.
\]
Now \(\Im(gZ_2,BW)_\mu\ge0\), so \eqref{phaseid} bounds
\(4\Im(X,BW)_\mu\) above by \(-(16/5)K\|W\|_\mu^2\).

Using \(\Re(BX,DX)_\omega=K\Im(X,BW)_\mu\) and
\(\|DX\|_\nu^2=K^2\|W\|_\mu^2\) gives
\begin{equation}\label{eq:center-phase}
 (16/5)\|DX\|_\nu^2\le-4\Re(BX,DX)_\omega .
\end{equation}
Only the term in \(t\) can make the right side positive. Indeed
\(\Re(BX,CX)_\omega=\|AX\|_\omega^2-\|dX'\|_\omega^2\),
\(d^2\le b\) and
\[
 0\le\Re(BX,X)_\omega=(AX,X)_\omega-\int 2\gamma g^2|X|^2\dd\omega
 \le(AX,X)_\omega
\]
since \(2\gamma g^2\le1/(2x)\). As \(A\ge(a+b)I\), we obtain
\[
 \Re(BX,(C-\sigma)X)_\omega
 \ge (a-\max\{\sigma,0\})(AX,X)_\omega\ge0 .
\]
Normalize \(\|X\|_\nu=1\) and let \(z=\|rX\|_\nu^2\),
\(E_*=\int E(|X|)\dd\nu\). Then \((CX,X)_\nu=E_*+P_{\rm ph}\),
where \(P_{\rm ph}\) is the integral with respect to \(\nu\) of
\(|\Im(X'\bar X)/|X||^2\), defined to be zero where \(X=0\).
In addition to \(E_*\ge a+b\), we have \(E_*\ge 4/z+b\). The latter
follows by conjugating \(C\) and expanding
\(\|F'-F/r+2rF/z\|_\omega^2\ge0\) for \(F=|X|/\sqrt g\). Thus
\[
 z(E_*-\sigma)\ge\min\{4,4(a+b-\sigma)/a\}>.4>25/64\qquad\text{by }14.5<a<15.
\]
\[
 \begin{aligned}
 |\Im(BX,tX)_\omega|
 &\le K\!\int[2r(1-h^2)+\delta dg]|\Im(X'\bar X)|\dd\nu\\
 &\le K(2\sqrt z+\delta\sqrt b)\sqrt{P_{\rm ph}}
 < (8/5) K(z+\delta)(E_*+P_{\rm ph}-\sigma).
 \end{aligned}
\]
For the last step use \(2\sqrt{P_{\rm ph}(E_*-\sigma)}\le E_*+P_{\rm ph}-\sigma\)
and \(E_*-\sigma>b\). The strict bound also holds when \(P_{\rm ph}=0\).
Cauchy--Schwarz gives \(\|DX\|_\nu^2\ge(E_*+P_{\rm ph}-\sigma)^2+K^2(z+\delta)^2\),
contradicting \eqref{eq:center-phase}.

\emph{Phase speeds outside the range of the basic flow.}
For \(\sigma\le14\), let \(t=\operatorname{dist}(\xi,[0,K])>0\).
When \(\xi>K\), substituting \(W=r^m v\) in the gradient form
with weight \(1-x\) and integrating the cross term gives
\[
 \int(1-x)E(W)\dd\mu\ge\int [2m+(1-x)(b+2m\gamma g)]|W|^2\dd\mu\ge 2\int g|W|^2\dd\mu .
\]
When \(\xi<0\), reverse the imaginary part and discard the favorable
terms \(xE(W)\) and \(2g|W|^2\). In either case the sign of the
\(Z_2\) contribution to \eqref{phaseid} gives, with
\(D_B(y)=\int E(y)\dd\mu\),
\[
 tD_B(W)\le 4|\Im(gZ_1,BW)_\mu|
       \le4\sqrt{D_B(W)D_B(gZ_1)}.
\]
For \(B_0=B-p/x\), product differentiation gives
\(D_B(gY)=\int[g^2E(Y)+g(B_0g)|Y|^2]\dd\mu\).
Since \(B_0g=4\gamma g^2(1-3h)\), \(D_B(gY)\le(SY,Y)_\mu\).

Let \(A_*=(SZ_1,Z_1)_\mu/\|Z_1\|_\mu^2>14\).
Pair its equation with \(Z_1\) and square the modulus. This gives
\[
 K^2\|W\|_\mu^2
 \ge [(A_*-14)^2+t^2]\|Z_1\|_\mu^2
 \ge 2(\sqrt{196+t^2}-14)(SZ_1,Z_1)_\mu .
\]
Indeed the last difference is a square. Since \(D_B(W)>14\|W\|_\mu^2\),
we get \(14t^4<8K^2(14+\sqrt{196+t^2})<16K^2(14+t/2)\).
In particular \(t<27\) if \(K\le128\), since
\(14t^4/(14+t/2)\) increases and exceeds \(16(128)^2\) at 27.

\emph{Strict inequality at the wall.}
Return to \(\sigma\le13\).
Suppose \(\alpha\ge1\). Let \(w=1-x,\ c=\alpha-1,\ t=w+c\),~and define
\[
 y=W/t,\qquad (S+\bar Q)\Lambda=gBy,\qquad \Lambda(1)=0 .
\]
The adjoint problem is coercive. Both functions are regular and vanish at the wall.
Indeed at \(c=0\) clamping gives \(W=O((1-r)^2)\) at the wall,
where \(t\) has a simple zero. For \(c>0\) we also have \(y'(1)=0\). Let
\[
 N_t(v)=\int t|v|^2\dd\mu,\quad J_t(v)=H_t(v)-13N_t(v),\quad
 H_t(v)=\Re(Bv,tv)_\mu
 =\int[tE(v)+2g|v|^2]\dd\mu .
\]
The product rule \(B(ty)=tBy+4(T+g)y\) gives
\[
 (S+Q)(Z-y)=\gamma tgBy-(C-\sigma)y,\qquad
 (tBW-4gW,y)_\mu=\int t^2E(y)\dd\mu .
\]
Test the second equation of \eqref{Zsystem} against \(y\).
The shear term drops out in real part. Move one \(B\) onto
\(y\) and use the equation for \(Z-y\) against \(\Lambda\). Then
\[
 0=N_t(By)-\sigma H_t(y)-4\gamma\Re(gBy,t\Lambda)_\mu
 +4\Re[(Ty,By)_\mu+((C-\sigma)y,\Lambda)_\mu]
 +4g(1)|y'(1)|^2 .
\]
The boundary term is \(g(1)BW(1)\overline{y'(1)}\), since \(Z(1)=0\).
It vanishes for \(c>0\), and \(BW(1)=4y'(1)\) for \(c=0\).
Also \(gp=m^2\), so integration by parts gives
\[
 \Re(Ty,By)_\mu=\int h|y'|^2\dd\mu-\tfrac12 g(1)|y'(1)|^2 .
\]
Thus the net boundary term is \(2g(1)|y'(1)|^2\ge0\). Let
\(A_0=\Re(gBy,t\Lambda)_\mu\). Use \(C=B-4\gamma gT\) to complete
a square in \(y'\), then replace \(\sigma\) by \(13\) with \(A_0\)
fixed. This lowers the expression and gives
\begin{equation}\label{eq:speedwall}
 \begin{aligned}
 0\ge{}&N_t(By)-4\gamma A_0-13H_t(y)
             +4\int h|y'-2\Lambda/r|^2\dd\mu\\
 &+4\int\left[|\Lambda'|^2+
       \left(\frac{p-2hg}{x}-13\right)|\Lambda|^2\right]\dd\omega
          -52\Re(y,\Lambda)_\mu .
 \end{aligned}
\end{equation}
For \(m=1\) and large \(K\) we will estimate \(A_0\) directly.
For \(m\ge2\) or \(m=1,\ b\ge13\), take \(D=13\) or \(D=0\),
respectively. The disk bounds give \(D\|\Lambda\|_\omega^2\)
as a lower bound for the integral against \(\dd\omega\) in
\eqref{eq:speedwall}. Testing the adjoint equation against \(t\Lambda\)
and subtracting \(N_t(By-4\gamma g\Lambda-13y)\) gives
\[
 0\ge13J_t(y)+4\gamma J_t(\Lambda)+4D\|\Lambda\|_\omega^2
       -52\int (1+2\gamma tg)|y\Lambda|\dd\mu .
\]
Supplement~S1.2 proves this reduction and gives a positive weight
\(H_*\) with \(J_t(u)\ge\int H_*|u|^2\dd\mu\) and
\(H_*(D/g+\gamma H_*)>13(1+2\gamma tg)^2\).
The resulting quadratic form in \(|y|,|\Lambda|\) is therefore
positive definite, contradicting \(y\ne0\).
For \(m=1,\ 0\le b\le13\) the lemma requires this strict wall
bound only for \(K\ge18600\). Section~\ref{calc:faces-wall-speed}
proves it directly from \eqref{eq:speedwall}.

\end{proof}
\subsection{The phase speed at the wall for the first azimuthal mode}\label{calc:faces-wall-speed}
\begin{proof}[Completion of the proof of Lemma~\ref{lem:speed}]
For \(m=1,\ 0\le b\le13,\ K\ge18600,\ \sigma\le13\), suppose \(\alpha\ge1\).
Use \(w=1-r^2,\ t=w+\alpha-1\) and \(X_0^2=N_t(By)\) in
\eqref{eq:speedwall}. The lower bound on \(K\) allows us to estimate
the adjoint solution in terms of \(X_0\). We need two weighted estimates,
\[
 X_0^2\ge13.8H_t(y),\qquad H_t(y)\ge2(1+\nu)\|y\|_\mu^2,
 \qquad \nu=29/30 .
\]
Supplement~S1.3 proves both by conjugation with \(\sqrt g\)
and comparison with positive functions.

Since \(y\ne0\) and \(B\) has a positive Dirichlet gap,
\(gBy\ne0\). Let \(U=\|\Lambda\|_\mu>0\),
\(s=\sqrt{(S\Lambda,\Lambda)_\mu}/U,\ d=(s+1)/2\).
Then \(V=\sqrt{rg}\Lambda\) satisfies \(\|V'\|_2\le s U\).
Expanding \(\|V'+V/(1-r)-s V\|_2^2\ge0\)
gives \(\int|V|^2/(1-r)\dd r\le s U^2\).
Since \(2/w=(1-r)^{-1}+(1+r)^{-1}\),
\(\|\Lambda/\sqrt t\|_\mu^2\le dU^2\).
Thus \(z=K N_t(\Lambda)/U^2\ge K/d\).

Pair the adjoint equation with \(\Lambda\) as in the proof of
the quartic bound. Then
\[
 dX_0^2\ge[(s^2-13)^2+z^2]U^2
          \ge(12d^4+.96z^2)U^2.
\]
Since \(z\ge K/d\), the arithmetic--geometric mean bounds in
Supplement~S1.3 give \(U\le.00283X_0\) and
\(\sqrt{N_t(\Lambda)}\le.0007X_0\). Also
\(\|y\|_\mu<.136 X_0\) and \(A_0\le X_0\sqrt{N_t(\Lambda)}\).
Discard the two nonnegative integrals in \eqref{eq:speedwall}
and divide by \(X_0^2>0\) to obtain the contradiction
\[
 0\ge1-13/13.8-52(.136)(.00283)-4(13)(.0007)>0 .
\]
\end{proof}
\section{Pressure estimates and finite-rank multipliers}\label{app:pressure}
Proposition~\ref{prop:pressure} follows from bounds on the first two
Dirichlet eigenvalues, a spectral moment and the area of the
parallelogram spanned by \(e,Ge\). For \(m=1\) and small \(b\),
Proposition~\ref{prop:fixed} requires more information about the
inverse. We compute a finite section in a Jacobi basis and estimate
its coupling to the remaining radial modes. The estimate depends
on the separation between the support of the multiplier and the
first omitted mode.

\subsection{Estimates for the real and imaginary parts}\label{calc:outer-low13}
We prove Proposition~\ref{prop:pressure}. We use the notation
\(G,N,\phi,q=q_h,H,e,E,X,Y,Z\) of \eqref{eq:projected}--\eqref{rankform},
with \(\beta=b\)
and \(P=m^2+\beta\). Set \(\mathcal W=G-E\). Then
\(\|w_0\|^2=(\mathcal WX,X)\) and \(G^{1/2}w_0=\mathcal WX\).
Let \(L,L_2\) be lower bounds for the first two Dirichlet eigenvalues.
Then \(0\le\mathcal W\le W_c^{-1} I\) for any positive lower bound \(W_c\) on
\(\max(L,j_{m+1,1}^2+m\beta/(m+1))\).

Indeed, given \(X\), let \(v_0=G^{1/2}X\) and let \(w_0\) be its
orthogonal projection onto \(\phi^\perp\) in \(L^2(r\,\dd r)\).
Then \(\mathcal W\le G\) and Green's formula gives
\[
 \|X\|^2=\int_0^1\big[|w_0'|^2+(m^2/r^2+\beta)|w_0|^2\big]r\dd r
          -q|w_0(1)|^2 .
\]
The Robin form on the right has ground state \(\phi\) with eigenvalue
zero. Indeed, factoring out \(\phi\) reduces the form to the integral
of \(\phi^2|(w_0/\phi)'|^2\) against \(r\,\dd r\). The identity holds
first for regular functions, and the lower bound extends by density
in the form domain. Since \((w_0,\phi)=0\), the second Robin eigenvalue
gives a lower bound for the Rayleigh quotient. This eigenvalue is
\(\beta+z^2\), where \(zJ_m'(z)=qJ_m(z)\) and \(z=j_{m+1,1}\) at \(q=m\).
The root remains positive by simplicity and continuity, since
\(zJ_m'(z)/J_m(z)<m\) near zero.
Differentiation gives \(\partial_q z^2=-2z^2/(z^2+q^2-m^2)\ge-2\).
The positive series for \(\phi\) implies that \(r\phi'(r)/\phi(r)\)
increases from \(m\) to \(q\). Hence \(r^q\le\phi\le r^m\), and
Green's formula gives
\[
 \frac1{2(q+1)}\le \partial_\beta q=H\le\frac1{2(m+1)},
 \qquad \sqrt{P+2m+1}-1\le q\le m+\frac{\beta}{2m+2}.
\]
Integrating the bound on \(\partial_q z^2\) from \(q=m\) gives
\(\beta+z^2\ge j_{m+1,1}^2+m\beta/(m+1)\), as claimed.

Suppose \(0\le s<L,\ \Re f\le s,\ \eta=1-s/L,\ \eta q>1/2\).
We may normalize \(\|X\|=1\), since \(X=0\) would force \(w_0,W\)
and the pressure to vanish, and hence \(\zeta=0\) by radial momentum.
Multiplying the axial estimate by \(\eta\) yields
\(\|2\eta Y-Z\|\le\|Z\|\). Substituting in the other estimate
and using \eqref{rankform}, with \(r_h=\beta/q\), gives
\[
\eta(1-s(\mathcal WX,X))\le
 \|Z\|+(2\eta+1)r_h(EX,X)
 +4K\big\{[\eta P/q+(P/q-q-1)/2]|J_1|+\beta |J_2|\big\}.
\]
The bracket is positive since \(P/q\ge q\) and \(\eta q>1/2\). Define
\(a_j=(G^j\phi,\phi)/H,\ \delta^2=a_1a_3-a_2^2\).
For \(T\ge\|G^{1/2}(I-2\beta N)G^{1/2}\|\) we have
\[
 \|Z\|\le2KT\|\mathcal WX\|+r_h\sqrt{a_1(EX,X)}
 \le KT[W_c^{-1}+(\mathcal WX,X)]+\tfrac12r_h[a_1+(EX,X)] .
\]
Here \(G^{1/2}w_0=\mathcal W X\), and the last step uses
\(\mathcal W^2\le\mathcal W/W_c\).

After multiplication by a constant phase, the real and imaginary
parts of \(X\) are orthogonal with norms \(v\ge z\ge0,\ v^2+z^2=1\).
The largest eigenvalue of \(G\) is at most \(1/L\), and the trace
of its compression to any two-dimensional subspace is at most
\(1/L+1/L_2\). Weighting these bounds by \(v^2-z^2\) and \(z^2\),
respectively, gives \((GX,X)\le v^2/L+z^2/L_2\).
Similarly, the two largest eigenvalues of \(\mathcal W\) are bounded
above by \(W_c^{-1}\) and \(L_2^{-1}\), respectively, the latter
since \(\mathcal W\le G\). Thus
\((\mathcal WX,X)\le v^2/W_c+z^2/L_2\).
When \(z=0\) only the first eigenvalue is needed.
Moreover, \((EX,X)\le a_1v^2\) and
\[
 |J_1|\le\delta vz,\qquad |J_2|\le(L^{-1}+L_2^{-1})\delta vz.
\]
Indeed \(J_i=\Re(\ii\overline{(X,e)}(X,G^ie))\).
The area spanned by \(e,Ge\) is \(\delta\). In a real eigenbasis
of \(G\), passing to \(e,G^2e\) multiplies each two-row minor by the
sum of the two eigenvalues associated with that minor.

\subsection{Bounds on the spectral moments}\label{calc:local-mass}
Both \(a_1=\|e\|^2\) and the area \(\delta\) decrease as \(\beta\)
increases. Let \(\ell=m+1\). Direct integration at \(\beta=0\) using
\(G(r^{m+2j})=r^m(1-r^{2j+2})/[4(j+1)(\ell+j)]\) gives
\[
 a_1(0)^{-1}=4\ell(\ell+1),\qquad
 \delta(0)^{-1}=16\ell(\ell+1)(\ell+2)\sqrt{(\ell+1)(\ell+3)} .
\]
Differentiating in \(\beta\), using \(\phi_\beta=-G\phi\), gives
\(a_j'=-(j+2)a_{j+1}+2a_1a_j\), hence \((1/a_1)'\ge1\).
Let \(d=1/\delta\). Positivity of the Gram matrix of
\(\phi,G\phi,G^2\phi\) gives
\[
 \frac{a_1a_4-a_2a_3}{\delta^2}
 \ge \frac{a_2}{a_1}+\frac{\delta^2}{a_1(a_2-a_1^2)}
 \ge a_1+\frac{2\delta}{a_1},
 \qquad
 d'\ge \tfrac12 a_1d+5/a_1 .
\]
Indeed the first bound is the determinant inequality for the Gram
matrix after multiplication by \(a_1/[(a_2-a_1^2)\delta^2]\). For the last use
\((\delta^2)'=4a_1\delta^2-5(a_1a_4-a_2a_3)\).
Both \(a_2-a_1^2\) and \(\delta^2\) are strictly positive. Equality
in either Cauchy--Schwarz inequality would make \(\phi\) a Dirichlet
eigenfunction, since \(G\) is injective, contradicting \(\phi(1)=1\).

Combining the estimates of Section~\ref{calc:outer-low13} gives
\[
 c\le ((p\mathcal W+hE)X,X)+2Z_0vz,
\]
where \(c\) is a lower bound on \(\eta-KT/W_c-r_h a_1/2\), and
\(p,h,Z_0\) are upper bounds on
\[
 s\eta+KT,\qquad (2\eta+3/2)r_h,\qquad
 2K\delta\big[\eta P/q+(P/q-q-1)/2+\beta(1/L+1/L_2)\big],
\]
respectively. Let \(A\le1/a_1\) be positive. If \(p\ge h\),
then \(p\mathcal W+hE=(p-h)\mathcal W+hG\). Otherwise we use
\(p\mathcal W+hE=pG+(h-p)E\). Bounding \(2vz\) by
\(\tau v^2+z^2/\tau\) gives a contradiction if, for some \(\tau>0\),
\begin{equation}\label{eq:moment-signs}
 c>\max\left\{\frac{p-h}{W_c}+\frac hL+\tau Z_0,\;
 \frac pL+\frac{h-p}A+\tau Z_0,\;
 \frac p{L_2}+Z_0/\tau\right\}.
\end{equation}
Indeed the first two entries bound the coefficient of \(v^2\)
in the two cases, and the last bounds that of \(z^2\).
For each row of Proposition~\ref{prop:pressure}, Supplement~S2.1 uses
the differential inequalities above to obtain these bounds with
\(L>s,\ \eta q>1/2\). Each comparison in \eqref{eq:moment-signs}
then reduces to positivity of the coefficients of a polynomial
in one nonnegative variable.

\subsection{Finite sections for the first azimuthal mode}\label{calc:fixed}
We now exclude zeros on the vertical lines used in
Proposition~\ref{prop:fixed}. Throughout this and the next subsection
\(m=1\). Here \(n\) is the number of radial basis functions in
each component on which the multiplier is supported, and \(N\)
is the number retained in the finite section.

\paragraph{Jacobi coordinates.}
The factor \(r(1-x)\) ensures regularity at the axis and zero
trace at the wall. The Jacobi recurrence gives a tridiagonal matrix
for multiplication by \(x=r^2\), so only a few entries couple the
finite section to its orthogonal complement.
Set \(p_i=P_i^{(1,1)}(2x-1)/(i+1)\),
\(\varphi_i=r(1-x)p_i\) and \(\Lambda_i=4(i+1)(i+2)\).
The Jacobi equation gives \((A-b)\varphi_i=\Lambda_i r p_i\).
Integration by parts gives orthogonality in \(E\) with squared
norms \(d_i=2/(2i+3)\). For completeness, a function orthogonal
in \(E\) to every \(\varphi_i\) is orthogonal in \(L^2(r\,\dd r)\)
to \(r\) times every polynomial in \(x\), and hence vanishes.
Let \(X\) denote multiplication by \(x\) in the \(p_i\) basis. Then
\(e=\varphi_0/8,\ G=\Lambda^{-1}(I-X),\ G_x=G-G\Lambda G\).
The three-term recurrence for \(X\) is given in Supplement~S2.2.
Let \(P_i\) denote the orthogonal projection onto indices below
\(i\) and \(Q_i=I-P_i\). We compress \(G,G_x\) separately to
\(P_NE\) before evaluating the remaining operators. In particular,
the product defining \(G_x\) includes the intermediate index \(N\).
Omitting this index changes the last diagonal entry of the compression.
The formulas of Section~\ref{sec:mult} determine the harmonic terms
in either space. Supplement~S2.2 gives their coordinate representations.

\paragraph{The two multipliers.}
Let \(I_n\) map Euclidean coefficient vectors to \(E^2\) using
the first \(n\) Jacobi coordinates of each component. We solve the
Dirichlet problem on this subspace to construct the test functions.
With \(R_{b,n}=(I+bP_nGP_n)^{-1}\) on \(P_nE\) acting on both
components, define
\[
 Z=(R_{b,n}I_n)Z_0(R_{b,n}I_n)^*,\quad W=\operatorname{diag}(.7,1.3),
 \quad \mathcal H=\operatorname{sym}[(W+MZ)\mathsf F].
\]
Here \(Z_0\) is one of two fixed Hermitian matrices with Gaussian
integer entries specified in Supplement~S2.2. Let \(\mathcal H_N\)
denote the form obtained by the separate compressions of \(G,G_x\)
above.

\begin{auxlemma}[Uniform positivity of the finite sections]
For each choice of multiplier and parameters below, \(\mathcal H_N>.02 I\)
on \((P_NE)^2\), with \(K_-(b)\) as in Section~\ref{sec:mult}.
\[
 \begin{array}{c|c|c|c|c}
  Z_0 & (n,N)& b&s&K\\\hline
  \mathrm C &(7,14)&[0,120]&14.8 &[K_-(b),1536]\\
  \mathrm R &(17,22)&[0,120]&13 &[1536,18600]\\
  \mathrm R &(17,24)&[1464/13,408]&13 &[1536,18600]
 \end{array}
\]
\end{auxlemma}
\begin{proof}
For fixed \(b\), \(\mathcal H_N\) depends affinely on \(K\).
We may therefore restrict \(K\) to either endpoint of its interval,
including the variable endpoint \(K_-(b)\) in the first row.
To estimate the interpolation error in \(b\), we use the map
\(b=p(1+z)/(1-z)-8\) from \([-\rho,\rho]\) onto each interval of
\(b\). The choices of \(p,\rho\) in Supplement~S2.2 ensure that
\(K_-(b)\) is quadratic in \(z\) for the first row. Moreover,
\(\Re b\ge-8\) for \(|z|\le1,\ z\ne1\), so the Dirichlet inverses
are uniformly bounded there.
Clearing denominators gives the analytic matrix function
\[
 \mathcal P(z)=(1-z)^2 q_h H^2(\mathcal H_N-.02I).
\]
Here \(H,q_h\) are formed in the finite section, with the
pairings continued bilinearly. On the real segment \(q_h\ge1\)
and \(H>0\) by the identities in Section~\ref{sec:mult}.
Supplement~S2.2 proves analyticity at \(z=1\) as well and bounds
the interpolation error on \([-\rho,\rho]\) by \(10^{-5}\)
in operator norm, using Cauchy's formula on the unit circle.
The interpolation degree is 40 on the first two rows and 28
on the third. Each Bernstein coefficient of
the interpolant exceeds \(10^{-5}I\) in the energy inner product
(Supplement~S2.5). Taking convex combinations and subtracting the
error gives \(\mathcal P>0\) on the interval. The scalar factor
is positive there.
\end{proof}

\subsection{Estimates on the orthogonal complement}\label{calc:link}
Discretization can introduce spurious eigenvalues. For instance,
Colbrook and Townsend \cite{CT} found a spurious branch in the
spatial Orr--Sommerfeld problem for plane Poiseuille flow.
To deduce positivity of the full quadratic form from that of
its finite section, we estimate the form on the omitted modes
and their coupling to the retained modes.

Let \(b_+,K_+\) be the upper endpoints in each row of the lemma.
We use hats for operators formed after replacing \(G,G_x\) by
their block diagonal parts relative to \(P_N,Q_N\), and set
\(\Delta T=T-\widehat T\). In particular,
\(\widehat R_b=(I+b\widehat G)^{-1}\). Radial projections act
on both components. Since \(e\in P_1E\), all vectors obtained
from \(e\) by the modified operators belong to \(P_NE\). Thus
\(\widehat{\mathcal H}\) restricts to \(\mathcal H_N\) on
\((P_NE)^2\). Applying the projection identity of
Section~\ref{sec:mult} with \(J=\iota|_{P_NE}\) gives
\(0\le\widehat P_b\le\widehat G\). On \(Q_NE\) we have
\(\widehat D=\widehat G,\ \widehat D_x=\widehat G_x\).

\paragraph{Decay of the off-diagonal blocks.}
A bound on the full operator norm of the perturbation is too
large after multiplication by \(\|Z\|\). Instead we exploit the distance
between the support of \(Z\) and the first omitted mode. In
orthonormal energy coordinates \(G\) is tridiagonal with
\(b_+|G_{j,j-1}|\le\ell_j=b_+/[4(2j+1)(2j+2)]\) (Supplement~S2.3).
Let \(y=b/b_+\). For \(1\le p\le3\) and \(j>r\),
\[
 \|Q_j R_b^pP_r\|\le
 L_p(r,j):=\binom{j-r+p-1}{p-1}y^{j-r}
 \prod_{i=r+1}^j\ell_i,\qquad
 \Delta R_b^p=-b\sum_{i=1}^p R_b^i\Delta G\,\widehat R_b^{p+1-i}.
\]
Indeed, we project \((I+bG)R_b^p=R_b^{p-1}\) onto \(Q_j E\).
The inverse of the compression of \(I+bG\) has norm at most one.
Only the \((j,j-1)\) entry of \(G\) couples the two subspaces. Thus for
\(a_{p,j}=\|Q_jR_b^pP_r\|\)~one has
\[
 a_{p,j}\le a_{p-1,j}+y\ell_j a_{p,j-1}\quad(j>r,\ p>0),
 \qquad a_{0,j}=0,\quad a_{p,r}\le1 .
\]
Pascal's identity gives the bound, also for \(\widehat R_b\)
since one off-diagonal coupling vanishes. The identity for
\(\Delta R_b^p\) follows by telescoping.

Since \(\Delta G=Q_{N-1}\Delta G Q_{N-1}\), each term of
\(\Delta R_b^pP_n\) contains a factor
\(Q_{N-1}\widehat R_b^{p+1-i}P_n\). Its bound involves the product
of \(N-1-n\ge4\) factors \(\ell_i\). The estimates for terms
involving \(e\in P_1E\) start even earlier, at \(i=2\).
For the pressure term \(C_{\rm p}=(I-bG)(GR_b)^2\) use
\(b^2C_{\rm p}=3I-5R_b+2R_b^2-bG\). The factors of \(y\)
above allow division by \(b^2\) uniformly down to \(b=0\)
(Supplement~S2.3).

\paragraph{The Schur complement.}
The identity
\[
 MZ\mathsf F-\widehat M Z\widehat{\mathsf F}
  =(\Delta M)P_n ZP_n\mathsf F+\widehat M P_n ZP_n\Delta\mathsf F
\]
allows us to use the preceding estimates on both terms.
In \(W\mathsf F\) the diagonal terms involving \(\ii K G_x\)
and \(\ii K C_{\rm p}\) are skew-Hermitian. After symmetrization
the term linear in \(\Delta G\) from \(T-sM\) is
\(T_1=(bH_w-sW)\otimes\Delta G\), where
\(H_w=\left(\begin{smallmatrix}.7&-.35\\-.35&1.3\end{smallmatrix}\right)\).
Since \(T_1\) is purely off-diagonal relative to \(P_N,Q_N\),
it enters the Schur complement only through a quadratic estimate.

Sections S2.3 and S2.4 give a lower bound \(g\) for
\(\widehat{\mathcal H}\) on \((Q_NE)^2\) and the estimates
\(\|T_1\|\le f,\ \|\Delta\mathcal H-T_1\|\le d\).
If the two projections of a vector have norms \(a_-,a_+\),
respectively, the lemma therefore bounds its quadratic form below by
\[
 (.02-d)a_-^2-2fa_-a_++(g-d)a_+^2 .
\]
In all three rows the bounds in Supplement~S2.4 satisfy
\[
 g>d,\qquad .02-d-\frac{f^2}{g-d}>.005 .
\]
Completing the square in \(a_+\) proves strict positivity
of \(\mathcal H\) on the full energy space. By Section~\ref{sec:mult}
this excludes zeros on the lines used in Proposition~\ref{prop:fixed}.
\section{A fourth-order estimate for higher azimuthal modes}
\label{sec:clamped-test}
\begin{proposition}\label{thm:all-higher-clamped}
For $m\ge2$ and $b\ge0$, the clamped problem has no nontrivial regular
solution on $\Re f=13$ when $K\ge440$. For $m=2$ and $b\le16$ the
same conclusion holds for $K\ge135$.
\end{proposition}
The restriction on \(m\) arises from integrability at the axis.
After two integrations by parts, each product in the weighted form is
\(O(x^{m+\beta-1})\) there. This is integrable against
\(\dd x/x\) for \(m\ge2\) and our choice \(\beta=-1/4\),
whereas this estimate does not imply integrability for \(m=1\).
At the wall, both boundary conditions are needed to cancel
the boundary terms.

Let $s=\Re f$ and $f=s+\ii K(1-\alpha)$. For $m\ge2$ and
$s\le13$, Lemma~\ref{lem:speed} gives $0<\alpha<1$.
Let $\gamma=b/m^2$. We parametrize the contour in the squared
radial variable using
\[
 \begin{gathered}
  w=1-x,\quad t=\log(x/w),\quad F=w+ex,\quad X=ex/F,\quad
  \chi=X(1-X),\quad Q_0=X(1-X)^2/4,\\
  y=\frac{\gamma x}{1+\gamma x},\quad M=\frac{(m^2+bx)w^2}4 .
 \end{gathered}
\]
Here \(e\) is the complex parameter in the table below, \(g,h\)
are evaluated at \(X\), and dots denote \(t\)-derivatives. Thus
\(\dot x=xw,\ \dot X=\chi,\ \dot y=y(1-y)w,\ \dot M=(yw-2x)M\).
In the regular series of Section~\ref{sec:det} take \(r=\sqrt X\)
with the branch positive at the wall. The series continue along the
curve since \(\Re X>0\) and \(m^2+bX\ne0\) off the axis.
Define
\[
 H=\alpha w+(1-\alpha)x,\quad
 z=\frac{(1-\alpha)x}{H},\quad
 d=\frac{1-z-e z}{F},\quad j=x(1-z)+w z
\]
so that $\alpha-X=Hd$,
$\dot z=z(1-z)$, $\dot H/H=z-x$ and $Hj=xw$.
All three coordinates $x,z,y$ belong to $[0,1]$.

Let \(u=4\chi gZ\), \(D=Q_0B\) and \(E=\chi Q_0 C\chi^{-1}\),
with the operators in \eqref{Zsystem} continued to the contour.
By \(C(gZ)=gSZ\) and \(\gamma g^2\chi=hg(1-X)\), the equations
with \(Q=-s+\ii KHd\) become
\begin{align*}
 D(Q_0^{-1}DW-u/\chi)+Q DW-4\ii K g Q_0 W&=0,\\
 E u+Q Q_0 u-4\ii K g\chi Q_0 W-4h g(1-X)DW&=0 .
\end{align*}
Supplement~S3.1 gives the expressions for \(D,E\) in \(t\).
At the wall $W,u$ and all their $t$ derivatives are $O(w^2)$,
while at the axis they are respectively $O(x^{m/2})$ and
$O(x^{m/2+1})$.

\paragraph{Two quadratic forms.}
Let $\rho=x^\beta w^{-1}H^{-\eta}$, where $\beta,\eta$ will be
specified below. Here $r$ denotes its logarithmic derivative
$r=\dot\rho/\rho=\beta w+x+\eta(x-z)$.
We multiply the two equations by
$\rho p\bar W$ and $\rho(q\bar u+c\bar W)/Q_0$, respectively,
where $p,q,c$ are polynomials in $x,z$.
Let \(Y=\dot W,\ J=\ddot W,\ v=\dot u\) and
\(C_0=xw^2/Q_0=4F^3/e,\ r_0=r+3x-1\).
In the fourth-order term apply the bilinear transpose of \(D\)
to \(\rho p\bar W\) by two integrations by parts. Integrate the
terms in \(\ddot u\) and \(\ii K\ddot W\) once. Separating the
constant and linear parts in \(K\) and taking real parts gives
\begin{equation}\label{eq:clamped-forms}
 0=\int_{\mathbb R}\frac{\rho}{xw^2}
            \left(\mathfrak D+K H xw^2\,\mathfrak S\right)dt ,
\end{equation}
where \(\mathfrak D\) is a Hermitian form in \(W,Y,J,u,v\)
and \(\mathfrak S\) one in \(W,Y,u\). Supplement~S3.1 gives
their expansions. All boundary terms vanish for \(m\ge2\),
\(\beta\ge-1/4\) and \(0<\alpha<1\).
For example, at the wall \(Q_0^{-1}DW-u/\chi\) and its first
\(t\)-derivative are bounded, while \(\rho p\bar W\) and its
derivative are \(O(w)\). The weight \(\rho/(xw^2)\) is \(O(w^{-3})\)
there, so products of two field derivatives, including derivatives
of order zero, contribute \(O(w)\) after weighting. At the axis
the corresponding products are \(O(x^{m+\beta-1})\) or smaller.
These bounds also give absolute integrability in \(dt\).

We can improve the pointwise bounds on the two forms by adding
terms whose weighted integrals vanish. The weights of
\(\mathfrak S\) and \(\mathfrak D\) have logarithmic derivatives
\(r+z-x\) and \(r_0\), respectively. Hence we may add
\((\partial_t+r+z-x)(G|W|^2)\) to \(\mathfrak S\) and
\((\partial_t+r_0)\mathcal Q(W,Y,u)\) to \(\mathfrak D\),
where \(G\) is real and \(\mathcal Q\) is the Hermitian form
specified in Supplement~S3.1. The endpoint estimates justify
both integrations. We retain the notation for the modified forms.
The second total derivative cancels the terms containing $M\bar W J$
in real part, so in the expansion at $M=M_0+\Delta$, $\Delta\ge0$,
we have
\[
 \mathfrak S = \mathfrak S_0(W,Y,u)+\Delta\mathfrak S_1|W|^2,\qquad
 \mathfrak D = \mathfrak D_0(W,Y,J,u,v)+\Delta\mathfrak D_1(W,Y,u)
 +\Delta^2\mathfrak D_2|W|^2 .
\]
All derivatives, in particular \(\dot M=(yw-2x)M\), precede the
substitution \(M=M_0+\Delta\). For \(K\ge K_0\) it suffices to
test the coefficients of \(\mathfrak S\) and
\(\mathfrak D+K_0 Hxw^2\mathfrak S\) in \(\Delta\). These are Hermitian
forms of orders \(3,1\) and \(5,3,1\), respectively.

\subsection*{Two parameter ranges}

\begin{proof}[Proof of Proposition~\ref{thm:all-higher-clamped}]
Set $s=13$, $\eta=9/20$ and $\beta=-1/4$ throughout.
For \(K_0=440\) a common lower bound for \(M\) is
\[
 M_A=w^2\left(1+4x-\frac{16}5x^2\right)
     =w^2\left(\frac94-\frac{(8x-5)^2}{20}\right).
\]
We use the following two tests.
\[
\begin{array}{c|l|r|c|l}
 &\text{parameters}&K_0&e&M_0\\\hline
 \mathrm A&m\ge3\text{ or }(m=2,\ b\ge16)
       &440&1+2\ii/5&M_A\\
 \mathrm B&m=2,\ 0\le b\le16&135&1+13\ii/20&M
\end{array}
\]
For $m=2$, $b\ge16$ the first expression gives
$M_A\le w^2(1+4x)\le M$. For $m\ge3$ the second gives
\(M_A\le9w^2/4\le M\). Thus \(\Delta\ge0\) in A. Choosing
\(M_A\) independently of \(y\) keeps the degree in \(y\) low.
In B we have \(\Delta=0\) and need only the constant terms.

For A take \(\nu=y\), and for B take \(\nu=b/16\). After
differentiation, invertible rescalings and positive scalar factors
reduce the sign tests to five polynomial matrices in A and two in B
on the unit cube in \(x,z,\nu\) (Supplement~S3.2).
For each Bernstein coefficient in \(\nu\), the B-spline coefficient
matrices in \(x,z\) are positive definite apart from zero matrices
at the corners \((0,0),(1,1)\). These occur only for \(D_0,D_1\)
in A and \(D\) in B, in the notation of Supplement~S3.3.
The same convex weights reproduce
\(j=x(1-z)+(1-x)z\), whose coefficients vanish at both exceptional
corners. Since \(j>0\), some positive definite coefficient has
positive weight. Taking the Bernstein convex combination in \(\nu\) preserves
strict positivity, including at the endpoints.

Thus the constant term of \(\mathfrak D+K_0 Hxw^2\mathfrak S\)
is positive definite in \((W,Y,J,u,v)\). The higher powers of
\(\Delta\) and \((K-K_0)Hxw^2\mathfrak S\) contribute nonnegative
terms. By \eqref{eq:clamped-forms}, \(W=u=0\) on the contour,
so \(W=Z=0\) on the real radius by analytic continuation.
Then \(V=-BW=0,\ U=4gZ+V=0,\ 2\zeta=AW+U=0\) and \(TP=0\).
Regularity at positive order gives \(P=0\), a contradiction.
\end{proof}
\section{Scalar Airy estimates}\label{app:axis}\label{calc:axisymmetric}
The trial solutions contain a primitive of the Airy function in
the denominator. We prove that this primitive has no zeros in
the closed lower half-plane. To estimate its decay along oblique
chords we also need the phase of its logarithmic derivative.

Let \(c=e^{\ii\pi/6}\) and define
\[
 A_p(\xi)=\frac1{2\pi\ii}\int_\Gamma
       \exp(v^3/3-c\xi v)\frac{dv}{v},\qquad B=A_p',
 \qquad Q_p=B/A_p .
\]
The contour \(\Gamma\) runs from infinity at angle \(-\pi/3\) to
infinity at angle \(\pi/3\), passing to the right of the origin
along a small circular arc. The functions \(A_p\) and \(B\) are
entire, and \(B''=\ii\xi B\) by
integration by parts. On every rightward horizontal ray they
and their derivatives decay exponentially. To see this,
translate the common vertex to \(b=\sqrt{c(\xi+t)}\) for
large \(t>0\). In the translated exponent the terms are
\(-2b^3/3+b(v-b)^2+(v-b)^3/3\). The quadratic and cubic
parts have negative real parts on the rays and
\(\arg b\to\pi/12\). Translation remains to the right of
the pole. As the arc shrinks to zero at \(\xi=0\), the radial integrals
cancel and the arc contributes \(A_p(0)=1/3\), so \(B\) is not
identically zero. For \(\Im\xi\le0\),
\[
 \frac{\dd^2}{\dd t^2}|B(\xi+t)|^2
  =2|B'(\xi+t)|^2-2\Im\xi\,|B(\xi+t)|^2\ge0 .
\]
Decay at infinity implies that the squared modulus is nonincreasing.
A zero would therefore force \(B\) to vanish on a ray.

\begin{lemma}\label{lem:airy-chord}
For \(\Im\xi\le0\) we have \(A_p(\xi)\ne0\).
For \(0\le v\le.204\) and \(y\ge0\),
\begin{equation}\label{eq:airyrate28}\begin{gathered}
 -\Re Q_p\ge.48,\qquad |Q_p|\le1.12\sqrt{|\xi|+3},\\
 |A_p(\xi+(1-\ii v)y)/A_p(\xi)|
       \le e^{-\max(.277y,\,1.27y-4.80)} .
\end{gathered}\end{equation}
\end{lemma}

\subsection{Exterior comparison along a ray}\label{calc:airy-exterior}
Let \(r=|\xi|,\ \rho=r^{3/2},\ \lambda=\sqrt{\ii\xi}\), where
the square root has positive real part, and define
\[
 d=-B'/B,\qquad m=-A_p/B,\qquad
 U=d-\lambda-\frac1{4\xi},\qquad V=\lambda m-1 .
\]
We claim that for \(\Im\xi\le0,\ r\ge r_0\),
\[
 r^{5/2}|U|<.6,\qquad |d-\lambda|<.30/r,\qquad \rho|V|<H,
 \qquad (r_0,H)=(6,7),(9,21/8).
\]
Indeed \(d'=d^2-\ii\xi,\ m'=dm-1\), so
\[
 U'=(2\lambda+1/(2\xi))U+U^2+5/(16\xi^2),\qquad
 V'=(\lambda+3/(4\xi)+U)V+3/(4\xi)+U .
\]
For \(f(s)=B(\xi+s)/B(\xi)\) we have \(|f|\le1\).
Integrating the derivative of \(e^{-\lambda s}(f'+\lambda f)\)
gives \(|d-\lambda|\le(\Re\lambda)^{-2}\le2/r\).
Thus \(U=O(1/r)\). In the right half-plane at large \(r\)
the same estimate along the horizontal ray gives
\(|m|=|\int_0^\infty f|\le(\sqrt{r/2}-2/r)^{-1}\), so \(V=O(1)\).

For \(|\xi_0|\ge r_0\) consider the ray
\(\xi=\xi_0+\omega t,\ t\ge0\), where \(\omega=1\) if
\(\Re\xi_0\ge0\) and \(\omega=(3-\ii)/\sqrt{10}\) otherwise.
Let \(a=\Re(\omega\lambda)/\sqrt r,\ \beta=-r'(t)\).
On the oblique ray \(h=-\Im(\bar\omega\xi)/r\) satisfies
\(rh\ge r_0/\sqrt{10}\), with \(rh\) constant. This lower bound
is useful since the oblique ray may enter the disk \(r<r_0\).
On the horizontal ray take \(h=1\). Substitution in the equations
for \(U,V\) gives (see S4.1 for the scalar inequalities)
\[
\begin{aligned}
 (\log(r^{5/2}|U|))'&>.047\sqrt r&&\text{at }r^{5/2}|U|=.6,\\
 (\log(\rho|V|))'&>.02h\sqrt r&&\text{for }\rho|V|\ge H.
\end{aligned}
\]
Here primes refer to \(t\), and the second line uses the first
comparison. If the first threshold were attained, the weighted
modulus would stay above it. At infinity its logarithmic derivative
would then grow at least as a positive multiple of \(\sqrt r\),
by the same equation and \(|U|/\sqrt r=o(1)\). This contradicts
\(U=O(1/r)\), proving the first bound on the whole ray and
\(|d-\lambda|<.30/r\) at its start. For the second threshold the
integral of \(h\sqrt r\) grows at least as a multiple of \(\sqrt t\).
This contradicts \(V=O(1)\) at infinity.

In particular \(A_p\ne0\) for \(r\ge6\). For \(r\ge9\) and
\(b=21/(8\rho)\), \(1/(1+V)\) lies in the disk of center
\(1/(1-b^2)\) and radius \(b/(1-b^2)\). Hence for \(|v|\le.355\)
\[
 H_v:=-\Re((1-\ii v)Q_p)
 \ge (1-|v|)\sqrt{r/2}-2.625\sqrt{1+v^2}/r,\qquad
 |Q_p|\le\sqrt r/(1-b)<1.12\sqrt r .
\]
In particular \(H_v>1.39\) for \(|v|\le.204\) and \(H_v>.99\)
for \(|v|\le.355\).

\subsection{Boundary estimates for the two primitives}\label{calc:bothairy}
Let \(\Lambda=-\ii A_p''-\xi A_p\) and \(m_A=\Lambda/A_p\).
Then \(\Lambda'=-A_p\) and \(\Lambda\) vanishes at infinity along
horizontal rays. Recall that \(H_v=-\Re((1-\ii v)Q_p)\).

\begin{auxlemma}[Boundary data]
On \([-9,9]\) we have \(A_p\ne0\), \(H_0>.48\) and
\(|Q_p|^2\le1.12^2|\xi-3\ii|\). On \([-9,0]\),
\(|m_A-(.56+.41\ii)|<.845\).
For \(0\le v\le.204\) and real \(\xi\),
\(H_v\ge\max\{.277,\mathcal P\}\), where \(\mathcal P\le1.39\)
is continuous, equals \(1.39\) outside \([-9,9]\), and satisfies
\[
 \mathcal P(s)\ge.910\quad(s\ge0),\qquad
 \int_{\R}(1.39-\mathcal P(s))\dd s=5.2515 .
\]
On the lines \(d=-\Im\xi=0,.25,.5,1\) we have
\(H_0,H_{.204}\ge S_a(d)\) and \(H_{.355}\ge S_b(d)\),
where \(S_a,S_b\) are the piecewise linear functions of S4.3.
Also \(H_{-.3}\ge.77\) at \(d=.25\).
\end{auxlemma}
\begin{proof}
It suffices to consider \(|\Re\xi|\le9\) by the exterior estimates.
We approximate \(A_p\) and its first two derivatives by a single
Taylor polynomial and its derivatives. Squaring the modulus bounds and
multiplying throughout by \(|A_p|^2\) reduces the proof to
polynomial inequalities with explicit remainder bounds. For instance, the strict inequality
\(-\Re(B\overline{A_p})>.48|A_p|^2\) also excludes zeros.
Sections S4.2--S4.3 give the approximation and verify the signs
by Bernstein coefficients.
\end{proof}

Since \(B\ne0\), the maximum principle applied to \(\Re(A_p/B)\)
on lower half-disks of radius at least nine now gives \(A_p\ne0\).
Applying it to \(-H_0\) and the maximum modulus principle to
\(Q_p^2/(\xi-3\ii)\) gives the first line of \eqref{eq:airyrate28}.
In each horizontal strip subtract the affine interpolant of the
boundary bounds from \(H_v\) and apply the minimum principle.
For \(d\ge1\) extend \(S_a,S_b\) by their values at 1.
Since \(S_b\le S_a\le.917\), the exterior estimate \(H_v>.99\)
suffices on the circular arcs. By affinity in \(v\),
\[
 H_v\ge S_a(d)\quad(0\le v\le.204),\qquad
 H_v\ge S_b(d)\quad(0\le v\le.355),\qquad
 H_{-.3}\ge.77\quad(d\ge.25).
\]
Horizontal integration gives \(|m_A|\le1/.48\) and
\(m_A'=-1-Q_pm_A\). The sharper bound \(|m_A|\le1.54\) needed
on the steep contour follows in S7.3.

\subsection{Integrated decay}
For short chords the uniform lower bound .277 suffices. For
longer chords we use the integral of \(1.39-\mathcal P\) on the
real axis. By the minimum principle, \(H_v\) is bounded below
by the Poisson integral of \(\max\{.277,\mathcal P\}\). Indeed,
on large semicircles the exterior bound 1.39 dominates this integral.

Let \(Z\) have the standard Cauchy distribution. At
\(\xi+(1-\ii v)t\), where \(\xi=u-\ii w\), the Poisson integral
is the expectation of the boundary data at \(u+wZ+(1+vZ)t\).
On \(Z\ge-3\) the slope is positive, so a change of variable bounds
the integral of \(1.39-\mathcal P\) along \(0\le t\le y\) by
\(5.2515/(1+vZ)\). Since \(\mathbb P(Z\ge-3)>.897\) and
\(\mathbb E[\mathbf1_{Z\ge-3}/(1+vZ)]<.91\) by S4.3, using
the bound .277 on the complementary event gives
\[
 .277y+.897(1.39-.277)y-.91(5.2515)>1.27y-4.80 .
\]
Since \(H_v\) is the negative logarithmic derivative of the
modulus along the chord, the two estimates prove
Lemma~\ref{lem:airy-chord}.
\section{Uniform estimates for large scaled axial wavenumbers}\label{app:wide}
The three contours in Section~\ref{sec:walls} give a common
coercivity estimate (Lemma~\ref{lem:contour-forms}). On the shallow
contour we also estimate the wall derivative of a trial solution
and the effect of the pressure on its residual. Appendix~\ref{app:mass}
combines these bounds. Appendix~\ref{app:wall} treats the quadratic
and steep contours. Throughout, \(m=1,\ M^2=1+\beta,\ L^3=2K\),
where \(\beta=b\) is the squared axial wavenumber.

\subsection{Construction of the trial solution near the wall}\label{eq:matchtrial}
A linear approximation to the velocity profile leads to the Airy
equation. We include the quadratic term in the change of variable
to reduce the residual. For \(X=1-z,\ u=1+2cX\), let
\[
 U_a=V_a=\varpi\psi u^{-3/2}\partial_z F,\qquad
 F=\frac{\mathcal A(\eta)}{\mathcal A(\eta_0)},\qquad
 \eta=\eta_0+L\lambda_c(X+cX^2),\qquad
 \eta_0=LD/\lambda_c^2 .
\]
Here \(\mathcal A=A_p\) is the primitive of Appendix~\ref{calc:axisymmetric},
and \(\psi\) equals one near the wall and zero near the axis.

The normalization \(F(1)=1\) fixes the boundary term. Integrating
by parts in \eqref{eq:wall-functional} gives
\[
 \ell(V_a)=\int_0^1 F_B\psi u^{-3/2}\partial_r F\dd r
       =1-\int_0^1 F\,\partial_r(F_B\psi u^{-3/2})\dd r .
\]
The restriction \(\Im\eta_0\le0\) ensures that the denominator
\(\mathcal A(\eta_0)\) is nonzero by Lemma~\ref{lem:airy-chord}.

To match the linear and quadratic terms in \(X\), let
\(\Delta=(\sigma+.25-M^2)_+\) and define
\[
 \begin{gathered}
 T_0=(m^2-1/4)/L^3,\qquad
 D=-s/L-\ii(M^2-1/4-\sigma)_+/L^3,\\
 A_1=1-2\ii T_0,\qquad A_2=-1/2-3\ii T_0,\qquad
 \lambda_c^3=A_1-4cD,\quad 5cA_1-16c^2D=A_2 .
 \end{gathered}
\]
We take \(c=2A_2/(5A_1+\sqrt{25A_1^2-64DA_2})\) and use
principal roots throughout this construction.

For \(v=u^{-3/2}\partial_z F\),
the Airy equation yields
\[
 \partial_z^2v=(3c^2/u^2+\ii(\partial_z\eta)^2\eta)v,\qquad
 \frac{(\partial_z\eta)^2\eta}{L^3}
 =D+A_1X+A_2X^2+\lambda_c^3(8c^2X^3+4c^3X^4).
\]
Where the cutoff is constant, both components of the residual
contain \(U_a=V_a\) multiplied by
\[
 -\Delta+(m^2-1/4)\frac{X^3(1+3z)}{z^2}
 +\frac{3h_z^2-2h_z}{z^2}-\frac{3c^2}{u^2}
 -\ii L^3\lambda_c^3(8c^2X^3+4c^3X^4).
\]
The first row also has \(4h_zg_zU_a/z^2\), since
\(2A-B^\dagger=B+e\). The second has \(4\ii K g_z W_a\),
where \(BW_a=-V_a\).

\paragraph{Decay along a chord.}\label{calc:chord30}
Suppose \(L\ge100/3,\ M/L\le.60,\ \sigma=13,\ 0\le s/L\le1/2\).
Let \(x=1-r,\ y=Lx,\ z=r(1+.20\ii x)\).
The chord from \(\eta_0\) to \(\eta=\eta_0+y\Gamma\) has
\(\Gamma=\lambda_c(1-.20\ii r)(1+cX)\). For \(\nu=-\Im\Gamma/\Re\Gamma\),
Supplement~S5.1 gives \(\Im\eta_0\le0,\ |c|<.126\) and
\[
 \Re\Gamma\ge G:=.908(.999-.127x)>.78,\quad
 -\Im\Gamma\ge v_0:=.18r(1-.252x),\quad 0\le\nu\le.204 .
\]
At \(\eta_0+t\Gamma\), the depth below the real axis is at least
\(v_0t\). Hence \(H_\nu\ge S_a(v_0t)\) by Section~\ref{calc:bothairy}.
Integration along the chord and \eqref{eq:airyrate28} give
\begin{equation}\label{eq:chord-envelope}
 |F|\le\mathcal B:=\exp\left[-\max\left\{
 G\int_0^y S_a(v_0u)\dd u,\ 1.27Gy-4.80\right\}\right].
\end{equation}

\paragraph{Contour deformation in the boundary integral.}\label{calc:sw20}
Take a monotone cutoff with derivative supported on
\(.55\le x\le.8\), and let \(P=u^{-3/2}\). Removing the cutoff
changes \(\ell(V_a)\) by less than .001
(Supplement~S5.1, using \eqref{eq:chord-envelope} and the sector
bound in Section~\ref{calc:kernel18}). We can now deform
the integral of \(F_B(z)P(z)\partial_z F(z)\dd z\) to the real
radius. For \(z=r(1+\ii t x)\), \(0\le t\le.20\), we have
\(\Re z^2>0\) for \(r>0\), and \(|2cX|\le.252\). The integrand
is holomorphic in this region by Section~\ref{sec:walls}. Since
\(F_B=O(z^{3/2})\), the integral over a connecting segment
at radius \(\delta\) tends to zero as \(\delta\downarrow0\).
The deformation thus follows from Cauchy's theorem.

On the real radius the integral equals \(1-\int_0^1 H_f'F\dd r\)
with \(H_f=F_B(r)(1+2cx)^{-3/2}\). The comparison with
\(r^{M+.6}\) and the real chord bound (Supplement~S5.1) give
\[
 |F|\le e^{-.475(.908)Lx(1-.13x)},\qquad
 |H_f|\ge r^{M+.6},\qquad |H_f'|\le1.001(|H_f|)' .
\]
The exponential majorant increases with \(r\). Integrating by
parts, we may replace \((|H_f|)'\) by \((r^{M+.6})'\) in the
upper bound. Since \(-\log r\ge x+x^2/2\), we obtain, with
\(p=M-.4,\ q=.475(.908)L\),
\begin{equation}\label{eq:wallloss}
 |1-\ell(V_a)|\le .001+
 \frac{1.001(M+.6)}{\min\{p+q,\,1.5p+.87q\}} .
\end{equation}
Indeed \(p(x+x^2/2)+qx(1-.13x)\) is at least \(x\)
times the smaller of these two slopes.

\subsection{Coercivity on the three contours}\label{calc:pressure15}
Let \(x=r^2,\ z^2=x\rho,\ j=zz'/r,\ k=|j|,\ l=j/\rho\).
Here \(k\) denotes the density \(|j|\). We have
\(j=\partial_x(z^2)\) and \(l=r z'/z\). The contours are
\[
\begin{array}{c|ccc}
 &w&\rho&\theta=\Im\rho/w\\\hline
 \text{quadratic}&1-x&1+.18\ii w&.18\\
 \text{angular}&1-r&(1+\ii t w)^2&2t
\end{array}
\]
Let \(p=m^2+\beta x,\ h=\beta x/p,\ g=1-h,\ D=g+h\rho\),
so \(p_z=pD,\ g_z=g/D\). Define \(\dd\mu=rk\dd r\),
\(\dot v=r\partial_r v\),
\(E(v)=\int(|\dot v|^2+p|v|^2)\dd\log r\).
For the operators of Section~\ref{sec:speed} continued to \(z\),
let \(Q=-\sigma+\ii K(\alpha-z^2)\) and
\[
 \mathcal L(U,V)=((2A+Q)U-B^\dagger V,\
                  BU+QV-4\ii K g_zB_D^{-1}V).
\]
Let \(H_0\) be symmetric with diagonal one and off-diagonal
\(-\epsilon\), \(E_{ij}\) the matrix units and
\(H=H_0-\ii\gamma x E_{22}\).

\begin{lemma}\label{lem:contour-forms}
Let \(Z=(U,V)\) have zero traces, with
\(\beta\ge0,\ K>0,\ \sigma\le13\).
On the quadratic contour for \(K\ge18600,\ \epsilon=.096,\ \gamma=0\),
\[
 \Re\langle\mathcal L Z,HZ\rangle_\mu\ge
 .09 E(U)+.014 E(V)+K\int r^3w
 \big[.075|U|^2+.035|V|^2\big]\dd r .
\]
On the angular contours let
\(\chi^2=1-\epsilon^2,\ U_0=U-\epsilon V,\ V_0=\chi V\).
Then
\[
 \Re\langle\mathcal L Z,HZ\rangle_\mu\ge
 aE(\sqrt{H_0}Z)+K\int r^3 k\big[
 w(b_1|U_0|^2+b_2|V_0|^2)+\gamma(1-\alpha)|V|^2\big]\dd r
\]
for the following choices, with \(E\) summed over components.
\[
\begin{array}{c|c|c|c|c|c|cc}
 t&\beta&K\ge&\epsilon&\gamma&a&b_1&b_2\\\hline
 .20&[8,\infty)&500000/27&.26&0&.07&.159&.159\\
 .35&[0,8]&1687500&.28&0&.025&.145&.145\\
 .35&[0,10]&50000&.325&.08&.016&.08&0
\end{array}
\]
For \(\gamma=0\) the bounds hold for every real \(\alpha\).
For \(\gamma=.08\) we use the estimate only for \(0<\alpha<1\).
\end{lemma}

\begin{proof}
The transport term has real part \(K\theta xw\), which offsets
both the pressure term and the lower-order differential terms.
For the latter we reserve \(\int x^2 Z^* U_*Z\dd\log r\), where
\(U_*\ge0\) is proportional to \(w\) near the wall.

\emph{Pressure.}
Set \(W=B_D^{-1}V,\ \widetilde V=xV\). Then
\[
 \widetilde V=\frac{p_z}{j}\left[-\left(\frac{\dot W}{lp_z}\right)^{\!\cdot}
                       +l W\right].
\]
This \(W\) has the opposite sign to that in \eqref{pair}.
Since \(\arg(lD)\) lies between \(\arg l\) and \(\arg j\), both
of modulus at most .70, the real part of
\[
 \int\left(\frac{|\dot W|^2}{lp_z}+l|W|^2\right)\dd\log r
\]
dominates \(E(W)\) up to a positive factor for fixed \(\beta\).
The inverse with \(W(1)=0\) therefore exists and agrees by
uniqueness with analytic continuation on regular modes.
We first use smooth data supported away from the endpoints,
so \(W=O(r^m)\) at zero and \(W=O(w)\) at the wall.
The bounds extend by density, since the Hardy estimate below
controls \(W/w\).

After reserving \(U_*\) and the transport terms of the lemma,
completion of the square in \(U\) reduces the pressure estimate to
\begin{equation}\label{eq:contour-pressure}
 \int k\big\{w A_1|\widetilde V|^2+4\Im(\omega g_zW\overline{\widetilde V})
             -M_c|g_zW|^2/w\big\}\dd\log r\ge0 ,
\end{equation}
with \(A_1,\omega,M_c\) as in Supplement~S5.2 and \(A_1>0\).
We retain
\(\Re(jP g_z\widetilde V\bar W)\) for a polynomial \(P\), and
minimize the remaining quadratic in \(\widetilde V\). Its minimum
is bounded below by \(-g^2D_{\rm p}|W|^2/w\). In the retained
term the differential equation for \(\widetilde V\) cancels the
leading coefficient since \(p_zg_z=m^2\). Integration by parts
and addition of the total derivative of \(gs|W|^2/w\) for a
real polynomial \(s\) give a lower bound
\begin{equation}\label{eq:pressure-coeff}
 \int g\big\{d_0|\dot W|^2+\Re(C\dot W\bar W/w)+B_*|W/w|^2\big\}\dd\log r .
\end{equation}
Both boundary terms vanish. Supplement~S5.2 derives the coefficients
from \(P,s\), chosen so that \(d_0>0\) and \(4d_0B_*>|C|^2\).

\emph{Differential terms.}
After removing the pressure and all \(K\)-dependent terms, the
matrix of the remaining Hermitian form in the variables
\((\dot Z,Z)\) with measure \(\dd\log r\) is
\begin{equation}\label{eq:differential-coeff}
 \begin{pmatrix}G&C_0^*\\ C_0&V\end{pmatrix},
 \qquad G=\operatorname{sym}\left(
 \frac{\rho\bar j^2}{k^3}H^*\begin{pmatrix}2&-1\\1&0\end{pmatrix}\right).
\end{equation}
Integrating the principal part \(-(\dot Z/l)^{\cdot}/j\) of \(xA\)
by parts gives \(G\). The derivative of the coefficient and
the first-order coupling contribute to \(C_0\)
(Supplement~S5.3). Let \(e=\operatorname{diag}(.09,.014)\) or
\(aH_0\) as in the lemma. We reserve a positive matrix \(\eta\)
from the derivative block and use Hardy's inequality
\(\int|\dot v|^2\dd\log r\ge c_H\int x|v/w|^2\dd\log r\).
Expanding the squared norms of \(\dot v+xv/w\) and
\(\dot v+rv/(2w)\) gives \(c_H=1,1/4\) on the quadratic and
angular contours, respectively. It suffices to check
\begin{equation}\label{eq:differential-sign}
 \begin{pmatrix}
 G-e-\eta & w C_0^*\\
 w C_0 & w^2(V-pe+x^2U_*)+c_H x\eta
 \end{pmatrix}\ge0
\end{equation}
on \((\dot Z,Z/w)\). Only \(\sigma=13\) needs to be tested.

\emph{Uniformity in \(\beta\).}
In the pressure estimate the coefficient of \(p=m^2/g\)
in \(B_*\) is \(w^2\Re(Pl)\ge0\). At fixed \(h\) the coefficient
of \(p\) in \eqref{eq:differential-sign} is also nonnegative.
Hence a polynomial lower bound for \(p\) suffices, even on
unbounded intervals in \(\beta\). Supplement~S5.3 transforms
each range to a closed square and verifies the two pressure signs
and the leading minors in the Schur complement test for
\eqref{eq:differential-sign}. After clearing positive denominators,
positivity follows from the Bernstein or B-spline coefficients.
\end{proof}

\subsection{Weighted estimates for the pressure}\label{calc:kernel18}

Here \(x=1-r,\ j=z'\), and primes denote differentiation in \(r\).
On \(z=r\rho,\ \rho=1+\ii\theta x,\ \theta=.20,.35\), both
\(1/j\) and \(jV_s\) lie in a sector about the positive real axis
of half-angle less than \(\pi/2\), at most .48 for \(\theta=.20\)
(Supplement~S5.4). This gives the Dirichlet inverse. Moreover,
\(F_B'\bar F_B/j=\int_0^r(|F_B'|^2/j+jV_s|F_B|^2)\dd r\) lies in
the same sector. Thus \(F_B\) has no zero for \(r>0\), and on
the shallow contour \(|\arg(F_B'\bar F_B)|\le.68\), so
\(|F_B'|\le1.64(|F_B|)'\) as required in Section~\ref{calc:sw20}.
\paragraph{A bound on the kernel \(G_B\).}\label{calc:kernel28}
Let \(p(s)=m^2+\beta s^2,\ g=m^2/p(s),\ h=1-g,\ M^2=m^2+\beta\).
The representation of \(G_B\) in Section~\ref{sec:walls} gives
\[
 G_B(z)=z^m\frac{\mathcal H(\beta z^2)}{\mathcal H(\beta)},\qquad
 \mathcal H(v)=\frac{N(v)}{1+v/m^2},\qquad
 N(v)=\sum_{l\ge0}\frac{(m+2l)(m-1)!}{4^l l!(m+l)!}v^l,
\]
by differentiation of the series for \(\phi\). Set \(s=|z|\le1\).
In \(N(\beta s^2)/N(\beta)\) any common truncation gives
an upper bound, by averaging the decreasing sequence \(s^{2l}\).

On the shallow path with \(\beta\ge8\), truncation at degree
three gives the majorant
\begin{equation}\label{eq:hkernel}
 \frac{|zjG_B(z)|^2}{r^3}\le 1.02^2(1-2x+7x^2/4).
\end{equation}
Supplement~S5.4 proves this by logarithmic differentiation
with respect to \(\beta\) and a polynomial estimate in \(x\).

\paragraph{The differentiated source.}
On the shallow contour assume \(\beta\ge8\) and the hypotheses
of the chord estimate in Section~\ref{eq:matchtrial}. The trial gives
\[
 -(Y'/j)'+j V_sY=-\psi P F',\qquad W_a=\varpi Y,\qquad
 P=(1+2c X)^{-3/2},\quad X=1-z .
\]
Let \(\mathcal B\) be as in \eqref{eq:chord-envelope} and
\(y=Lx,\ J=|j|^2,\ A=|\rho|^2\).
The source and the pressure require different weights.
Use \(\chi=1+25x^2\) and \(\mathcal W=1/[r^2x(1+10r^2)]\),
and set \(\tau=1.15,\ C_m=30\).
\begin{auxlemma}
For the regular solution \(Y\) with \(Y(1)=0\),
\begin{equation}\label{eq:green27}
 \sqrt L\,\mathcal N\le
 \frac{\|\chi\psi P\mathcal B\|_{dy}}{\sqrt{C_m}}
 +\frac{2\tau\sqrt L}{C_m}\|\chi\psi'PF/\sqrt{\mathcal W}\|_{dr},
 \qquad \mathcal N=\|\sqrt{\mathcal W}\,Y\|_{dr}.
\end{equation}
\end{auxlemma}
\begin{proof}
Test the equation with \(2\tau\chi\bar Y\) and integrate by parts
to avoid a factor \(L\) from differentiating \(F\). We estimate
the term in \(\psi'\) directly and complete the square in
\(\chi\psi PF[\bar Y'+(P'/P+\chi'/\chi)\bar Y]\).
With \(U=|Y|\), we integrate the real drift against \((U^2)'\)
and minimize the remaining quadratic in \(\Im(Y'\bar Y)/U\)
where \(U\ne0\). This gives
\[
 \int_0^1(d|U'|^2+B U^2/r^2)\dd r
 \le L^{-1}\|\chi\psi P\mathcal B\|_{dy}^2+
 2\tau\mathcal N\|\chi\psi'PF/\sqrt{\mathcal W}\|_{dr}
\]
with \(d=2\tau\chi/J-\tau^2>0\) and \(B\) as in Supplement~S5.4.
Completing a second square in \(U'-a_0U\) with
\(a_0=(.5+5r^2+11r^3x)/r-1/x\) bounds the left-hand side below
by \(C_m\mathcal N^2\) provided
\begin{equation}\label{eq:green-sign}
 B/r^2-(da_0)'-da_0^2\ge C_m\mathcal W .
\end{equation}
The boundary terms vanish by regularity at the axis and the
Dirichlet condition at the wall. Supplement~S5.4 proves
\eqref{eq:green-sign} by two polynomial inequalities.
Solving the quadratic inequality for \(\mathcal N\) gives
\eqref{eq:green27}.
\end{proof}

On the shallow contour take \(H=H_0\) and \(b=b_1=b_2=.159\) as in
Lemma~\ref{lem:contour-forms}. Let \(Z\) have zero traces and
\(bK\int r^3x|\sqrt H Z|^2\dd r\le1\). Since \(\|\sqrt H e_2\|=1\)
and \(K=L^3/2\), Cauchy--Schwarz with weight \(bKr^3x\) gives
\begin{equation}\label{eq:green27cost}
 |\langle 4\ii K g_z\varpi Y e_2,HZ\rangle|
 \le\frac{4L^{3/2}}{\sqrt{2b}}\,
  \left\|\frac{\sqrt r\,g_z\varpi\,\rho j}{r\sqrt x}Y\right\|_{dr} .
\end{equation}

\subsection{A Hardy estimate for the wall derivative}\label{calc:hardy}
The transport weight vanishes at the wall. Since the error has
zero trace there, Hardy's inequality gives the missing estimate
from radial diffusion.
On the shallow path with \(\beta\ge8\) let \(a=.07,\ b=.159\), with \(b\) here
the transport coefficient. For a scalar zero-trace field \(v\) set
\[
 \mathcal E(v)=aE(v)+bK\int_0^1 r^3(1-r)|v|^2\dd r,\qquad
 f(y)=\sqrt r\,v(r),\quad y=L(1-r).
\]
Conjugating out the radial measure leaves a nonnegative potential.
Since \(f(0)=f(L)=0\), Hardy's inequality gives
\[
 \frac{\mathcal E(v)}{L}\ge
 \int_0^L\left(\frac{a}{4y^2}+\frac b2r^2 y\right)|f(y)|^2\dd y .
\]
Let \(\delta=a/(2b)=35/159\) and \(P(x)=1-2x+7x^2/4\).
Since \(L\ell(v)=\int_0^L(zjG_B/\sqrt r)f\dd y\),
Cauchy--Schwarz and \eqref{eq:hkernel} give
\[
 \frac{L^3|\ell(v)|^2}{1.02^2\mathcal E(v)}
 \le\frac2b\int_0^L\frac{r^2y^2P(y/L)}{r^2y^3+\delta}\dd y
 \le\frac2b\int_0^L\frac{y^2P(y/L)}{y^3+\delta}\dd y .
\]
Supplement~S5.4 bounds the last integral by \(\log L-.56\) for
\(L\ge100/3\). Thus
\begin{equation}\label{eq:hardytrace}
 |\ell(v)|\le\frac{1.02\,C(L)}{L^{3/2}}\sqrt{\mathcal E(v)},\qquad
 C(L)^2=\frac2b(\log L-.56).
\end{equation}
In particular \(C(L)/\sqrt L\) decreases on this range.
\section{The shallow contour for large axial wavenumbers}\label{app:mass}
The wall derivative and the residual both depend on the axial
wavenumber. Combining their bounds before maximizing reduces
the proof to four scalar inequalities. Throughout this appendix
\(\beta=k^2\).

\subsection{A uniform residual bound}\label{calc:faces-massangle-angle}\label{calc:faces-low}
\label{calc:arc30}\label{calc:arclocal30}\label{calc:vector15}
Let \(m=1,\ M^2=1+\beta,\ L^3=2K,\ \mu=M/L,\ f=\sigma+\ii K(1-\alpha)\).
We exclude regular clamped solutions on the line \(\sigma=13\) for
\[
 \mu\le.60,\qquad
 \begin{cases}
  M\ge 3,& L\ge80,\\
  M\ge\sqrt{11},& K\ge18600 .
 \end{cases}
\]
Either row suffices, and in both cases \(L\ge S=100/3\).
At \(\mu=.60\) we have \(M\ge20\), so
Proposition~\ref{prop:pressure} applies there as well.

Let \(\epsilon=.26,\ a=.07,\ b=.159\), where \(b\) now denotes
the transport coefficient. The lower bounds on \(M^2\) in the two
rows are \(M_0^2=9,11\), respectively. We use the coordinates
\(x=1-r,\ \rho=1+.2\ii x,\ z=r\rho,\ j=z',\ X=1-z,\ y=Lx\)
and let \(p(r)=m^2+\beta r^2\).
For \(H\) with diagonal entries one and off-diagonal entries \(-\epsilon\),
Lemma~\ref{lem:contour-forms} and \(|\rho j|\ge1\) bound
the zero-trace form below by
\[
 aE(\sqrt H Z)+bK\int_0^1 r^3(1-r)|\sqrt H Z|^2\dd r .
\]
Denote this energy by \(\|Z\|_E^2\), summing \(E\) over components.
Let \(\omega=s/L=(1-\alpha)/2\). At a zero with \(\sigma=13\),
Lemma~\ref{lem:speed} gives \(0<\alpha<1\), so \(0<\omega<1/2\).
We use the matched trial of Section~\ref{eq:matchtrial},
\[
 U_a=V_a=\varpi\psi P F_z,\qquad W_a=-B_D^{-1}V_a=\varpi Y,
 \qquad P=(1+2cX)^{-3/2},
\]
with the cubic cutoff on \(.55\le x\le.8\). The initial
parameter is \(D=-\omega-\ii(M^2-.25-\sigma)_+/L^3\).
Taking the positive part keeps the initial argument of the Airy
function in the lower half-plane and contributes
\(-\Delta=-(\sigma+.25-M^2)_+\) to the residual. Both ranges
satisfy \(\Delta/L\le2.25/S\), since \(4.25/80<2.25/S\)
in the first. Hence the same moment estimates apply in both cases.

\begin{lemma}\label{lem:shallow-residual}
In either range, for \(\sigma=13\) and \(0\le s/L\le1/2\),
the trial satisfies
\[
 |\langle\mathcal L Z_a,HZ\rangle|
 \le\sqrt L(D_{\rm loc}+qP_{\rm pr})\|Z\|_E,\qquad q=1/M,
\]
for every zero-trace pair \(Z\), where
\[
 D_{\rm loc}=1.01\sqrt{.056/a+.11},\qquad
 P_{\rm pr}=4.16\sqrt{\frac{11L}{2bM_0^2}}\,Q_*,
 \qquad Q_*=\sqrt{1.59/30}+.0001 .
\]
\end{lemma}
\begin{proof}
By homogeneity assume \(\|Z\|_E=1\).
Set \(v=\sqrt r\,\sqrt H Z\). Conjugating the radial measure gives
\[
 1=a\|v'\|_{dr}^2+L^2\|\sqrt{\mathfrak D}\,v\|_{dr}^2,\qquad
 \mathfrak D=\frac a{L^2}\left(\beta+\frac{m^2-.25}{r^2}\right)
                       +\frac b2r^2y .
\]
For the local terms we integrate by parts once to remove \(\partial_r F\),
except where the cutoff varies and exponential decay controls it.
Since the cutoff is \(C^1\) and \(v\) has zero traces, the boundary
terms vanish. Let \(\mathcal R_1,\mathcal R_0\) be the
coefficients of \(\bar v',\bar v\) in the resulting integral in
\(\dd r\), and let \(\mathcal N\) be as in \eqref{eq:green27}.
Sections S6.1 and S6.2 give
\[
 \frac{\|\mathcal R_1\|_{dr}^2}{L}\le1.01^2(.056),\qquad
 \frac1L\left\|\frac{\mathcal R_0}{L\sqrt{\mathfrak D}}\right\|_{dr}^2
 \le1.01^2(.11),\qquad \sqrt L\,\mathcal N\le Q_* .
\]
Indeed \(x\le\min(.8,y/S)\) on the support of the cutoff. Hence
\eqref{eq:chord-envelope} gives majorants in \(y\) alone, with
exponentially decaying tails.

Cauchy--Schwarz and the first two estimates bound the local
contribution by \(\sqrt L D_{\rm loc}\). For the pressure, projection
on the bisector gives \(|p_z|\ge p(r)/|\rho|\), whence
(Supplement~S6.1)
\[
 |\sqrt r\,g_z\varpi\,\rho j|\le
  1.04 q\sqrt{\frac{11}{M_0^2(1+10r^2)}} .
\]
Since \(bK\int r^3x|\sqrt H Z|^2\dd r\le1\), the pressure term in
\eqref{eq:green27cost} is bounded by
\[
 4.16q L^{3/2}\sqrt{\frac{11}{2b M_0^2}}\,\mathcal N
 \le 4.16q L\sqrt{\frac{11}{2b M_0^2}}\,Q_*=\sqrt L\,qP_{\rm pr}.
\]
\end{proof}

\subsection{Four endpoint comparisons}\label{calc:mass-endpoints}
\begin{auxlemma}
Neither parameter range in Section~\ref{calc:faces-low} admits a
nontrivial regular clamped solution on \(\Re f=13\).
\end{auxlemma}
\begin{proof}
Suppose there is such a solution. Match the wall trace
as in Section~\ref{sec:walls}, so that the zero-trace difference
\(Z\) has \(\ell(Z_2)=\ell(V_a)\). By \eqref{eq:wallloss},
\[
 1-|\ell(V_a)|\le \mathcal D=.001+
 \frac{1.001(M+.6)}{\min\{M-.4+q_L,\,1.5(M-.4)+.87q_L\}},
 \qquad q_L=.475(.908)L .
\]
Completing the square in the first field gives
\(\chi_H^2\mathcal E(Z_2)\le\|Z\|_E^2\), with
\(\chi_H=\sqrt{1-\epsilon^2}\) and \(\mathcal E\) as in
Section~\ref{calc:hardy}. Since
\(\mathcal L Z=\mathcal L Z_a\), coercivity and
Lemma~\ref{lem:shallow-residual} give
\(\|Z\|_E\le\sqrt L(D_{\rm loc}+qP_{\rm pr})\).
By \eqref{eq:hardytrace} we obtain a contradiction if
\begin{equation}\label{eq:shallow-endpoint}
 \mathcal D+\frac{1.02\,C(L)}{\chi_H L}
 \big(D_{\rm loc}+qP_{\rm pr}\big)<1 .
\end{equation}
The left side decreases with \(L\) at fixed \(M\).
Indeed \(\mathcal D\) decreases, \(P_{\rm pr}/\sqrt L\) is constant and
\(C(L)/\sqrt L\) decreases.
For \(M\le .60 S=20\) take \(L=80,S\) in the two rows, respectively.
As a function of \(u=1/M\), each fraction in the maximum defining
\(\mathcal D\) is proportional to \((1+.6u)/(A+(B-.4A)u)\)
with \((A,B)=(1,q_L),(1.5,.87q_L)\). This function is convex
since \(B>A>0\). The remaining term in \eqref{eq:shallow-endpoint}
is affine in \(u\), so it suffices to check both endpoints in \(M\).
For this last comparison we enlarge the second interval by
replacing \(\sqrt{11}\) with 3.316.
For \(M\ge20\) both ranges satisfy the second row, so use
\(M_0^2=11\). To bound the left-hand side, we may replace \(L\)
by \(M/.60\ge S\), even if the corresponding \(K\) is below \(18600\),
since the bound is decreasing on all of \([S,\infty)\).
After dividing by \(M\), both ratios in \(\mathcal D\) have a
decreasing numerator and increasing denominator. The remaining
terms decrease since \(C(L)/\sqrt L\) and \(q=1/M\) decrease.
At \(M=20\) the substitution gives \(L=S\), one of the four
endpoints already considered. Supplement~S6.3 bounds all four
values by .99. Hence \eqref{eq:shallow-endpoint} holds throughout
both ranges.
\end{proof}
\section{Boundary estimates for the first azimuthal mode}\label{app:wall}
We use \(m=1,\ \beta=b,\ L^3=2K\) and the notation of
Section~\ref{sec:walls}. On both contours the quantity of interest
is the wall derivative \(\ell(V)\) in \eqref{eq:wall-functional}.

\subsection{Polynomial approximation on the quadratic contour}\label{calc:faces-wall13}
On the quadratic contour let \(x=r^2,\ w=1-x,\ X=z^2=x(1+.18\ii w)\),
\(j=X_x\) and \(T=z\partial_z\). For \(f=13+\ii D\), where
\(D=K(1-\alpha)=L^2s\), we have \(Q=-13+\ii K(1-X)-\ii D\).
The pressure parametrization in Section~\ref{sec:speed} gives
\[
 W=A\Phi,\qquad U=QW-4\ii KT\Phi,\qquad V=-BW .
\]
If \(W(1)=0\), then \(W=-B_D^{-1}V\) and the residual in
\eqref{pair} is \((\mathscr R,0)\), with \(\mathscr R\) as in
\eqref{eq:scalar25}. We impose \(U(1)=V(1)\) and \(\mathscr R(1)=0\),
leaving \(\ell=(TW)(1)\) free. Since \(\mathscr R=O(z)\) at the
axis, the integral
\[
 I(\Phi)=\int_0^1 \frac{r|j|^2|\mathscr R|^2}{xw}\dd r
\]
is finite.

We use the following three boxes with \(0\le\beta\le B\).
\[
\begin{array}{c|c|c|c}
 \text{Box}& B & K\text{ or }L & D\text{ or }s\\\hline
 1&10&18600\le K\le50000&0\le D\le K\\
 2&10&46\le L\le80&0\le s\le16\\
 3&8&80\le L\le150&0\le s\le16
\end{array}
\]
\begin{auxlemma}[Comparison of two trial functions]
For each point in these boxes there exist two regular trial
functions satisfying the preceding conditions such that
\[
 K^2\sum_{\nu=1}^2|\ell_\nu|^2>22^2\sum_{\nu=1}^2 I(\Phi_\nu),
 \qquad \ell_\nu=(TA\Phi_\nu)(1).
\]
\end{auxlemma}
\begin{proof}
We use \(\Phi=zp(7w/(1+6w))\) with \(p\) a polynomial. This change
of variable stretches the interval near the wall. The conditions
on \(W,U-V,\mathscr R\) at the wall involve derivatives of orders
\(2,4,6\), respectively. For each corresponding functional \(C_l\),
choose \(e_l\) with a zero of order \(l\) at the wall and replace
\(\Phi\) by \(C_l(e_l)\Phi-C_l(\Phi)e_l\). In increasing order
these corrections preserve the previous conditions and require
no division by a parameter-dependent quantity.

Clearing denominators in \(\mathscr R/z\) gives a polynomial in
\(w\) with coefficient vector \(h\). The integral \(I(\Phi)\) is
bounded by \(h^*G h\) for a fixed Gram matrix \(G\). Section S7.1
gives a rational matrix \(J/\Sigma\) with \(JJ^t\ge\Sigma^2G\)
and two trials on each box. After a change of variables to
\([-1,1]^3\) and multiplication by a common nonvanishing factor,
the vectors \((22J^th/\Sigma,K\ell)\) are polynomials
\((r_\nu,z_\nu)\). It suffices to prove positivity of
\(\sum_\nu(|z_\nu|^2-\|r_\nu\|^2)\).

To pass from finitely many values to the whole box, fix two
coordinates and substitute \(\cos\theta\) for the third. For the
resulting polynomial \(f(\theta)=\sum_{k<n}f_k\cos(k\theta)\),
take \(m_0\ge2n\), \(a_j=j(m_0-j)\) for \(1\le j<m_0\) and zero
otherwise, and \(c_k=\sum_j a_ja_{j+k}\). Then \(c_k>0\) for
\(0\le k<n\). Define
\[
 F(\theta)=\frac{|\sum_j a_j e^{\ii j\theta}|^2}{c_0},\qquad
 g(\theta)=\sum_{k<n}\frac{c_0}{c_k}f_k\cos(k\theta).
\]
The Fourier coefficients of \(F\) are \(c_{|k|}/c_0\), so \(f=F*g\)
in normalized angular measure. The integrand has degree at most
\(m_0+n-3\). Hence the trapezoidal rule gives the identity
\[
 f(\theta)=\frac1{2p}\sum_{j=0}^{2p-1}F(\theta-\theta_j)g(\theta_j),
 \quad p=\left\lfloor\frac{m_0+n+1}2\right\rfloor,\quad
 \theta_j=\frac{(2j+1)\pi}{2p}.
\]
The weights are nonnegative and sum to one. Applying the identity
in each coordinate expresses every value as a convex combination
of the transformed grid values. Their common lower bound in S7.1
is \(1731/2^{36}>0\).
\end{proof}

If a clamped mode existed, we could match its trace to that of
each trial as in Section~\ref{sec:walls}. By Lemma~\ref{lem:contour-forms}
the two dual residual norms are bounded by
\(\sqrt{I/K}(1/\sqrt{.075},.52)\). Only the second component
enters \(\ell\), whose squared dual norm is at most \(109/K\)
by Hardy's inequality and the transport estimate (S7.1).
Lemma~\ref{lem:obs} would give \(K|\ell|\le22\sqrt I\) for each
trial, a contradiction. The ranges overlap since \(46^3/2<50000\).

\subsection{Approximation of the pressure on the steep contour}\label{calc:lift23}
The remaining modes have \(0<\omega=s/L<1/2\) by
Lemma~\ref{lem:speed}. We use the two estimates of
Lemma~\ref{lem:contour-forms} on the steep contour, with the
following lower bounds \(S\) on \(L\). Here \(t=s/\lambda^2\),
where \(\lambda\) is defined below.
\[
 \begin{array}{c|c|l|c}
 \gamma&\beta&\text{conditions}&S\\\hline
 0 &[0,8]&L\ge150,\quad t\le9&150\\
 .08 &[0,10]&K\ge50000,\quad s\ge16&46.4\\
 .08 &[0,10]&L\ge150,\quad t\ge9&150
 \end{array}
\]
Let \(x=1-r,\ y=Lx,\ z=r\rho,\ \rho=1+.35\ii x,\ j=\partial_r z\)
and \(k=|\rho j|\). A prime on a field denotes differentiation
with respect to \(z\), including on the cutoff along the path.
With \(g=g_z,\ h=1-g,\ M^2=1+\beta,\ q=1/M^2\), let
\[
 C(U,V)=(U-\epsilon V,\chi V),\quad \chi^2=1-\epsilon^2,\qquad
 \mathcal V=\beta+(3/4+3h^2-2h)/z^2 .
\]
Then \(Q=-13+\ii L^3(X-X^2/2-\omega)\), where \(X=1-z\).

\paragraph{Choice of pressure.}
Let \(W_a=\varpi Y,\ U_a=V_a=\varpi v,\ v=Y''-\mathcal V Y\),
where \(Y(1)=0\) and \(Y\) is regular at the axis. Thus
\(W_a=-B_D^{-1}V_a\) exactly. Define
\[
 \begin{gathered}
 G_i=L^{-2}(-\partial_z^2+\mathcal V+Q+d_i)v,\qquad
 d_1=4\beta g^2/(1-\epsilon),\quad d_2=0,\quad
 P=2\ii L gY,\\
 \mathbf r=k\sqrt r\,\varpi\big((1-\epsilon)G_1-\epsilon P,\
        (\chi+\ii\gamma r^2/\chi)(G_2+P)\big),\qquad
 \tau=zjG_B(z)/\sqrt r,\quad e=Y'(1).
 \end{gathered}
\]
Indeed, \(C^*C=H_0\) and \((C^*)^{-1}H^*=C+\ii\gamma r^2 E_{22}/\chi\).
The first component contains the full term \(4\beta g^2\), hence
the factor \(1-\epsilon\) in \(d_1\).

If a clamped mode exists, trace matching as in Section~\ref{sec:walls}
gives a difference \(Z\) with zero traces. Then \(\mathbf u=\sqrt r\,CZ\)
satisfies \(\int_0^L\tau \mathbf u_2\dd y=\chi Le\). Dividing the
energy estimate by \(L\) and applying Hardy's inequality at \(y=0\)
after conjugation by \(\sqrt r\) gives
\[
 \int_0^L\sum_i D_i|\mathbf u_i|^2\dd y
 \le\Re\int_0^L \mathbf r\cdot\overline{\mathbf u}\dd y,\qquad
 D_i=\frac a{4y^2}+\frac{a}{L^2}\left(\frac{3}{4r^2}+\beta\right)
 +\frac{b_i}2 kr^2y+\mathbf1_{i=2}\frac{\gamma s k r^2}{\chi^2}.
\]
Apply Lemma~\ref{lem:obs} to \((\sqrt{D_i}\mathbf u_i)_i\),
with residual \((\mathbf r_i/\sqrt{D_i})_i\) and the vector
\((0,c_*d\bar\tau/(\chi\sqrt{D_2}))\), where \(c_*>0,\ |d|=1\).
The corresponding real part of the boundary functional is \(Lc_*\Re(\bar d e)\).
For \(0\le Y_0\le L\) use \(I(Y_0)\) for the partial integral below.
The second bound of the lemma therefore gives a contradiction if
\begin{equation}\label{eq:lift23}
 I(L)<\Re(\bar d e),\qquad
 I(Y_0)=\frac1{4Lc_*}\int_0^{Y_0}
 \left(\frac{|\mathbf r_1|^2}{D_1}+
 \frac{|\mathbf r_2+c_*d\bar\tau/\chi|^2}{D_2}\right)\dd y .
\end{equation}
For \(\gamma=.08\), \(s\) controls the second denominator in
\eqref{eq:lift23}, so we can take \(c_*d=1\). For \(\gamma=0\)
we need the cancellation between the pressure and boundary
terms and hence add them before taking absolute values. Both
estimates use the same trial function.

\paragraph{Construction of a primitive.}
We take the positive cube root for \(\lambda\) and choose a
real initial argument \(-t\) for the Airy function,
\[
 c=-1/(5+\sqrt{25-32\omega}),\; \lambda^3=1+4c\omega,\;
 D=\lambda L,\; u=1+2cX,\quad
 t=s/\lambda^2,\; \xi=-t+DX(1+cX).
\]
This choice matches the potential through the quadratic term,
\[
 (\partial_z\xi)^2\xi=L^3(X-X^2/2-\omega)+D^3(8c^2X^3+4c^3X^4).
\]
Normalize the functions of Section~\ref{calc:bothairy} by
\[
 (I_{-1},I_0,I_1,I_2)
 =\frac1{A_p(-t)}
 \left(-A_p',A_p,\Lambda,(\ii A_p'-\xi\Lambda)/2\right)(\xi),
\]
where the prime here differentiates the argument.
Then \(\partial_z I_j=Du I_{j-1}\)
for \(j=0,1,2\), by \(A_p'''=\ii\xi A_p'\). Set
\[
 w=u^{-5/2},\quad m_*=m_A(-t),\quad
 Y=\frac{\psi w I_1-m_* F_B}D,\qquad
 e=1+(5c-F_B'(1))m_*/D.
\]
We take the \(C^3\) cutoff \(\psi\) of S7.4, equal to one
for \(x\le.5\) and zero for \(x\ge.7\). The term in \(F_B\)
imposes \(Y(1)=0\) and makes no contribution to \(v\). Hence
where \(\psi=1\),
\[
  v=Du^{-1/2}I_{-1}+8cwI_0+(w''-\mathcal Vw)I_1/D .
\]
On the transition interval multiply this expression by \(\psi\)
and add \(\{2\psi'(wI_1)'+\psi''wI_1\}/D\). For \(x\ge.7\), \(v=0\).
Set \(J_i=\mathcal V+d_i-13-\ii D^3(8c^2X^3+4c^3X^4)\).
The operator in \(L^2G_i\) acts on each term by
\begin{equation}\label{eq:local23}
 B I_j\longmapsto
 (J_iB-B'')I_j-D(2uB'-2cB)I_{j-1}
               -\ii(j+1)D^2u^2 B I_{j+1}.
\end{equation}
Here \(j=-1,0,1\), with \(I_{-2}=A_p''(\xi)/A_p(-t)\).
Indeed the second derivative in the Airy argument is
\(\partial_\xi^2 I_j=\ii\xi I_j+\ii(j+1)I_{j+1}\), and
\(\partial_z\xi=-Du\).
For the leading term \(j=-1,\ B=u^{-1/2}\) the last two terms
vanish. This cancellation is the reason for the power \(u^{-5/2}\)
in the trial. The cutoff derivatives occur only for \(y\ge L/2\).

\begin{auxlemma}[Bounds on the steep contour]
For the parameters in the table above the following estimates hold.
If \(\gamma=.08\), take \(c_*=d=1\). Then
\(I(L)<.944\) and \(\Re e>.95\).
If \(\gamma=0\), take \(c_*d=q(2+1.2\ii)\) and let
\(\mathcal U=L/150\). Then
\begin{equation}\label{eq:phase3}
 \mathcal U[I(L)-I(6)]<.53+.20\log\mathcal U,\qquad
 \mathcal U[I(6)+\Re(\bar d(1-e))]<.32 .
\end{equation}
\end{auxlemma}
\begin{proof}
The two terms in the numerator of the second fraction in
\eqref{eq:lift23} can have comparable size near the wall. We
retain their relative phase. The identity \(g\varpi F_B=qG_B\)
allows us to combine the contribution of the homogeneous solution
with the boundary term. Every other term contains a normalized
Airy function or one of its primitives. These terms decay
exponentially in \(y\) by Appendix~\ref{app:axis} and S7.3.

For \(\gamma=.08\), the bound \(D_2\ge\gamma s kr^2/\chi^2\)
holds up to the wall, where the transport term vanishes.
We retain the radial dependence of \(G_B\) when integrating
its square. The resulting bound on \(I(L)\)
is convex in \((1+3\beta/8)^{-1}\) and decreases with \(L\)
and \(s\). This reduces the estimate to four endpoint comparisons.
The bounds on the homogeneous solution and on \(m_*\) also give
the stated lower bound on \(\Re e\) (S7.2--S7.4).

For \(\gamma=0\), the transport term gives a weight of order
\(1/y\) away from the wall. An error proportional to \(1-r=y/L\)
in the mixed term therefore costs only a constant after integration.
On \(6\le y\le L\), the homogeneous
and boundary terms together contribute less than
\(.50+.20\log\mathcal U\) to the first expression in
\eqref{eq:phase3}. The remaining terms, including the mixed
product, contribute less than .03 (S7.2 and S7.4).

On \(0\le y\le6\) the cutoff equals one. The change of variable
\(\eta=1/L\) reduces the second estimate to a compact set.
Indeed, \(\eta D=\lambda\), \(X=\eta y(1-.35\ii r)\) and
\(c=-1/(2+8\lambda^3)\). After division by \(L^2\) the expansion
in \eqref{eq:local23} is regular at \(\eta=0\). Multiplication
by \(A_p(-t)\) removes the common Airy denominator. At fixed
\(\eta,\lambda,\beta,y\), the Airy arguments are affine in \(t\).
The Taylor bounds of S4.2 and interpolation with remainder give
the uniform bound .32 (S7.5).
\end{proof}

For \(\gamma=.08\) the lemma gives \eqref{eq:lift23} directly.
For \(\gamma=0\), since \(\mathcal U\ge1\),
\[
 \mathcal U[I(L)+\Re(\bar d(1-e))]
 <.85+.20\log\mathcal U\le .85\mathcal U<\mathcal U\Re d .
\]
Hence \eqref{eq:lift23} holds in all three cases, completing
the proof of the exclusion in Section~\ref{sec:walls}.
\section{The determinant for the first azimuthal mode}\label{app:local}\label{calc:local-surface}

One expansion of the determinant gives the estimates near
the global minimum, in the Stokes limit and on the larger set
of Appendix~\ref{app:rank}.

\subsection{An exterior product representation}
For \(m=1\) let \(q=b-f+\ii K,\ \tau=\ii K,\ x=r^2,\ T=r\partial_r\).
For each of the three regular solutions of \eqref{rec} consider
the column \(y=(W,x\zeta,xP,TW,xT\zeta,xTP)^t\). We retain
the cancellations in the determinant by expanding the exterior
product \(V\) of these columns directly. Its component \(124\) at \(r=1\) is \(-F_1=\mathcal F\),
since the rows are \(W,\zeta,TW\) in this order.
The product rule gives
\[
 TV=\big(C+(xb/17)D+(xq/176)E+(x^2\tau/132)J\big)V .
\]
The eigenvalues of \(C\) are sums of three eigenvalues of the
constant matrix in the system for \(y\), counting multiplicities.
Those six eigenvalues are \(-1,1,1,3,1,3\) (Supplement~S8.1),
so the largest sum is 7. The columns have leading powers
\(r,r^3,r^3\). Hence
\[
 r^{-7}V=\sum_{i,j,l\ge0}v_{ijl}(xb/17)^i(xq/176)^j(x^2\tau/132)^l .
\]
The leading columns determine \(v_{000}\). At each level
\(n=i+j+2l>0\), the invertible system
\[
 [(7+2n)I-C]v_{ijl}=Dv_{i-1,j,l}+Ev_{i,j-1,l}+Jv_{i,j,l-1}
\]
determines the coefficients, with negative indices interpreted as zero.

In the weighted coordinates of Supplement~S8.1 let \(c_0,c_1,c_2\)
be the maximum absolute row sums of \(C,[D\ E],J\), respectively.
Let \(R_n\) be the maximum over components of the sum of the
absolute values of the coefficients at level \(n\) in these coordinates. Then
\((7+2n-c_0)R_n\le c_1R_{n-1}+c_2R_{n-2}\).
Summing over \(N<n\le M\), absorbing the terms of index greater
than \(N\) on the left and letting \(M\to\infty\) gives
\[
 (7+2N-c_0-c_1-c_2)\sum_{n>N}R_n
 \le (c_1+c_2)R_N+c_2R_{N-1}.
\]
For \(N=70\) this bounds the remainder in the determinant by
\(2\cdot10^{-13}\) in coefficient norm on \(|b|\le17,\ |q|\le176,\ |\tau|\le132\).
Reducing the radii by factors \(u,u,u^2\), \(0<u\le1\), reduces
the bound by a factor \(u^{N+1}\).

For the two local problems, \(x\) will now denote a shift of the
spectral parameter. Let \(F(x,y,z)=F(x,p)\), \(p=(y,z)\), denote the
determinant in the coordinates of Section~\ref{sec:sharp}, and let
\(\Psi(x,y,z)=F_1(13.98+x+.53z,1.7+y,-\ii z)\).
Both are obtained by affine substitution, reversing the sign to
restore the row order of \(F_1\). On the polydisks of radii
\((1,1,1)\) and \((.4,1,.25)\), respectively, this procedure gives
polynomials \(P_F,P\) of total degree at most 12 with
\begin{equation}\label{eq:taylor}
 \|F-P_F\|<10^{-16},\qquad \|F\|<.011,\qquad
 \|\Psi-P\|<10^{-18}.
\end{equation}
Supplement~S8.1 gives the coefficient estimates, including the
effect of the affine transformations on the remainder.

\subsection{A simple zero and bounds on its derivatives}
The real square \(|y|,|z|\le10/11\) corresponds to \(I^+\).
For the polynomial \(G(y,z)\) of degree 13 in Supplement~S8.2
we have
\begin{equation}\label{eq:residual}
 \begin{gathered}
 \|G\|+\delta<.95,\qquad \delta=10^{-6},\qquad
 |F(G,y,z)|<3\cdot10^{-12},\\
 \Im F_x(x,y,z)>.0019\quad\text{if}\quad
 |x-G(y,z)|\le\delta,\quad |y|,|z|\le1 .
 \end{gathered}
\end{equation}
For fixed \(p=(y,z)\), the divided difference of \(F(\cdot,p)\)
between \(G(p)\) and \(x\) is the average of \(F_x\) along the
segment. For \(|x-G(p)|\le\delta\) its imaginary part exceeds .0019. Thus
\(F(x,p)-F(G(p),p)\) has only the simple zero \(G(p)\) in
\(|x-G(p)|\le\delta\) and modulus at least \(.0019\delta\)
on the boundary. Rouch\'e's theorem gives a unique simple zero
\(X(p)\) of \(F(\cdot,p)\) in the disk. By uniqueness \(X\) is
holomorphic, and \(|X-G|\le |F(G,p)|/.0019<1.6\cdot10^{-9}\).
Hence \(|X|<.503\) by Supplement~S8.2.

Let \(B(p)=(G(p)+\overline{G(\bar p)})/2\).
On \(\|p\|_\infty\le10/11\), Cauchy's estimates with radii
increasing to \(1/11\) give
\[
 |d_z-B_z|\le1.76\cdot10^{-8},\qquad
 \|D^2(d-B)\|_\infty\le3\cdot121(1.6\cdot10^{-9})<6\cdot10^{-7},
\]
where the matrix norm is the maximum absolute row sum.

For the change from \(z\) to \(Z\) in Section~\ref{sec:sharp},
\(dZ/dz=K/51.5\). Thus the new Hessian is obtained by replacing
\(d_{zz}\) by \(d_{zz}-(11/K)d_z\) and conjugating by
\(\operatorname{diag}(1,51.5/K)\). For \(B\) both choices of the
last diagonal entry exceed .175. Expanding the biquadratic
parts of \(B_{yy},B_{yz}\) in the Bernstein basis gives the
same nine convex weights for both entries. With the remaining
terms included and the last diagonal entry reduced to .175, all
nine matrices dominate \(\operatorname{diag}(.04,.059)\)
(Supplement~S8.2), hence so does their convex combination.

The error in either matrix before rescaling is less than \(10^{-6}\)
since \(11/K<.27\). Thus both Hessians exceed \(.039 I_2\) by
\(.058(51.5/61.5)^2>.039\). The same coefficients give the
individual derivative bounds. By convexity, \(B\) attains its
maximum at a vertex, where \(B<.178443\), so \(d<12.985\).

\subsection{Locating the stationary point}
For \(\|p\|_\infty\le.01\), Supplement~S8.2 and the approximation
above give \(|X(p)|<.006\). By \eqref{eq:taylor},
\(|F_{xx}|\le.022\) on the polydisk of radius \(1/32\), since
\(n(n-1)(1/32)^{n-2}\le2\) for \(n\ge2\). Comparing with the
derivative at \(X(p)\) in \eqref{eq:residual}, we obtain
\(\Im F_x>.0019-.022(1/32+.006)>.00105\) for \(|x|\le1/32\).
The divided difference therefore excludes any other zero in the disk
used in Appendix~\ref{sec:formula}.

At a stationary point the derivatives of \(X\) in the two real
directions are purely imaginary. For real \(p\) and \(\kappa_j\),
implicit differentiation at \((X(p),p)\) gives
\[
 |d_j(p)|\le |X_j(p)-\ii\kappa_j|
 =\frac{|F_j+\ii\kappa_j F_x|}{|F_x|},\qquad j=y,z .
\]
In Supplement~S8.3 we approximate \(\Im X_j(p_0)\) by \(\kappa_j\)
and use the residual at the trial point to bound the numerator
at the zero. This gives the estimate for \(\nabla d(p_0)\) in
Section~\ref{sec:sharp}.

\subsection{The Stokes limit and the first correction}\label{app:small}
For \(0\le R\le.1\) we localize all roots with
\(\Re f\le13.98+w\), where \(w=.0033\). Let \(y=b-1.7\) and
\(z=\ii R\sqrt b\), so \(x=f-13.98-.53z\) in \(\Psi\).
On the polydisk of radii \((.25,.9,.18)\), Supplement~S8.4 gives
\(\Re\Psi_x>.0014\) and \(V=.18\sup|\Psi_z|/\inf\Re\Psi_x<.038\).
For real \(y,v\), \(|y|\le.9,\ |v|\le V\), and purely imaginary \(z\), \(|z|\le.18\),
the first variation in the imaginary directions at \((w,y,0)\)
is purely imaginary. The resulting bound is
\[
 \Re\Psi(w+\ii v,y,z)\le A-Hy^2,\qquad
 0<A<\min(.01H,.000004115).
\]
In particular \(\Psi(0,y,0)\le A-.0014w<0\).
Since \(\Psi(w,0,0)>0\), the Stokes rate at \(b=1.7\) lies in
\((13.98,13.98+w)\) by Section~\ref{sec:profile}.
At \(b=.9,2.6\) it exceeds \(14.10\) (Supplement~S8.4).
By monotonicity on either side of the Stokes minimizer \(b_0\),
the same lower bound holds outside this interval. Within it
\(d_0\) cannot cross \(13.98\), so \(D_0=d_0(b_0)>13.98\).

The shear term contributes at most \(R\) to the energy estimate.
Since all other azimuthal orders have Stokes rates at least \(a\),
every root under consideration has \(m=1,\ .9<b<2.6\) and
\(-.1<\Re x\le w\). The shifted advection term has modulus at most
\(.53R\sqrt b\), so \(|\Im x|\le R(1+.53\sqrt b)<.186\).
Hence \(|x|<.25,\ |z|<.18\). Comparing with \(z=0\) gives
\(|\Im\Psi(\Re x,y,z)|\le |z|\sup|\Psi_z|\).
Since \(\partial_{\Im x}\Im\Psi=\Re\Psi_x\), at a zero
\(|\Im x|\le V\). Moving horizontally to \(w+\ii\Im x\)
then gives \(0\le A-Hy^2\), so \(|y|<.1\).

For \(|y|\le.1\) we have \(|z|\le.1\sqrt{1.8}<.14\).
On the polydisk of radii \((.008,.1,.14)\), Supplement~S8.4 gives
\(\Re\Psi_x>.003\) and \(\sup_{y,z}|\Psi(0,y,z)|<.008\inf\Re\Psi_x\).
The same divided difference and Rouch\'e argument, now centered
at zero, gives a simple root \(X_{\rm S}(y,z)\) in \(|x|<.008\),
unique even in \(|x|\le.25\) since \(\Re\Psi_x>0\) there.
Let \(d_{\rm S}(b,R)=13.98+\Re X_{\rm S}(b-1.7,\ii R\sqrt b)\).
Implicit differentiation along this graph gives
\(\partial_b^2 d_{\rm S}>.18\) and \(\Re \partial_z^2 X_{\rm S}>.0005\) (Supplement~S8.4).
Reality of \(\partial_z X_{\rm S}(y,0)\) gives
\[
 \partial_R d_{\rm S}=-Rb\int_0^1\Re \partial_z^2 X_{\rm S}(y,tz)\,\dd t<0\quad(R>0).
\]
At \(b=1.7\) the rate therefore remains below the threshold,
whereas at \(b=1.6,1.8\) it lies above it by localization.
Strict convexity gives a unique interior minimizer \(b(R)\)
with \(D'=\partial_R d_{\rm S}\).
By the implicit function theorem and conjugation, \(b(R)\)
and \(D(R)\) are even and real analytic near zero. In particular \(b(R)=b_0+O(R^2)\), hence
\begin{equation}\label{eq:profile-small}
 D(R)=D_0+D_2R^2+O(R^4),\qquad D_2=-b_0 \partial_z^2 X_{\rm S}(b_0-1.7,0)/2 .
\end{equation}
Supplement~S8.4 gives the enclosures of \(D_0,D_2\) in
Theorem~\ref{thm:profile} from the residual and the lower bound
on \(\partial_b^2d_{\rm S}\).
\section{Localization and transversality}\label{app:rank}
The two estimates needed in Lemmas~\ref{lem:face} and~\ref{lem:trans}
concern the same determinant. Simplicity and uniqueness follow from
a sign condition on a rectangle. Transversality requires a nonzero
minor only at zeros of the determinant.

Let \(0\le b\le16,\ 0\le K\le128,\ 12\le\sigma\le14\).
For \(K>0\), Lemma~\ref{lem:speed} gives \(-27<\xi<K+27\)
at a zero, since \(14t^4/(14+t/2)\) increases for \(t>0\) and
exceeds \(16\cdot128^2\) at \(t=27\). At \(K=0\) the Stokes rates
are real. Thus \(|\eta|<91\) in \eqref{eq:slow-variables}.
We use the coordinates
\[
 b=8+8X,\quad K=64+64Z,\quad
 \eta=\xi-(K+64)/3,\quad Y=(\eta+\ii(\sigma-13))/92 .
\]
To compensate for growth in \(X\) and variation of the argument
in \(Y\), define \(H=L\mathcal F\), where
\(L=E_{10}(-2X)E_{70}(-14\ii Y)\) and \(E_n(v)=\sum_{j=0}^n v^j/j!\).
Then \(H\) is holomorphic in \(Y\).
For complex \(u,v\) let \([u,v]=\Im(\bar u v)\).

\begin{auxlemma}[Bounds for the normalized determinant]
On \(0\le b\le16,\ 0\le K\le128,\ 12\le\sigma\le14,\ |\eta|\le91\),
every zero of \(H\) satisfies \(\sigma>12\) and
\[
 \begin{aligned}
 \sigma\le12.85&\ \Longrightarrow\ 42<K<61,\ b<1,\\
 \sigma\le12.818&\ \Longrightarrow\ b<.6,\\
 (b,K)\in\mathcal R,\ \sigma\le13&\ \Longrightarrow\ -20<\eta<-6 .
 \end{aligned}
\]
At each such zero with \(.01b\le K^2\le5476b\),
\(([H_X,H_Y],[H_Z,H_Y])\ne(0,0)\).
Moreover, \(\Im H_Y<0\) throughout the closed region
\[
 (b,K)\in\mathcal R=[0,.6]\times[42,61],\quad
 12\le\sigma\le13,\quad -20\le\eta\le-6 .
\]
\end{auxlemma}
\begin{proof}
The expansion of Appendix~\ref{app:local} gives polynomial
approximations to \(H\) and its three derivatives with error
at most \(10^{-8}\) in the local coordinates of each
subrectangle (Supplement~S9). The change of scale in
\(Y\) is positive and preserves the sign of \(\Im H_Y\).
Let \(D\) be either minor for the rank condition and take
\(D=0\) for exclusion alone. The affine approximation \(a+\sum_j A_jt_j\) to
\((\Re H,\Im H,D)\) in the four local real coordinates has
errors bounded by \(R_H\) in the complex component and \(R_D\)
in the last component. Thus on \(\ell_j\le t_j\le r_j\)
a common zero is impossible if some \(n\in\mathbb R^3\) satisfies
\[
 n\cdot a+\sum_j\min\{\ell_j\,n\cdot A_j,r_j\,n\cdot A_j\}
    >\sqrt{n_1^2+n_2^2}\,R_H+|n_3|R_D .
\]
Indeed the left side is the minimum of the projected affine function.
Sections S9.2 and S9.3 verify these strict inequalities on a
finite closed cover of the indicated sets. We need \(\Im H_Y<0\)
even on subrectangles containing no zeros, since the segment
joining two zeros can pass through them. Section S9.3 verifies
this sign on every subrectangle meeting the last region.
\end{proof}

Every zero of \(\mathcal F\) is a zero of \(H\), and there
\[
 (H_X,H_Y,H_Z)
 =L\big(8\mathcal F_b,\ 92\mathcal F_\xi,\ 64(\mathcal F_K+\mathcal F_\xi/3)\big).
\]
The additional term in the last column does not affect its minor
with the middle column. Multiplication by \(L\) scales areas by
\(|L|^2\), so the asserted rank transfers to \(\mathcal F\)
without a lower bound on \(|L|\). The sign estimate applies to
the entire segment in Section~\ref{sec:pressure}, proving
the uniqueness and simplicity in Lemma~\ref{lem:face}.
\section{A contour integral for the sharp constant}\label{sec:formula}
The minimum \(d_*=\Cinf\) in Section~\ref{sec:sharp} admits an
integral representation over three fixed circles. Let \(F(x,p)\)
be the normalized determinant of Section~\ref{sec:local}, \(p=(y,z)\).
All circles are oriented counterclockwise. For \(c=(-.0042,0)\),
\(r_0=.001\) and \(\|p-c\|_\infty\le r_0\), the argument principle
and the uniqueness estimate of Appendix~\ref{calc:local-surface} give
\[
 X(p)=\frac{1}{2\pi\ii}\oint_{|x|=1/32}x\,\frac{F_x(x,p)}{F(x,p)}\dd x,
 \qquad d(p)=12.806+\frac{X(p)+\overline{X(\bar p)}}{2}.
\]
We claim that
\[
 \Cinf=\frac{1}{(2\pi\ii)^2}
 \oint_{|z|=.001}\oint_{|y+.0042|=.001}
 d\,\frac{d_{yy}d_{zz}-d_{yz}^2}{d_y d_z}\dd y\dd z .
\]
Indeed \(\|p_*-c\|_\infty<.0002\) by Proposition~\ref{prop:local}.
For \(h_y=.082,\ h_z=.2302\), integration of the Hessian estimate
of Appendix~\ref{app:local} and Supplement~S8.2 along the segment
from \(p_*\) gives
\[
 \left|d_j(p)/h_j-(p_j-c_j)\right|
 \le .0002+\frac{(.0013+.0278)(.0012)}{.082}<.00063<r_0,\qquad j=y,z .
\]
For each \(|z|\le r_0\), Rouch\'e's theorem gives a unique simple
zero \(y=u(z)\) of \(d_y\) in the inner disk, depending holomorphically
on \(z\). For \(|z|=r_0\), \(d_z\) is nonzero throughout that disk.
Let \(v(z)=d_z(u(z),z)\). Since \(u'=-d_{yz}/d_{yy}\), the residue
at \(y=u(z)\) is \(d(u(z),z)v'(z)/v(z)\).
On \(|z|=r_0\) the same comparison gives \(|v(z)/h_z-z|<r_0\).
Hence \(v\) has exactly one simple zero, necessarily \(z_*\),
with \(u(z_*)=y_*\). The last residue is \(d(p_*)=\Cinf\).
\begingroup
\footnotesize
\par\bigskip
\paragraph{Computational material.}
The \href{https://github.com/MColbrook/pipe-poiseuille-stability/blob/v2/supplement.pdf}{supplement}, verification code, input data and reference outputs are available at
\begin{center}
\url{https://github.com/MColbrook/pipe-poiseuille-stability/tree/v2}.
\end{center}
The proofs use only the calculations in Sections S1--S9 of the supplement.

\paragraph{Acknowledgments and AI Declaration.}
This work began in August 2026 when CT visited MJC as part of the
programme \emph{Operator Methods for Dynamical Systems} at the Isaac
Newton Institute for Mathematical Sciences. We thank the Institute
for its hospitality and for the stimulating research environment.
This work was supported by EPSRC grant EP/Z000580/1.
We used OpenAI’s ChatGPT (versions 5.6 and 6.1–6.3) for assistance in developing parts of the proofs and in the computational work. We have checked all mathematical arguments, code and computational results ourselves. ChatGPT 6.3 was used for minor language editing of the final draft. We take responsibility for the entire contents of this preprint.
\par\endgroup

\end{document}